\documentclass[11pt]{amsart}
\usepackage{a4wide}
\usepackage{amsmath,eucal, mathtools}
\usepackage{xcolor}
\usepackage{stix}
\usepackage{enumitem}
\usepackage{graphicx,subfig}                     
\usepackage{wrapfig}
\usepackage{textcomp}
\usepackage{tikz}
\usepackage{pgfplots}
\pgfplotsset{compat=1.16}
\usepackage{comment}
\usepackage{multicol} 
\usepackage{mathrsfs}
\usepackage{cancel}
\usepackage[colorlinks=true,allcolors=black]{hyperref}
\usepackage{bm}                        
\usepackage[]{appendix}  
\usepackage{booktabs} 
\usepackage{float} 

\theoremstyle{plain}
\newtheorem{thm}{Theorem}[section]

\newtheorem{lem}[thm]{Lemma}

\theoremstyle{definition}
\newtheorem{defn}[thm]{Definition}

\theoremstyle{remark}
\newtheorem{rem}[thm]{Remark}

\newcommand{\bn}{\bm{n}}
\newcommand{\bt}{\bm{t}}

\newcommand{\bj}{\bm{j}}

\newcommand{\R}{\mathbb{R}}

\DeclareMathOperator*{\esssup}{ess\,sup}
\newcommand{\dd}{\mathop{}\!\mathrm{d}}

\newcommand{\JP}[1]{\textcolor{cyan}{#1}}

\definecolor{darkgreen}{rgb}{0.0, 0.45, 0.15}

\definecolor{brightmaroon}{rgb}{0.76, 0.13, 0.28}
\definecolor{ceruleanblue}{rgb}{0.16, 0.32, 0.75}

\title[bulk-surface active Cahn-Hilliard]{Analysis of a coupled bulk-surface Cahn-Hilliard model for active wetting}

\author{S. Fagioli}
\address{Simone Fagioli - DISIM - Department of Information Engineering, Computer Science and Mathematics, University of L'Aquila, Via Vetoio 1 (Coppito), 67100 L'Aquila (AQ) - Italy}
\email{simone.fagioli@univaq.it}

\author{M. Kamath Katapady}
\address{Megha Kamath Katapady - DISIM - Department of Information Engineering, Computer Science and Mathematics, University of L'Aquila, Via Vetoio 1 (Coppito), 67100 L'Aquila (AQ) - Italy}
\email{megha.kamathkatapady@graduate.univaq.it}

\author{S. Liese}
\address{Susanne Liese - Faculty of Mathematics, Natural Sciences, and Materials Engineering, and Institute of Physics, University of Augsburg, Germany}
\email{susanne.liese@physik.uni-augsburg.de}

\author{J.-F. Pietschmann}
\address{Jan-Frederik Pietschmann - Institute of Mathematics and Centre for Advanced Analytics and Predictive Sciences (CAAPS), Universit\"at Augsburg, Universit\"atsstra\ss e 12, 86159 Augsburg - Germany}
\email{jan-f.pietschmann@uni-a.de}

\author{T. Yu}
\address{Tongge Yu - School of Mathematical Sciences, University of Nottingham Ningbo China, 315100 Ningbo, China}
\email{smyty4@nottingham.edu.cn}

\author{X. Zhao}
\address{Xueping Zhao - School of Mathematical Sciences, University of Nottingham Ningbo China, 315100 Ningbo, China}
\email{xueping.zhao@nottingham.edu.cn}

\begin{document}

\begin{abstract}
We study a coupled bulk-surface Cahn-Hilliard system modeling phase separation of a solute-solvent mixture in a bulk domain that is in contact with a membrane surface, on which solutes may bind and unbind through an active exchange mechanism. The model features degenerate mobilities in both the bulk and on the membrane, singular (logarithmic) free energies, and a nonlinear source term coupling the bulk and surface chemical potentials. We introduce a suitable notion of weak solution and prove global-in-time existence of such solutions for initial data with finite energy. The main challenge is to extract enough regularity from the dissipation of the free energy to ensure the well-definedness of the boundary terms. This is then combined with an approximation procedure to arrive at the desired existence result.
\end{abstract}

\maketitle

\section{Introduction}
The wetting of liquids on solid substrates is a well-established research field with a long history~\cite{degennes1985,young1805,dupre1869}. One of its fundamental results is the relation between the interfacial binding energy and the equilibrium contact angle, formalized by the Young-Dupr\'e law, which dates back to the nineteenth century~\cite{young1805,dupre1869}. Despite this long tradition, wetting remains an active area of research across a wide range of disciplines. In biology, for example, considerable attention has been devoted to understanding the interactions between liquid-like biomolecular condensates and cellular membranes~\cite{zhao2020,mangiarotti2024}. In the physical sciences and materials research, advances in responsive and adaptive surfaces have enabled the controlled tuning of wetting properties, opening new avenues for designing functional interfaces~\cite{shao2025}. 

In this work, we focus on the concept of active wetting, which has recently emerged as a broad extension of classical wetting~\cite{thiele2026}. While the term encompasses a variety of physical systems and mechanisms, they all share the defining feature of continuous energy consumption, which maintains them out of thermodynamic equilibrium.
We study a class of active wetting systems, introduced in \cite{Liese2025}, in which activity, for example driven by chemical reactions, is confined to the interface between the solid substrate and the liquid droplet. Recent theoretical studies have predicted that such interfacial activity can profoundly alter wetting, giving rise to complex droplet morphologies that deviate significantly from the spherical-cap shapes characteristic of passive equilibrium systems.

Following \cite{Liese2025}, we use the phase-field approach to obtain a system of non-linear partial differential equations (PDEs) to describe active wetting of a solute-solvent mixture on a solid surface. We work in a bulk domain $V \subset \R^3$, which is in contact with a connected membrane surface $m \subset \partial V$. The solutes in the bulk phase can bind to the membrane with a net desorption rate $s$. Let $\phi$ and $\phi_m$ denote the volume fraction in the bulk and the area fraction on the membrane, respectively. The system is governed by the following conservation laws
\begin{align}
    \partial_t \phi & = -\nabla \cdot \bj, && x \in V, \; t>0, \label{eq:phi} \\
    \partial_t \phi_m & = -\nabla_\| \cdot \bj_m - s, && x \in m, \; t>0, \label{eq:phi_m}
\end{align}
where $\nabla_\|$ denotes the surface gradient on the membrane $m$ and coupled via the boundary condition 
\begin{align}\label{eq:flux_coupling_intro}
\bj\cdot\bn & = -s, && x\in m
\end{align}
which ensures that total mass in the system is conserved. In equations \eqref{eq:phi} and \eqref{eq:phi_m}, the fluxes are defined as 
\begin{equation}\label{eq:fluxmobpot}
\begin{aligned}
     \bj  &=  -\lambda(\phi)\nabla\mu,  \\ 
    \bj_m  &= -\lambda_m(\phi_m)\nabla_\|\mu_m.
\end{aligned}
\end{equation}
The mobilities $\lambda$ and $\lambda_m$ are allowed to degenerate and a typical example, also considered in \cite{Liese2025}, is the volume filling case $\lambda(\phi) = \Lambda\phi(1-\phi)$ and $\lambda_m(\phi_m) = \Lambda_m \phi_m(1-\phi_m)$, with $\Lambda$ and $\Lambda_m$ being positive constants.
The chemical potentials $\mu$ and $\mu_m$, measured in units of the thermal energy, are defined by
\begin{equation}\label{eq:chem_pot}
    \mu  =  -\kappa\Delta \phi + f'(\phi), \quad  \mu_m  =  -\kappa_m\Delta_\|\phi_m + f_m'(\phi_m), 
\end{equation}
where $\kappa$ and $\kappa_m$ are positive constants, that control the magnitude of the energetic cost for inhomogeneities of $\phi$ and $\phi_m$, and $f$ and $f_m$ represent the bulk and membrane free energies. The classical example is based on the Flory-Huggins model, see \cite{Flory1942,Huggins1941}, and given by:
\begin{align}
    f(\phi) & = \phi\log\phi + (1-\phi)\log(1-\phi) + \chi\phi(1-\phi)\label{def:f},\\
    f_m(\phi_m) & = \phi_m\log\phi_m + (1-\phi_m)\log(1-\phi_m) + \chi_m\phi_m(1-\phi_m)\label{def:fm},
\end{align}
with $\chi$ and $\chi_m$, the Flory-Huggins interaction parameters, being constants. In equation \eqref{eq:phi_m}, $s$ is a source term depending on $\mu$ and $\mu_m$. 

The key ingredient of the model is the source term $s$ which introduces a bulk-surface coupling. It must satisfy several key properties. For a passive system, equilibrium is reached when the chemical potentials in the bulk and membrane are equal, $\mu_m=\mu$, and all fluxes vanish. Thus, for a passive system, $s$ must also vanish in this situation. In contrast, an active system sustains fluxes through activity. Therefore, in our definition of $s$, equal chemical potentials are incompatible with a vanishing source term, and conversely, a vanishing source term requires unequal chemical potentials.
In the original model introduced in \cite{Liese2025}, $s$ was of the form 
\begin{equation}\label{eq:s_original}
s=k_0(1-\phi_m)(1-\phi)[e^{\mu_m}-e^{\mu+\mu_{\mathrm{act}}(\phi)}],
\end{equation}
where $\mu_{\mathrm{act}}(\phi)$ denotes an external energy at the membrane surface. A typical example for the active external energy is $\mu_{\mathrm{act}}(\phi)=\chi_{\mathrm{act}}\phi$ on $m$, where the surface binding parameter $\chi_{\mathrm{act}}$ is a constant. However, from a mathematical point of view, this expression severely complicates the rigorous analysis of the system. Indeed, by equation \eqref{eq:chem_pot}, the bulk chemical potential contains the Laplace operator applied to the bulk order parameter $\phi$. As we do not expect more than $H^2$-regularity for this quantity, its Laplace is merely an $L^2$ function and thus, its restriction to the part of the boundary where $s$ acts has no meaning. Furthermore, the present prefactors obtain their maximum at $\phi=\phi_m=0$, \textit{i.e.} in the absence of either constituent in bulk or the membrane, which seems unrealistic from a modelling point of view. To overcome these issues, we replace the exponential terms in \eqref{eq:s_original} by their first-order approximation and replace the prefactors by the mobility, which yields
\begin{equation}\label{lin_s}
    s  = k_0\lambda_m(\phi_m)\lambda(\phi)\left(\mu_m-\mu-\mu_{\mathrm{act}}(\phi)\right).
\end{equation} 
While we still face the issue to restrict $\mu$ to $m$, we will show that one can make sense of the  limit of an approximation of the quantity $\lambda(\phi)\mu$.

We complete the system \eqref{eq:phi}-\eqref{eq:chem_pot} with the following boundary conditions:
\begin{subequations}\label{eq:bcs}
\begin{align}
    \kappa\nabla\phi \cdot \bn + \omega\lambda(\phi) & = 0, && x\in m, \label{eq:bc_problematic}\\
    \nabla \phi\cdot \bn & = 0, && x\in \partial V \setminus m, \label{eq:bc_neutral}\\
    \nabla_\|\phi_m\cdot \bt & = 0, && x\in\partial m, \label{eq:bc_mem_phi}\\
    \bj\cdot\bn & = -s, && x\in m, \\
    \bj\cdot\bn & = 0, && x\in \partial V \setminus m, \\
    \bj_m\cdot\bt & = 0, && x\in\partial m, \label{eq:bc_mem_flux}
\end{align}
\end{subequations}
where $\omega\in\R$ is a given constant. Unfortunately, the fact that boundary condition \eqref{eq:bc_problematic} is set only on $m$ and not on the whole of $\partial V$ introduces a jump that will eventually not allow us to conclude $H^2$-regularity of $\phi$. To mitigate this fact, we slightly modify the model by imposing this condition on the whole of $\partial V$, yet multiplied with a smoothed indicator function on $m$. This yields
\begin{align}
    \kappa\nabla\phi \cdot \bn + \Omega'(\cdot,\phi) & = 0, && x\in \partial V, \label{eq:bc_wetting}
\end{align}
where the prime denotes the derivative with respect to the second argument and
\begin{equation}\label{def:Omega}
    \Omega(x,u) = \omega\,\mathbb{1}_m^\ell(x)\int_0^u \lambda(v)\,dv,
    \qquad\text{so that}\qquad
    \Omega'(x,u) = \omega\,\mathbb{1}_m^\ell(x)\,\lambda(u),
\end{equation}
for some $\omega\in\R$. Here $\mathbb{1}_m^\ell$ is a smoothed indicator function of the membrane, i.e.
\begin{equation}\label{ass:chi_m}
\begin{aligned}
        & \mathbb{1}_m^\ell\in W^{1,\infty}(\partial V),\quad 0\le\mathbb{1}_m^\ell\le 1,\quad \operatorname{supp}\mathbb{1}_m^\ell\subset\overline m,\\
&    \mathbb{1}_m^\ell = 1 \text{ on } \{x\in m:\ \operatorname{dist}(x,\partial m)\ge \ell\}  \text{ and } \mathbb{1}_m^\ell = 0 \text{ on } \partial V\setminus m,
\end{aligned}
\end{equation}
for some $\ell>0$. Here, $\Omega$ describes a binding energy that is present also in the absence of active binding. It ensures that passive binding can only happen if bulk material is present. Furthermore, $\Omega(x,\phi)$ contains higher-order terms in $\phi$, reflecting, for instance, cooperative interactions involving multiple bulk components.
We consider the following initial conditions on bulk and membrane densities
\begin{equation*}
    \phi(0, x) = \phi_0(x) \quad \text{ in } V \quad \text{and} \quad \phi_m(0, x) = \phi_{m,0}(x) \quad \text{ on } m,
\end{equation*}
for some given functions $\phi_0(x)$ and $\phi_{m,0}(x)$. 

Finally, we can associate to the system \eqref{eq:phi}-\eqref{eq:chem_pot} the following energy functional:
\begin{equation} \label{energy_fun}
    F[\phi,\phi_m]  =  \int_V \left( f(\phi)+ \frac{\kappa}{2}\left|\nabla \phi\right|^2 \right) dx + \int_m \left( f_m(\phi_m) + \frac{\kappa_m}{2}\left|\nabla_\|\phi_m\right|^2\right)\,d\sigma + \int_{\partial V} \Omega(x,\phi)\, d\sigma,
\end{equation}
where $\sigma$ denotes the surface measure on $\partial V$.
\subsection{Previous results on Cahn-Hilliard type phase field models}
The Cahn-Hilliard equation was introduced in \cite{CahnHilliard1958} to describe spinodal decomposition in binary alloys and has since become a paradigm for phase separation, see \cite{Miranville2019,Wu2022} for overviews. While the case of constant mobility is well understood \cite{ElliottZheng1986}, mobilities that vanish in the pure phases, such as $\lambda(\phi)=\Lambda\phi(1-\phi)$, are physically more natural \cite{cahn1996_mobility}. In this degenerate case, the energy dissipation only controls $\lambda(\phi)|\nabla\mu|^2$ and no maximum principle is available. The existence theory of \cite{ElliottGarcke1996}, inspired by thin film equations \cite{BernisFriedman1990}, overcomes this by an additional a priori estimate obtained by testing the weak form of the equation with $\Psi'(\phi)$ that satisfies $\Psi''=1/\lambda$. This leads to a cancellation of the mobility and results in $L^2(0,T;H^2)$-bounds, see also \cite{LisiniMatthesSavare2012}. 

The function $\Psi$ is often denoted as entropy and this approach also has been extended to multi-component systems \cite{ElliottGarcke1997} and, combined with the boundedness-by-entropy method \cite{Jungel2015}, to Cahn-Hilliard systems with cross-diffusion \cite{EhrlacherMarinoPietschmann2021}. In parallel, bulk-surface Cahn-Hilliard systems with dynamic boundary conditions have attracted considerable attention \cite{GoldsteinMiranvilleSchimperna2011,LiuWu2019,GarckeKnopf2020,KnopfLamLiuMetzger2021}, as have surface Cahn-Hilliard equations exchanging mass with the bulk \cite{GarckeKampmannRaetzRoeger2016}. These works mostly assume non-degenerate mobilities; the degenerate case with dynamic boundary conditions was only recently treated in \cite{WuQin2025} for smooth potentials. To the best of our knowledge, the combination of degenerate mobilities, singular potentials and a nonlinear active exchange between bulk and membrane as in \eqref{lin_s} has not been analyzed so far.

\subsection{Assumptions and Main Result} 
Throughout, $\bn$ denotes the outward unit normal to $\partial V$, $\bt$ the outward unit conormal to $\partial m$ (i.e.\ tangent to $\partial V$ and normal to $\partial m$), $\Delta_\|$ the Laplace-Beltrami operator on $m$. Moreover, for $t\in(0,T]$ we write $V_t:=(0,t)\times V$, $m_t:=(0,t)\times m$ and $\partial V_t:=(0,t)\times\partial V$. We will consider mobility functions $\lambda, \lambda_m : [0,1] \to [0,1]$ under the following assumptions
\begin{equation}\label{ass:lam_de}\tag{A1}
\begin{aligned}
  \lambda, \lambda_m \in C([0,1]) \cap C^1(0,1)\,\mbox{ and are concave },\\\lambda(0)=\lambda(1)=\lambda_m(0)=\lambda_m(1)=0 \, \mbox{and }\\\lambda(u),\lambda_m(u) > 0 \mbox{ for all }u\in (0,1). 
  \end{aligned}
\end{equation}
In addition, we assume that $V\subset\R^3$ is a bounded domain with $\partial V\in C^{1,1}$, that $m\subset\partial V$ is connected, relatively open with boundary $\partial m$ of class $C^{1,1}$, and that the mobilities are Lipschitz continuous, i.e.
\begin{equation}\label{ass:lam_lip}\tag{A2}
    |\lambda(u)-\lambda(v)| \le L_\lambda |u-v|,
    \quad
    |\lambda_m(u)-\lambda_m(v)| \le L_{\lambda_m} |u-v|
    \qquad \text{for all } u,v\in[0,1].
\end{equation}
The free energies $f, f_m$ are such that
\begin{equation}\label{ass:f_de}\tag{A3}
f, f_m \in C([0,1]) \cap C^2(0,1),
\end{equation}
and we assume that
 \begin{equation}\label{ass:onf}\tag{A4}
     f''\ge -c_f,\, \mbox{ and }|f'(u)|^2\le C_f\,\left(1+c_f+f''(u)\right),\,\mbox{ on }\,(0,1),
 \end{equation}
with analogous bounds holding for the membrane quantity $f_m$. Furthermore, assume that there exist $\varepsilon_0\in(0,\frac12]$ and $c_1>0$ such that
\begin{equation}\label{ass:onfeps}\tag{A5}
    \lambda(u)f''(u)\ge c_1\quad\text{for all }u\in(0,\varepsilon_0)\cup(1-\varepsilon_0,1);
\end{equation}
in particular, $f''>0$ on $(0,\varepsilon_0)\cup(1-\varepsilon_0,1)$.
Furthermore, the following compatibility conditions
\begin{equation} \label{ass:struct_compat}\tag{A6}
    \sup_{u \in (0,1)} \left| \lambda(u) f'(u) \right| \le C_0 \quad \text{and} \quad \sup_{u \in (0,1)} \left| \lambda(u) f''(u) \right| \le C_0,
\end{equation}
and
\begin{equation}\label{ass:struct_entropy}\tag{A7}
    \sup_{u \in (0,1)}\lambda(u) \left| \int_{1/2}^u \frac{ds}{\lambda(s)} \right|^2 \le C_0,
\end{equation}
hold for some constant $C_0 > 0$. Finally, we assume that the limits
\[
    (\lambda f')(0):=\lim_{u\downarrow0}\lambda(u)f'(u)\qquad\text{and}\qquad(\lambda f')(1):=\lim_{u\uparrow1}\lambda(u)f'(u)
\]
exist, so that $\lambda f'\in C([0,1])$. Analogous assumptions are made for the membrane quantities $\lambda_m$ and $f_m$.
For the external energy at the membrane surface we impose the following assumption
\begin{equation}\label{ass:mu_act}\tag{A8}
    \mu_{\rm act}:\R\to \R, \quad \text{continuous and satisfies } |\mu_{\rm act}(u)|\leq |\chi_{\rm act}| |u|,\,\mbox{ for all }\,u\in\R,
\end{equation}
for some $\chi_{\rm act}\in\R$ given constant.
\begin{rem}
    The structural assumptions \eqref{ass:struct_compat}-\eqref{ass:struct_entropy} are satisfied by the canonical choices in phase-field modeling, such as the logarithmic free energy $f(u)$ as in \eqref{def:f} coupled with the degenerate mobility $\lambda(u) = \Lambda u(1-u)$ (with $\Lambda \le 4$ to ensure $\lambda \le 1$). In this case, $\lambda f'(u)=\Lambda u(1-u)\big(\log\frac{u}{1-u}+\chi(1-2u)\big)$ and, since $\Psi'(u)=\Lambda^{-1}\log\frac{u}{1-u}$, $\lambda|\Psi'|^2=\Lambda^{-1}u(1-u)\log^2\frac{u}{1-u}$. As $u\to0^+$ (and symmetrically as $u\to1^-$), these behave like $u\log u$ and $u\log^2u$, respectively, and hence vanish, which gives \eqref{ass:struct_compat} (first part) and \eqref{ass:struct_entropy}. Moreover, $\lambda(u) f''(u) = \Lambda\left(1 - 2\chi u(1-u)\right)$, which is bounded on $[0,1]$. Concerning \eqref{ass:onf}, note that $f''\ge4-2\chi$, thus $c_f=\max\left\{0,2\chi-4\right\}$ and introducing 
    \begin{equation*}
     M:=\sup_{u\in(0,1)}u(1-u)\log^2\frac{u}{1-u}<\infty,
    \end{equation*}
    that is finite for the consideration above, we have
    \begin{equation*}
    \log^2\frac{u}{1-u}\le\frac{M}{u(1-u)}=M\,(f''+2\chi).
    \end{equation*}
    Since $|\chi(1-2u)|\le |\chi|$, we can estimate
    \begin{equation*}
    |f'|^2\le 2\log^2\frac{u}{1-u}+2\chi^2\le 2M(f''+2\chi)+2\chi^2\le C_f\,(1+c_f+f'').
 \end{equation*}
 Also condition \eqref{ass:onfeps} is verified for that choice, by taking
\[
\varepsilon_0\coloneq\varepsilon_0(\chi)=
\begin{cases}
    \frac12, & \chi\le1,\\[2mm]
    \frac{1}{4\chi}, & \chi>1.
\end{cases}
\]
  Moreover, $\lambda(u)f'(u)\to0$ as $u\to0^+$ and $u\to1^-$, so that $(\lambda f')(0)=(\lambda f')(1)=0$.
\end{rem}
For later use, we also define the \emph{entropy} function
\begin{equation}\label{def:Psi}
    \Psi''(u)=\frac{1}{\lambda(u)},\quad \Psi'(\tfrac12)=\Psi(\tfrac12)=0,\qquad
    \Psi_m''(u)=\frac{1}{\lambda_m(u)},\quad \Psi_m'(\tfrac12)=\Psi_m(\tfrac12)=0.
\end{equation}
In our framework we will consider initial data under the following assumptions
\begin{equation}\label{ass:initial}
\begin{aligned}
    \phi_0\in H^1(V),\,\phi_{m,0}\in H^1(m),\,0\le \phi_0,\phi_{m,0}\le 1 \mbox{ a.e.}\mbox{ as well as   } \\F[\phi_0,\phi_{m,0}]<+\infty \text{ and }\int_V\Psi(\phi_0)\,dx, \,\int_m\Psi_m(\phi_{m,0})\,d\sigma < +\infty.
\end{aligned}
\end{equation}
We now state the notion of weak solutions with which we are dealing.
\begin{defn}\label{def:weak_sol}
    Let $T>0$ and initial data $\phi_0$, $\phi_{m,0}$ satisfying \eqref{ass:initial} be given. A tuple $(\phi, \phi_m, \bj, \bj_m, s)$ is called a weak solution to the degenerate Cahn-Hilliard system \eqref{eq:phi}-\eqref{eq:chem_pot}, \eqref{lin_s}, \eqref{eq:bc_mem_phi}-\eqref{eq:bc_mem_flux}, \eqref{eq:bc_wetting}-\eqref{def:Omega} if:
    \begin{itemize}
        \item[(i)] \textbf{Regularity and physical bounds.} Densities on bulk and membrane satisfy:
        \begin{align*}
            \phi &\in L^\infty(0,T; H^1(V)) \cap L^2(0,T; H^2(V)), \quad \partial_t \phi \in L^2(0,T; (H^1(V))'),\\
            \phi_m &\in L^\infty(0,T; H^1(m)) \cap L^2(0,T; H^2(m)), \quad \partial_t \phi_m \in L^2(0,T; (H^1(m))'),
        \end{align*}
        with $0 \le \phi(t,x) \le 1$ a.e. in $V_T$ and $0 \le \phi_m(t,x) \le 1$ a.e. in $m_T$. Moreover, the fluxes and the source term satisfy $\bj \in L^2(V_T; \mathbb{R}^3)$, $\bj_m \in L^2(m_T; \mathbb{R}^2)$, and $s \in L^2(m_T)$.

        \item[(ii)] \textbf{Boundary and initial conditions.} The phase fields satisfy
        \begin{equation}\label{eq:weak_bc}
        \begin{aligned}
          \kappa\nabla\phi\cdot\bn &= -\Omega'(\cdot,\phi) = -\omega\mathbb{1}_m^\ell\lambda(\phi) && \text{a.e. on } \partial V\times(0,T), \\
            \nabla_\|\phi_m\cdot\bt &= 0 && \text{a.e. on } \partial m \times (0,T).
        \end{aligned}
        \end{equation}
        Moreover, the initial data are attained in the sense
        \begin{equation}\label{eq:weak_ic}
            \phi(0,\cdot) = \phi_0 \quad \text{a.e. in } V \qquad \text{and} \qquad \phi_m(0,\cdot) = \phi_{m,0} \quad \text{a.e. on } m.
        \end{equation}

        \item[(iii)] \textbf{Continuity equations.} For all test functions $\xi \in L^2(0,T; H^1(V))$ and $\zeta \in L^2(0,T; H^1(m))$, there holds:
        \begin{equation}\label{eq:weak_mass_bulk} 
            \int_0^T \langle \partial_t\phi, \xi \rangle_{(H^1(V)', H^1(V))} = \int_{V_T} \bj \cdot \nabla \xi\,dxdt + \int_{m_T} s \xi\,d\sigma dt,
        \end{equation}
        and on the membrane:
        \begin{equation}\label{eq:weak_mass_mem}
            \int_0^T \langle \partial_t\phi_m, \zeta \rangle_{(H^1(m)', H^1(m))} = \int_{m_T} \bj_m \cdot \nabla_\| \zeta\,d\sigma dt - \int_{m_T} s \zeta\,d\sigma dt.
        \end{equation}

        \item[(iv)] \textbf{Flux identification.} For any vector fields $\boldsymbol{\varrho} \in L^2(0,T; H^1(V; \mathbb{R}^3)) \cap L^\infty(V_T; \mathbb{R}^3)$ with $\boldsymbol{\varrho} \cdot \bn = 0$ on $\partial V \times (0,T)$, and $\boldsymbol{\varsigma} \in L^2(0,T; H^1(m; \mathbb{R}^2)) \cap L^\infty(m_T; \mathbb{R}^2)$ with $\boldsymbol{\varsigma} \cdot \bt = 0$ on $\partial m \times (0,T)$, the generalized fluxes $\bj$ and $\bj_m$ satisfy:
        \begin{equation}\label{eq:weak_flux_bulk}
        \begin{aligned}
            \int_{V_T} \bj \cdot \boldsymbol{\varrho}\,dxdt &= -\int_{V_T} \kappa \lambda(\phi) \Delta \phi \nabla \cdot \boldsymbol{\varrho}\,dxdt - \int_{V_T} \kappa \lambda'(\phi) \Delta \phi \nabla \phi \cdot \boldsymbol{\varrho}\,dxdt \\
            &\quad - \int_{V_T} (\lambda f'')(\phi) \nabla \phi \cdot \boldsymbol{\varrho}\,dxdt,
        \end{aligned}
        \end{equation}
        and identically on the membrane:
        \begin{equation}\label{eq:weak_flux_mem}
        \begin{aligned}
            \int_{m_T} \bj_m \cdot \boldsymbol{\varsigma}\,d\sigma dt &= -\int_{m_T} \kappa_m \lambda_m(\phi_m) \Delta_\| \phi_m \nabla_\| \cdot \boldsymbol{\varsigma}\,d\sigma dt - \int_{m_T} \kappa_m \lambda_m'(\phi_m) \Delta_\| \phi_m \nabla_\| \phi_m \cdot \boldsymbol{\varsigma}\,d\sigma dt \\
            &\quad - \int_{m_T} (\lambda_m f_m'')(\phi_m) \nabla_\| \phi_m \cdot \boldsymbol{\varsigma}\,d\sigma dt.
        \end{aligned}
        \end{equation} 
                \item[(v)] \textbf{Exchange term.} The functions
        \[
            w:=-\kappa\lambda(\phi)\Delta\phi+(\lambda f')(\phi)\quad\text{and}\quad w_m:=-\kappa_m\lambda_m(\phi_m)\Delta_\|\phi_m+(\lambda_mf_m')(\phi_m)
        \]
        satisfy $w\in L^{4/3}(0,T;W^{1,6/5}(V))$ and $w_m\in L^2(m_T)$, and the exchange term is given by
        \begin{equation}\label{eq:weak_exchange}
            s=k_0\Big[\lambda(\phi|_m)\,w_m-\lambda_m(\phi_m)\,w|_m-\lambda(\phi|_m)\lambda_m(\phi_m)\,\mu_{\rm act}(\phi|_m)\Big]\quad\text{a.e. in } m_T,
        \end{equation}
        where $w|_m$ denotes the trace of $w$ on $m$.
    \end{itemize}
\end{defn}

We emphasize that formally, $w$ (and similarly $w_m$) correspond to the products $\lambda \mu$ (or $\lambda_m\mu_m$, respectively). We use this form, since $\mu$ is not well-defined on the boundary.
The main result of the paper is then the following.
\begin{thm}\label{thm:main_existence}
Let $T>0$ be fixed. Let $(\phi_0, \phi_{m,0})$ satisfying \eqref{ass:initial} be given. Assume that \eqref{ass:lam_de}-\eqref{ass:mu_act} are satisfied. Then, there exists a tuple $(\phi, \phi_m, \bj, \bj_m, s)$ that is a weak solution to the degenerate Cahn-Hilliard system \eqref{eq:phi}-\eqref{eq:chem_pot}, \eqref{lin_s}, \eqref{eq:bc_mem_phi}-\eqref{eq:bc_mem_flux}, \eqref{eq:bc_wetting}-\eqref{def:Omega} in the sense of Definition~\ref{def:weak_sol}.
\end{thm}
To show this result our strategy will be:
\begin{itemize}
    \item[(1)] We first regularize the degenerate mobilities and the singular free energies by strictly positive, globally Lipschitz approximations depending on a parameter $\varepsilon>0$, and we smooth the mobility-dependent boundary potential $\Omega$. This yields a family of non-degenerate bulk-surface Cahn-Hilliard systems.
    \item[(2)] For each fixed $\varepsilon>0$, we prove existence of weak solutions to the non-degenerate system. To this end we introduce a semi-implicit time discretization with time step size $\tau$; the resulting nonlinear time-discrete system is solved by linearizing the mobilities and the source and applying a Schauder fixed-point argument. A discrete energy inequality gives bounds independent of the time step, allowing the passage to the limit $\tau\to0$.
    \item[(3)] We derive energy and entropy estimates for the non-degenerate solutions that are uniform in $\varepsilon$. Choosing an appropriate test function provides an $H^2$-bound on the phase fields.
    \item[(4)] We pass to the limit $\varepsilon\to0$. Using compactness together with the factorization of the fluxes and of the exchange source through an appropriate trace inequality, we identify the limit fluxes $\bj$, $\bj_m$ and the source $s$, and we verify that the limit tuple is a weak solution in the sense of Definition~\ref{def:weak_sol}, with $0\le\phi,\phi_m\le1$ a.e.
\end{itemize}

\section{Energy functional and formal a priori estimate} 
As our main result is based on the combination of two different a priori estimates, we first report the formal calculations that yield the required bounds. We start by examining the time derivative of the energy functional \eqref{energy_fun} along solutions. We obtain
\begin{align*}
    \frac{\dd}{\dd t}F[\phi,\phi_m](t)
    = {}& \int_V \big(f'(\phi)-\kappa\Delta \phi\big)\partial_t \phi \,dx
      + \int_{\partial V} \big(\kappa \nabla \phi \cdot \bn + \Omega'(\cdot,\phi)\big)\partial_t \phi \,d\sigma \\
    &+ \int_m \big(f_m'(\phi_m) - \kappa_m\Delta_\| \phi_m\big)\partial_t \phi_m \,d\sigma
      + \int_{\partial m} \kappa_m \nabla_\|\phi_m\cdot\bt\,\partial_t\phi_m \,d\sigma \\
    = {}& \int_V \mu\, \nabla\cdot \big(\lambda(\phi)\nabla \mu\big)\,dx
      + \int_m \mu_m \Big(\nabla_\|\cdot \big(\lambda_m(\phi_m)\nabla_\| \mu_m\big) - s\Big) \,d\sigma \\
    = {}& -\int_V \lambda(\phi)|\nabla\mu|^2 \,dx + \int_m \mu\, s \,d\sigma
      - \int_m \lambda_m(\phi_m)|\nabla_\|\mu_m|^2 \,d\sigma - \int_m\mu_m s \,d\sigma,
\end{align*}
where both boundary integrals in the first line vanish by \eqref{eq:bc_wetting} and by $\nabla_\|\phi_m\cdot\bt=0$ on $\partial m$, respectively. In the last step we used $\lambda(\phi)\nabla\mu\cdot\bn = -\bj\cdot\bn = s$ on $m$, $\lambda(\phi)\nabla\mu\cdot\bn=0$ on $\partial V\setminus m$, and $\bj_m\cdot\bt=0$ on $\partial m$.
Using the definition of $s$, we estimate the term involving the source on the right-hand side as follows:
\begin{align*}
    \int_m (\mu-\mu_m) s\,d\sigma 
      = & -k_0\int_m \lambda(\phi)\lambda_m(\phi_m)(\mu-\mu_m)^2\, d\sigma - k_0 \int_m\lambda(\phi)\lambda_m(\phi_m)\mu_{\mathrm{act}}(\phi)(\mu-\mu_m)\, d\sigma \\
    \le & k_0\left(\frac{1}{2}-1\right)\int_m \lambda(\phi)\lambda_m(\phi_m)(\mu-\mu_m)^2\, d\sigma  +\frac{k_0}{2}\int_m \lambda(\phi)\lambda_m(\phi_m)\mu_{\mathrm{act}}(\phi)^2\, d\sigma.
\end{align*}
Since the last term is uniformly bounded, using $0\le\phi\le1$ and \eqref{ass:mu_act}, we have:
\begin{equation}\label{eq:apriori_energy}
     \frac{\dd}{\dd t}F[\phi,\phi_m](t) + \int_V \lambda(\phi)|\nabla\mu|^2\,dx + \int_m \lambda_m(\phi_m)|\nabla_\|\mu_m|^2\,d\sigma
      +\frac{k_0}{2} \int_m \lambda(\phi)\lambda_m(\phi_m)(\mu-\mu_m)^2\,d\sigma \le C.
\end{equation}
Integrating the above inequality over $(0,t)$ and use that $F$ is bounded from below, because $f,f_m$ are continuous on $[0,1]$ and $|\Omega(x,u)|\le|\omega|$ for $u\in[0,1]$ yields for all $t\in(0,T)$,
\begin{equation}\label{eq:formal_energy_bound}
\begin{aligned}
&\frac\kappa2\|\nabla\phi(t)\|^2+\frac{\kappa_m}2\|\nabla_\|\phi_m(t)\|^2\\
&+\int_0^t\!\Big(\int_V\lambda(\phi)|\nabla\mu|^2\,dx+\int_m\lambda_m(\phi_m)|\nabla_\|\mu_m|^2\,d\sigma+\frac{k_0}{2}\int_m\lambda(\phi)\lambda_m(\phi_m)(\mu-\mu_m)^2\,d\sigma\Big)\le C_E.
\end{aligned}
\end{equation}

To obtain $H^2$-bounds, we use an entropy estimate in the spirit of \cite{ElliottGarcke1996}. Let $\Psi,\Psi_m:(0,1)\to[0,\infty)$ be as defined in \eqref{def:Psi}. 
Then \eqref{ass:struct_entropy} reads as $\lambda|\Psi'|^2\le C_0$ and $\lambda_m|\Psi_m'|^2\le C_0$ on $(0,1)$. 
Assuming, formally, that $0<\phi,\phi_m<1$, we test \eqref{eq:phi} with $\Psi'(\phi)$. Since $\lambda\Psi''=1$ and $\lambda(\phi)\nabla\mu\cdot\bn=s$ on $m$, we obtain
\begin{equation*}
    \frac{\dd}{\dd t}\int_V\Psi(\phi)\,dx=-\int_V\nabla\mu\cdot\nabla\phi\,dx+\int_m s\,\Psi'(\phi)\,d\sigma .
\end{equation*}
Integrating by parts twice, using $\mu=-\kappa\Delta\phi+f'(\phi)$ and the boundary condition \eqref{eq:bc_wetting}, we find
\begin{equation}\label{eq:formal_entropy_bulk}
    \frac{\dd}{\dd t}\int_V\Psi(\phi)\,dx+\int_V\big(\kappa|\Delta\phi|^2+f''(\phi)|\nabla\phi|^2\big)\,dx
    =\frac{\omega}{\kappa}\int_{\partial V}\mathbb{1}_m^\ell\lambda(\phi)\big(\mu-f'(\phi)\big)\,d\sigma+\int_m s\,\Psi'(\phi)\,d\sigma .
\end{equation}
Note that $\mu-f'(\phi)=-\kappa\Delta\phi$. We keep the boundary term in the above form, since the trace of $\Delta\phi$ on $\partial V$ is not defined for $\phi\in H^2(V)$, whereas $\lambda(\phi)\mu$ can be controlled in $W^{1,1}(V)$ by means of the energy dissipation, see \eqref{eq:apriori_trace} below.
Analogously, testing \eqref{eq:phi_m} with $\Psi_m'(\phi_m)$ and using $\nabla_\|\phi_m\cdot\bt=0$ on $\partial m$ gives
\begin{equation}\label{eq:formal_entropy_mem}
    \frac{\dd}{\dd t}\int_m\Psi_m(\phi_m)\,d\sigma+\int_m\big(\kappa_m|\Delta_\|\phi_m|^2+f_m''(\phi_m)|\nabla_\|\phi_m|^2\big)\,d\sigma
    =-\int_m s\,\Psi_m'(\phi_m)\,d\sigma .
\end{equation}
We now estimate the right-hand sides. By \eqref{ass:struct_compat}, $0\le\mathbb{1}_m^\ell\le1$ and $\operatorname{supp}\mathbb{1}_m^\ell\subset\overline m$,
\[
    \frac{|\omega|}{\kappa}\int_{\partial V}\mathbb{1}_m^\ell\,|\lambda(\phi)f'(\phi)|\,d\sigma\le\frac{|\omega|C_0|m|}{\kappa}.
\]
For the exchange terms, Young's inequality, $\lambda,\lambda_m\le1$, \eqref{ass:mu_act} and \eqref{ass:struct_entropy} yield
\begin{align*}
    \int_m s\big(\Psi'(\phi)-\Psi_m'(\phi_m)\big)\,d\sigma
    &\le\frac{k_0}{2}\int_m\lambda(\phi)\lambda_m(\phi_m)\big(\mu_m-\mu-\mu_{\rm act}(\phi)\big)^2d\sigma
     \\
     &+\frac{k_0}{2}\int_m\lambda(\phi)\lambda_m(\phi_m)\big(\Psi'(\phi)-\Psi_m'(\phi_m)\big)^2d\sigma\\
    &\le k_0\int_m\lambda(\phi)\lambda_m(\phi_m)(\mu_m-\mu)^2\,d\sigma+k_0\big(\chi_{\rm act}^2+2C_0\big)|m| .
\end{align*}
Adding \eqref{eq:formal_entropy_bulk} and \eqref{eq:formal_entropy_mem}, inserting these bounds and integrating over $(0,t)$, we arrive at
\begin{equation}\label{eq:apriori_test_est}
\begin{aligned}
    &\int_V \Psi(\phi(t))\,dx + \int_m \Psi_m(\phi_m(t))\,d\sigma
    +\int_{V_t} \big(\kappa |\Delta\phi|^2+f''(\phi)|\nabla\phi|^2 \big)\,dx\,dt\\
    &+\int_{m_t} \big(\kappa_m |\Delta_\|\phi_m|^2+f_m''(\phi_m)|\nabla_\|\phi_m|^2 \big)\,d\sigma\,dt\\
    &\quad\le \int_V \Psi(\phi_0)\,dx + \int_m \Psi_m(\phi_{m,0})\,d\sigma + C_1 t\\
    &+ k_0\int_{m_t} \lambda(\phi)\lambda_m(\phi_m)(\mu_m-\mu)^2\,d\sigma\,dt
    +\frac{|\omega|}{\kappa}\int_{\partial V_t}|\lambda(\phi)\mu|\,d\sigma\,dt,
\end{aligned}
\end{equation}
with $C_1:=\big(|\omega|C_0/\kappa+k_0(\chi_{\rm act}^2+2C_0)\big)|m|$. After integration in time, the exchange term on the right-hand side is bounded by \eqref{eq:formal_energy_bound}. It remains to control the boundary term. 
We have
\[
    \lambda(\phi)\mu=-\kappa\lambda(\phi)\Delta\phi+(\lambda f')(\phi),
    \qquad
    \nabla\big(\lambda(\phi)\mu\big)=\lambda(\phi)\nabla\mu+\lambda'(\phi)\big(-\kappa\Delta\phi+f'(\phi)\big)\nabla\phi .
\]
By \eqref{ass:lam_lip} and $\lambda\in C^1(0,1)$, we have $|\lambda'|\le L_\lambda$ on $(0,1)$. Using $0\le\lambda\le1$, \eqref{ass:struct_compat}, the Cauchy-Schwarz inequality and, for the last term, \eqref{ass:onf} in the form $|f'|\le\sqrt{C_f}\,(1+c_f+f'')^{1/2}$, we find
\begin{equation}\label{eq:W11_bound}
\begin{aligned}
    \|\lambda(\phi)\mu\|_{W^{1,1}(V)}
    \le{}& C_0|V|+\kappa|V|^{1/2}\|\Delta\phi\|_{L^2(V)}+|V|^{1/2}\Big(\int_V\lambda(\phi)|\nabla\mu|^2\,dx\Big)^{1/2}\\
    &+L_{\lambda}\kappa\|\Delta\phi\|_{L^2(V)}\|\nabla\phi\|_{L^2(V)}\\
    &+L_{\lambda}\sqrt{C_f}\,|V|^{1/2}\Big(\int_V\big(1+c_f+f''(\phi)\big)|\nabla\phi|^2\,dx\Big)^{1/2}.
\end{aligned}
\end{equation}
By the trace inequality (with constant $C_{\rm tr}$) applied to $\lambda(\phi)\mu$, and Young's inequality, we therefore obtain
\begin{equation}\label{eq:apriori_trace}
\begin{aligned}
    \frac{|\omega|}{\kappa}\int_{\partial V}|\lambda(\phi)\mu|\,d\sigma
    \le{}& \frac14\Big(\kappa\|\Delta\phi\|^2_{L^2(V)}+\int_V\big(1+c_f+f''(\phi)\big)|\nabla\phi|^2\,dx\Big)\\
    &+C_2\Big(1+\|\nabla\phi\|^2_{L^2(V)}+\int_V\lambda(\phi)|\nabla\mu|^2\,dx\Big),
\end{aligned}
\end{equation}
where $C_2$ depends only on $|\omega|$, $\kappa$, $C_{\rm tr}$, $|V|$, $C_0$, $C_f$ and $L_{\lambda}$. Note that no bound on $f'(\phi)$ in $L^2(V)$ is required, which would not be available for the logarithmic potential.

We now combine \eqref{eq:apriori_test_est} and \eqref{eq:apriori_trace}. To this end, we write $f''=(1+c_f+f'')-(1+c_f)$ and $f_m''=(1+c_f+f_m'')-(1+c_f)$, where without loss of generality $c_f$ also serves as the constant for $f_m$ in \eqref{ass:onf}, and we abbreviate
\[
    G(t):=\int_V\big(1+c_f+f''(\phi)\big)|\nabla\phi|^2\,dx\ge0,
    \qquad
    G_m(t):=\int_m\big(1+c_f+f_m''(\phi_m)\big)|\nabla_\|\phi_m|^2\,d\sigma\ge0 .
\]
Inserting \eqref{eq:apriori_trace}, integrated over $(0,t)$, into \eqref{eq:apriori_test_est} and absorbing the first term on its right-hand side into the left-hand side, we obtain for all $t\in(0,T)$
\begin{equation}\label{eq:formal_entropy_pre}
\begin{aligned}
    &\int_V\Psi(\phi(t))\,dx+\int_m\Psi_m(\phi_m(t))\,d\sigma
    +\frac34\int_0^t\big(\kappa\|\Delta\phi\|^2_{L^2(V)}+G\big)
    +\int_0^t\big(\kappa_m\|\Delta_\|\phi_m\|^2_{L^2(m)}+G_m\big)\\
    &\quad\le\int_V\Psi(\phi_0)\,dx+\int_m\Psi_m(\phi_{m,0})\,d\sigma+(C_1+C_2)\,t
    +k_0\int_{m_t}\lambda(\phi)\lambda_m(\phi_m)(\mu_m-\mu)^2\,d\sigma\,dt\\
    &\qquad+(1+c_f+C_2)\int_0^t\|\nabla\phi\|^2_{L^2(V)}
    +(1+c_f)\int_0^t\|\nabla_\|\phi_m\|^2_{L^2(m)}
    +C_2\int_{V_t}\lambda(\phi)|\nabla\mu|^2\,dx\,dt .
\end{aligned}
\end{equation}
Apart from the initial entropies, every term on the right-hand side is controlled by \eqref{eq:formal_energy_bound}: the exchange term is bounded by $k_0C_E/\frac{k_0}{2}$, the last term by $C_2C_E$, and the gradient terms via $\int_0^t\|\nabla\phi\|^2_{L^2(V)}\le 2TC_E/\kappa$ and $\int_0^t\|\nabla_\|\phi_m\|^2_{L^2(m)}\le 2TC_E/\kappa_m$. Since all terms on the left-hand side are nonnegative, we conclude
\begin{equation}\label{eq:formal_entropy_bound}
\begin{aligned}
    &\sup_{t\in(0,T)}\Big(\int_V\Psi(\phi(t))\,dx+\int_m\Psi_m(\phi_m(t))\,d\sigma\Big)\\
    &\quad+\int_0^T\Big(\kappa\|\Delta\phi\|^2_{L^2(V)}+\kappa_m\|\Delta_\|\phi_m\|^2_{L^2(m)}+G+G_m\Big)\,dt\le C_\Psi,
\end{aligned}
\end{equation}
where $C_\Psi$ depends only on $T$, $C_E$, $\int_V\Psi(\phi_0)\,dx$, $\int_m\Psi_m(\phi_{m,0})\,d\sigma$ and the constants in the assumptions. Note that no Gronwall argument is needed, since after using \eqref{eq:formal_energy_bound} the right-hand side of \eqref{eq:formal_entropy_pre} contains neither entropy nor second-order terms.

The rest of the paper is organized as follows: in Section~\ref{sec:nondeg} we treat the non-degenerate case: we introduce the semi-implicit time discretization, prove solvability of the time-discrete problem via linearization and a fixed-point argument, establish a uniform discrete energy inequality, and pass to the limit $\tau\to0$ to obtain weak solutions of the regularized continuous problem. In Section~\ref{sec:deg} we address the degenerate case: we set up the $\varepsilon$-regularization, derive energy and entropy estimates uniform in $\varepsilon$, prove the physical bounds on the phase fields, and pass to the limit $\varepsilon\to0$ to prove Theorem~\ref{thm:main_existence}. Finally, the Appendix collects the proofs of the technical lemmas: the Babuška–Lax–Milgram argument for the linearized problem, the Schauder fixed-point argument, and an elliptic regularity result adapted to our boundary conditions.

\section{Non-degenerate mobilities}\label{sec:nondeg}
\subsection{Weak formulation and time discretization}
Our analysis starts by considering a non-degenerate version of \eqref{eq:phi}-\eqref{eq:chem_pot}. 
We consider mobilities $\lambda, \lambda_m \in C^{0,1}(\R; \R^+)$, with Lipschitz constants $L_\lambda$ and $L_{\lambda_m}$, in the bulk and on the surface, respectively, and we assume that there exists $b>0$ such that 
\begin{equation}\label{ass_lam_nonde}
    b \le \lambda(u), \lambda_m(u) \le 1 \quad \text{for all } u \in \R. 
\end{equation}
Additionally, we assume that the free energies $f, f_m$ for the bulk and surface densities satisfy $f, f_m \in C^{1,1}(\R; \R)$ and there exist constants $c_0,c_1, c_2, c_3 > 0$ such that 
\begin{equation}\label{ass:f_nonde}
\begin{aligned}
    &|f'(u)|, |f_m'(u)| \le c_1 |u| + c_2, \;  f(u), f_m(u) \ge c_0|u|^2-c_3\JP{,}\\
    &L_{f'}=\|f''\|_{L^\infty(\R)},\quad\text{and}\quad L_{f_m'}\coloneq\|f_m''\|_{L^\infty(\R)}.
\end{aligned}
\end{equation}
Note that the assumptions above differ from \eqref{ass:lam_de}-\eqref{ass:mu_act} and they will be applied to the regularized quantities of Section \ref{sec:deg}. With a slight abuse of notation, we are calling the constants $c_i$, but they are in general different from the ones in \eqref{ass:lam_de}-\eqref{ass:mu_act}.
\begin{lem}\label{lem:F_lower}
Let $f,f_m:\R\to\R$ be measurable with
\begin{equation}\label{eq:F_lower_ass}
    f(u),\,f_m(u)\ge c_0u^2-c_3\qquad\text{for all }u\in\R,
\end{equation}
for some constants $c_0,c_3>0$, let $\lambda:\R\to[0,1]$ be measurable, and let $\Omega$ be given by \eqref{def:Omega} with this $\lambda$. Then, for all $\phi\in H^1(V)$ and $\phi_m\in H^1(m)$,
\begin{equation}\label{eq:F_lower}
    F[\phi,\phi_m]\ge c_{\rm low}\Big(\|\phi\|^2_{H^1(V)}+\|\phi_m\|^2_{H^1(m)}\Big)-C_{\rm low},
\end{equation}
where
\[
    c_{\rm low}:=\tfrac12\min\big\{c_0,\tfrac\kappa2,\tfrac{\kappa_m}2\big\},\qquad
    C_{\rm low}:=c_3\big(|V|+|m|\big)+\frac{|\omega|^2C_{\rm tr}^2|V|}{2\min\{c_0,\kappa/2\}},
\]
and $C_{\rm tr}$ denotes the constant in the $L^1$ trace inequality. In particular, $c_{\rm low}$ and $C_{\rm low}$ do not depend on a lower bound or on the Lipschitz constant of $\lambda$.
\end{lem}
\begin{proof}
Since $0\le\mathbb{1}_m^\ell\le1$, $0\le\lambda\le1$ and $\Omega(x,0)=0$, we have $|\Omega(x,u)|\le|\omega||u|$. By the trace inequality, the Cauchy-Schwarz inequality and Young's inequality, for every $\delta>0$,
\[
    \int_{\partial V}\Omega(\cdot,\phi)\,d\sigma\ge-|\omega|\,\|\phi\|_{L^1(\partial V)}\ge-|\omega|C_{\rm tr}|V|^{1/2}\|\phi\|_{H^1(V)}\ge-\delta\|\phi\|^2_{H^1(V)}-\frac{|\omega|^2C_{\rm tr}^2|V|}{4\delta}.
\]
Together with \eqref{eq:F_lower_ass}, this gives
\[
    F[\phi,\phi_m]\ge\big(\min\{c_0,\tfrac\kappa2\}-\delta\big)\|\phi\|^2_{H^1(V)}+\min\{c_0,\tfrac{\kappa_m}2\}\|\phi_m\|^2_{H^1(m)}-c_3\big(|V|+|m|\big)-\frac{|\omega|^2C_{\rm tr}^2|V|}{4\delta},
\]
and the choice $\delta:=\frac12\min\{c_0,\frac\kappa2\}$ yields \eqref{eq:F_lower}.
\end{proof}
We state below the definition of the weak solutions we are looking for in the case of non-degenerate mobilities.

\begin{defn}\label{def:weak_reg}
Let $T>0$ be given. Consider $\phi_0$ and $\phi_{m,0}$ as in \eqref{ass:initial}. We call a tuple $(\phi, \phi_m, \mu, \mu_m)$ a weak solution to the regularized problem if 
\begin{align*}
    \phi &\in L^2(0,T; H^1(V)) \cap H^1(0,T; (H^1)'(V)), \quad \mu \in L^2(0,T; H^1(V)), \\
    \phi_m &\in L^2(0,T; H^1(m)) \cap H^1(0,T; (H^1)'(m)), \quad \mu_m \in L^2(0,T; H^1(m)),
\end{align*}
and for any $\xi, \eta \in H^1(V)$ and $\zeta, \theta \in H^1(m)$, it holds that 
\begin{align}
    \int_V \partial_t\phi\xi\,dx &= -\int_V \lambda(\phi)\nabla \mu \cdot \nabla \xi\,dx + \int_m s \xi\,d\sigma, \label{weak_phi}\\
    \int_V \mu \eta\,dx & = \kappa \int_V\nabla \phi\cdot \nabla \eta \,dx+ \int_V f'(\phi) \eta\,dx + \int_{\partial V} \Omega'(\cdot, \phi)\eta\,d\sigma, \label{weak_mu}\\
    \int_m \partial_t\phi_m\zeta\,d\sigma &= -\int_m \lambda_m(\phi_m)\nabla_\| \mu_m \cdot \nabla_\| \zeta\,d\sigma - \int_m s \zeta\,d\sigma, \label{weak_phim}\\
    \int_m \mu_m \theta\,d\sigma & = \kappa_m \int_m\nabla_\| \phi_m\cdot \nabla_\| \theta\,d\sigma + \int_m f_m'(\phi_m)\theta\,d\sigma, \label{weak_mum}
\end{align}
with $s = k_0 \lambda(\phi)\lambda_m(\phi_m)\left(\mu_m - \mu - \mu_{\mathrm{act}}(\phi)\right)$ a.e. on $m_T$ and satisfying the initial conditions
\begin{equation}\label{eq:in_weak}
    \phi(0, x) = \phi_0(x) \quad \text{a.e. in } V \quad \text{and} \quad \phi_m(0, x) = \phi_{m,0}(x) \quad \text{a.e. on } m.
\end{equation}
\end{defn}
For a given $T>0$, consider a time-step $\tau>0$ and introduce $t_n = n\tau$ for $n=0,\ldots,N$, with $t_N = \tau N = T$ for some $N \in \mathbb{N}$. We ensure the initial conditions by setting
\begin{equation*}
    \phi^0(x) = \phi_0(x) \quad \text{a.e. in } V \quad \text{and} \quad \phi_m^0(x) = \phi_{m,0}(x) \quad \text{a.e. on } m.
\end{equation*}
We now consider the following iterative time-discrete version of \eqref{weak_phi}-\eqref{weak_mum}. Including additional stabilization terms, that vanish in the limit, we obtain
\begin{align}
    \int_V \frac{\phi^{n+1}-\phi^n}{\tau}\xi\,dx &= -\int_V \lambda(\phi^{n+1})\nabla \mu^{n+\frac{1}{2}} \cdot \nabla \xi\,dx + \int_m s^{n+\frac{1}{2}} \xi\,d\sigma, \label{disc_weak_phi}\\
    \int_V \mu^{n+\frac{1}{2}} \eta\,dx & = \kappa \int_V\nabla \phi^{n+1}\cdot \nabla \eta\,dx + \int_V f'(\phi^n) \eta\,dx + \int_{\partial V} \Omega'(\cdot, \phi^{n+1})\eta\,d\sigma \nonumber\\
    &\quad {}+ K\int_V(\phi^{n+1}-\phi^n)\eta\,dx + K_{\partial V}\int_{\partial V}(\phi^{n+1}-\phi^n)\eta\,d\sigma, \label{disc_weak_mu}\\
    \int_m \frac{\phi_m^{n+1}-\phi_m^n}{\tau}\zeta\,d\sigma &= -\int_m \lambda_m(\phi_m^{n+1})\nabla_\| \mu_m^{n+\frac{1}{2}} \cdot \nabla_\| \zeta\,d\sigma - \int_m s^{n+\frac{1}{2}} \zeta\,d\sigma, \label{disc_weak_phim}\\
    \int_m \mu_m^{n+\frac{1}{2}} \theta\,d\sigma & = \kappa_m \int_m\nabla_\| \phi_m^{n+1}\cdot \nabla_\| \theta\,d\sigma + \int_m f_m'(\phi_m^n)\theta\,d\sigma {}+ K_m\int_m(\phi_m^{n+1}-\phi_m^n)\theta\,d\sigma, \label{disc_weak_mum}
\end{align}
where $s^{n+\frac{1}{2}} = k_0\lambda(\phi^{n+1})\lambda_m(\phi_m^{n+1})(\mu_m^{n+\frac{1}{2}} - \mu^{n+\frac{1}{2}} - \mu_{\mathrm{act}}(\phi^n)),$
and where the constants $K,\,K_{\partial V}$ and $K_m$ are chosen such that 
\begin{equation*}
    K\ge \frac{L_{f'}}{2},\quad K_{\partial V}\ge \frac{L_{\Omega'}}{2}\, \mbox{ and } \,K_m\ge \frac{L_{f_m'}}{2}, \mbox{ with } L_{\Omega'}=|\omega|L_\lambda.
\end{equation*}

To establish the existence of a weak solution to the coupled, non-linear time-discrete system \eqref{disc_weak_phi}-\eqref{disc_weak_mum}, we employ a two-step strategy based on a linearization procedure followed by a topological fixed-point argument.
The main challenge lies in the non-linear coupling and the lack of standard symmetric coercivity of the underlying bilinear form. To this end, we consider the following linearized problem: for fixed $\tilde \phi \in H^1(V)$ and $\tilde \phi_m \in H^1(m)$, and given the solutions from the previous time step $\phi^n \in H^1(V)$ and $\phi_m^n \in H^1(m)$, we seek $(\phi, \mu) \in H^1(V) \times H^1(V)$ and $(\phi_m, \mu_m) \in H^1(m) \times H^1(m)$ such that:
\begin{align}
    \int_V \frac{\phi-\phi^n}{\tau}\xi \,dx &= -\int_V \lambda(\tilde\phi)\nabla \mu \cdot \nabla \xi \,dx + \int_m \tilde s^n \xi \,d\sigma, \label{weak_phi_lin}\\
    \int_V \mu \eta \,dx & = \kappa \int_V\nabla \phi\cdot \nabla \eta \,dx + \int_V f'(\phi^n) \eta \,dx +\int_{\partial V} \Omega'(\cdot, \tilde\phi)\eta \,d\sigma\nonumber\\
    &\quad {}+ K\int_V(\phi-\phi^n)\eta\,dx + K_{\partial V}\int_{\partial V}(\phi-\phi^n)\eta\,d\sigma, \label{weak_mu_lin}\\
    \int_m \frac{\phi_m-\phi_m^n}{\tau}\zeta \,d\sigma &= -\int_m \lambda_m(\tilde\phi_m)\nabla_\| \mu_m \cdot \nabla_\| \zeta \,d\sigma - \int_m \tilde s^n \zeta \,d\sigma, \label{weak_phim_lin}\\
    \int_m \mu_m \theta \,d\sigma & = \kappa_m \int_m\nabla_\| \phi_m\cdot \nabla_\| \theta \,d\sigma + \int_m f_m'(\phi_m^n)\theta \,d\sigma {}+ K_m\int_m(\phi_m-\phi_m^n)\theta\,d\sigma, \label{weak_mum_lin}
\end{align}
for every $\xi, \eta \in H^1(V)$ and $\zeta, \theta \in H^1(m)$, where the linearized source term $\tilde s^n$ is defined as:
\[
\tilde s = k_0 \lambda(\tilde\phi)\lambda_m(\tilde\phi_m)\left(\mu_m - \mu - \mu_{\mathrm{act}}(\phi^n)\right).
\]

In the next Lemma we state the existence of solutions for the linearized problem \eqref{weak_phi_lin}-\eqref{weak_mum_lin}. The proof makes use of the classical Babuška–Lax–Milgram Theorem and is postponed to Appendix \ref{app:BLM}. 
\begin{lem} \label{lem:disc_exist}
    Fix $\tilde \phi\in H^1(V)$ and $\tilde \phi_m\in H^1(m)$. Consider $\lambda,\lambda_m$ and $f, f_m$ under assumptions \eqref{ass_lam_nonde} and \eqref{ass:f_nonde} respectively. Given $\tau > 0$, $\phi^n \in H^1(V)$, and $\phi_m^n \in H^1(m)$, there exist unique solutions 
    \begin{equation*}
     \phi^{n+1} \in H^1(V), \phi_m^{n+1} \in H^1(m), \mu^{n+\frac{1}{2}} \in H^1(V),\,\mbox{ and }\,\mu_m^{n+\frac{1}{2}} \in H^1(m)
     \end{equation*}
     to the system \eqref{weak_phi_lin}-\eqref{weak_mum_lin} for every $\xi, \eta \in H^1(V)$ and $\zeta, \theta \in H^1(m)$.
\end{lem}

By the construction in the previous Lemma, the solutions belong to the product space
\[
\mathcal{X} \coloneq H^1(V) \times H^1(m) \times H^1(V) \times H^1(m).
\]
In what follows, we denote a generic element in $\mathcal{X}$ by $X = (\phi, \phi_m, \mu, \mu_m)$. The existence of a solution to the original non-linear time-discrete system then follows directly by Schauder's fixed-point theorem.
The proof is postponed to Appendix \ref{app:Schauder}.

\begin{lem}\label{lem:fixed_point}
Let $\tau > 0$ be fixed and  consider $\lambda,\lambda_m$ and $f, f_m$ under assumptions \eqref{ass_lam_nonde} and \eqref{ass:f_nonde} respectively. Let $\phi^n \in H^1(V)$ and $\phi^n_m \in H^1(m)$ be given. There exists at least one solution 
\begin{equation*}
    X^{n+1} = (\phi^{n+1},\phi_m^{n+1}, \mu^{n+\frac{1}{2}}, \mu_m^{n+\frac{1}{2}}) \in \mathcal{X}
\end{equation*}  
to the time-discrete non-linear system \eqref{disc_weak_phi}-\eqref{disc_weak_mum}.
\end{lem}

Having established the existence of a solution to the time-discrete system for any fixed $\tau > 0$, the next step is to show that these discrete solutions converge to a weak solution of the original continuous system as the time step $\tau \to 0$ in the sense of Definition \ref{def:weak_reg}. 

The main obstacle is that the bounds obtained in the previous lemmas depend on $\tau$ and may degenerate as the time step approaches zero, see Appendices \ref{app:BLM} and \ref{app:Schauder}. To overcome this limitation, we establish a discrete energy inequality that serves as the discrete counterpart to the continuous energy dissipation law of the system. 

\begin{lem}\label{lem:disc_energy} 
The sequence $\left\{X^{n}\right\}_{n\ge 0}$ obtained in Lemma \ref{lem:fixed_point} satisfies, for all $0 \le k \le N-1$ the following uniform estimate:
\begin{equation*} \label{uni_energy}
\begin{aligned}
    &\int_V |\nabla\phi^{k+1}|^2\,dx + \int_m |\nabla_{\parallel}\phi_m^{k+1}|^2\,d\sigma \\
    &+ \sum_{0\le n\le k} \tau \left(\int_V |\nabla \mu^{n+\frac{1}{2}} |^2\,dx +  \int_m |\nabla_{\parallel} \mu_m^{n+\frac{1}{2}} |^2\,d\sigma + \int_m |\mu_m^{n+\frac{1}{2}} - \mu^{n+\frac{1}{2}}|^2\,d\sigma\right) \le C 
\end{aligned}
\end{equation*}
where $C > 0$ is a constant independent of $\tau$ and $k$. 
Moreover, the following uniform estimates hold:
\begin{align*}
    &\|\phi^{k+1}\|_{L^2(V)}^2
    + \|\phi_m^{k+1}\|_{L^2(m)}^2 \le C,\\
    &\sum_{0\le n\le k}\tau
    \left(
        \|\mu^{n+\frac12}\|_{L^2(V)}^2
        + \|\mu_m^{n+\frac12}\|_{L^2(m)}^2
    \right) \le C,
\end{align*}
where $C>0$ is again independent of $\tau$ and $k$.

\end{lem}

\begin{proof}
    Let $(\phi^{n+1}, \mu^{n+\frac{1}{2}}) \in H^1(V)\times H^1(V)$ and $(\phi_m^{n+1}, \mu_m^{n+\frac{1}{2}}) \in H^1(m)\times H^1(m)$ solve \eqref{disc_weak_phi}-\eqref{disc_weak_mum} corresponding to a given $\tau > 0$. We aim to derive a discrete counterpart of the energy dissipation law. 
    
    We test \eqref{disc_weak_phi} with $-\mu^{n+\frac{1}{2}}$ and \eqref{disc_weak_mu} with $\frac{\phi^{n+1}-\phi^{n}}{\tau}$ and add them together in order to have
    \begin{equation}\label{disc_bulk_test}
        \begin{aligned}
    0 =& \int_V \lambda(\phi^{n+1})|\nabla\mu^{n+\frac{1}{2}}|^2\,dx - \int_m s^{n+\frac{1}{2}}\,\mu^{n+\frac{1}{2}}\,d\sigma
    +\kappa\int_V \nabla\phi^{n+1}\cdot\frac{\nabla(\phi^{n+1}-\phi^{n})}{\tau}\,dx
     \\
    &  + \int_V f'(\phi^n)\frac{\phi^{n+1}-\phi^{n}}{\tau}\,dx + \int_{\partial V} \Omega'(\cdot,\phi^{n+1})\frac{\phi^{n+1}-\phi^{n}}{\tau}\,d\sigma\\
    & {}+\frac{K}{\tau}\|\phi^{n+1}-\phi^n\|^2_{L^2(V)}+\frac{K_{\partial V}}{\tau}\|\phi^{n+1}-\phi^n\|^2_{L^2(\partial V)}.
\end{aligned}
    \end{equation}

Similarly, we test \eqref{disc_weak_phim} with $- \mu_m^{n+\frac{1}{2}}$ and \eqref{disc_weak_mum} with $\frac{\phi_m^{n+1}-\phi_m^{n}}{\tau}$ and add them to obtain
\begin{equation}\label{disc_mem_test}
    \begin{aligned}
    0 =& \int_m \lambda_m(\phi_m^{n+1})|\nabla_{\parallel}\mu_m^{n+\frac{1}{2}}|^2\,d\sigma + \int_m s^{n+\frac{1}{2}}\,\mu_m^{n+\frac{1}{2}}\,d\sigma
    +\kappa_m\int_m \nabla_{\parallel}\phi_m^{n+1}\cdot\frac{\nabla_{\parallel}(\phi_m^{n+1}-\phi_m^{n})}{\tau}\,d\sigma  \\
    &  + \int_m f_m'(\phi_m^n)\frac{\phi_m^{n+1}-\phi_m^{n}}{\tau}\,d\sigma{}+\frac{K_m}{\tau}\|\phi_m^{n+1}-\phi_m^n\|^2_{L^2(m)}. 
\end{aligned}
\end{equation}

We then use the algebraic identity $a(a-b)=\frac{1}{2}\left(a^2-b^2+(a-b)^2\right)$ to derive
\begin{align*}
    \int_V \nabla\phi^{n+1} \cdot \frac{\nabla(\phi^{n+1}-\phi^{n})}{\tau}\,dx &= \frac{1}{2\tau} \int_V \left(|\nabla\phi^{n+1}|^2-|\nabla\phi^{n}|^2\right)dx + \frac{1}{2\tau}\int_V |\nabla\phi^{n+1}-\nabla \phi^n|^2\,dx,\\
    \int_m \nabla_{\parallel}\phi_m^{n+1} \cdot \frac{\nabla_{\parallel}(\phi_m^{n+1}-\phi_m^{n})}{\tau}\,d\sigma &= \frac{1}{2\tau}\int_m \left(|\nabla_{\parallel}\phi_m^{n+1}|^2-|\nabla_{\parallel}\phi_m^{n}|^2\right)d\sigma \\
    &+ \frac{1}{2\tau}\int_m |\nabla_{\parallel}\phi_m^{n+1}-\nabla_{\parallel} \phi_m^n|^2\,d\sigma.
\end{align*}

We then sum \eqref{disc_bulk_test} and \eqref{disc_mem_test} to get:
\begin{equation}\label{eq:disc_energy_sum}
    \begin{aligned} 
    & \int_V f'(\phi^n)\frac{\phi^{n+1}-\phi^{n}}{\tau}\,dx + \frac{\kappa}{2\tau} \int_V \left(|\nabla\phi^{n+1}|^2-|\nabla\phi^{n}|^2\right)dx + \int_m f_m'(\phi_m^n)\frac{\phi_m^{n+1}-\phi_m^{n}}{\tau}\,d\sigma\\
    & + \frac{\kappa_m}{2\tau}\int_m \left(|\nabla_{\parallel}\phi_m^{n+1}|^2-|\nabla_{\parallel}\phi_m^{n}|^2\right)d\sigma +\int_{\partial V} \Omega'(\cdot, \phi^{n+1}) \frac{\phi^{n+1}-\phi^{n}}{\tau}\,d\sigma\\
    & {}+\frac{K}{\tau}\|\phi^{n+1}-\phi^n\|^2_{L^2(V)}+\frac{K_{\partial V}}{\tau}\|\phi^{n+1}-\phi^n\|^2_{L^2(\partial V)}+\frac{K_m}{\tau}\|\phi_m^{n+1}-\phi_m^n\|^2_{L^2(m)}\\
    & + \int_V \lambda(\phi^{n+1})|\nabla\mu^{n+\frac{1}{2}}|^2\,dx+ \int_m \lambda_m(\phi_m^{n+1})|\nabla_{\parallel}\mu_m^{n+\frac{1}{2}}|^2\,d\sigma\\
    &= \int_m s^{n+\frac{1}{2}} \left(\mu^{n+\frac{1}{2}}-\mu_m^{n+\frac{1}{2}}\right)d\sigma - \frac{\kappa}{2\tau}\int_V |\nabla\phi^{n+1}-\nabla \phi^n|^2\,dx - \frac{\kappa_m}{2\tau}\int_m |\nabla_{\parallel}\phi_m^{n+1}-\nabla_{\parallel} \phi_m^n|^2\,d\sigma.
\end{aligned}
\end{equation}

Estimating the active transport term as in the previous section, we have
\begin{align*}
    \int_m s^{n+\frac{1}{2}} \left(\mu^{n+\frac{1}{2}}-\mu_m^{n+\frac{1}{2}}\right)d\sigma &\le -\frac{k_0}{2}\int_m \lambda(\phi^{n+1})\lambda_m(\phi_m^{n+1})(\mu^{n+\frac{1}{2}}-\mu_m^{n+\frac{1}{2}})^2\,d\sigma \\
    &\quad + \chi_{\mathrm{act}}^2\frac{k_0}{2}\int_m \lambda(\phi^{n+1}) \lambda_m(\phi_m^{n+1}) |\phi^n|^2\,d\sigma,
\end{align*}
using Young's inequality and \eqref{ass:mu_act}. Next, we handle the non-linear potential differences. Since $f'$, $f_m'$ are Lipschitz by \eqref{ass:f_nonde}, and $\Omega'(\cdot,\cdot)$ is Lipschitz with constant $L_{\Omega'}=|\omega|L_\lambda$, Taylor's theorem yields purely quadratic remainder bounds:
\begin{align}
    \int_V \big(f(\phi^{n+1}) - f(\phi^n) - f'(\phi^n)(\phi^{n+1} - \phi^n)\big)\,dx &\le \frac{L_{f'}}{2} \|\phi^{n+1}-\phi^n\|_{L^2(V)}^2, \label{taylor_f}\\
    \int_m \big(f_m(\phi_m^{n+1}) - f_m(\phi_m^n) - f_m'(\phi_m^n)(\phi_m^{n+1} - \phi_m^n)\big)\,d\sigma &\le \frac{L_{f_m'}}{2} \|\phi_m^{n+1}-\phi_m^n\|_{L^2(m)}^2, \label{taylor_fm}\\
    \int_{\partial V} \big(\Omega(\cdot,\phi^{n+1}) - \Omega(\cdot, \phi^{n}) - \Omega'(\cdot, \phi^{n+1})(\phi^{n+1} - \phi^{n})\big)\,d\sigma &\le \frac{L_{\Omega'}}{2} \|\phi^{n+1}-\phi^n\|_{L^2(\partial V)}^2. \label{taylor_omega}
\end{align}
The remainder terms in these expansions are compensated by the stabilization terms. Thus, 
inserting the bounds \eqref{taylor_f}-\eqref{taylor_omega} into \eqref{eq:disc_energy_sum} and using the estimate of the source term above, we obtain
\begin{align*}
 &\frac{F[\phi^{n+1},\phi^{n+1}_m]-F[\phi^n,\phi^n_m]}{\tau}+\int_V\lambda(\phi^{n+1})|\nabla\mu^{n+\frac12}|^2\,dx+\int_m\lambda_m(\phi_m^{n+1})|\nabla_\|\mu_m^{n+\frac12}|^2\,d\sigma\\
 &\qquad+\frac{k_0}{2}\int_m\lambda(\phi^{n+1})\lambda_m(\phi_m^{n+1})\big(\mu^{n+\frac12}-\mu_m^{n+\frac12}\big)^2\,d\sigma\\
 &\quad\le\frac1{2\tau}\big(L_{f'}-2K\big)\|\phi^{n+1}-\phi^n\|^2_{L^2(V)}+\frac1{2\tau}\big(L_{\Omega'}-2K_{\partial V}\big)\|\phi^{n+1}-\phi^n\|^2_{L^2(\partial V)}\\
 &\qquad{}+\frac1{2\tau}\big(L_{f_m'}-2K_m\big)\|\phi_m^{n+1}-\phi_m^n\|^2_{L^2(m)}-\frac{\kappa}{2\tau}\|\nabla(\phi^{n+1}-\phi^n)\|^2_{L^2(V)}-\frac{\kappa_m}{2\tau}\|\nabla_\|(\phi_m^{n+1}-\phi_m^n)\|^2_{L^2(m)}\\
 &\qquad+\frac{k_0\chi_{\rm act}^2}{2}\|\phi^n\|^2_{L^2(m)} .
\end{align*}
Due to the stabilization added to the scheme, the first three terms on the right-hand side are non-positive, as well as the gradient terms.
We denote the total dissipation by:
\begin{align*}
    D[\mu^{n+\frac{1}{2}},\mu_m^{n+\frac{1}{2}}] \coloneq & \int_V \lambda(\phi^{n+1}) |\nabla \mu^{n+\frac{1}{2}}|^2\,dx \\
    &+ \int_m \lambda_m(\phi_m^{n+1}) |\nabla_{\parallel} \mu_m^{n+\frac{1}{2}}|^2\,d\sigma + \frac{k_0}{2} \int_m \lambda(\phi^{n+1}) \lambda_m(\phi_m^{n+1}) (\mu^{n+\frac{1}{2}}-\mu_m^{n+\frac{1}{2}})^2\,d\sigma.
\end{align*}
The energy inequality then reduces to:
\begin{align*}
    \frac{F[\phi^{n+1},\phi_m^{n+1}] - F[\phi^{n},\phi_m^{n}]}{\tau} + D[\mu^{n+\frac{1}{2}},\mu_m^{n+\frac{1}{2}}] \le \frac{k_0\chi_{\rm act}^2}{2}\|\phi^n\|^2_{L^2(m)}.
\end{align*}
By Lemma~\ref{lem:F_lower}, whose hypotheses hold by \eqref{ass:f_nonde} and \eqref{ass_lam_nonde}, and the trace theorem,
\begin{equation}\label{eq:trace_F}
 \|\phi^n\|^2_{L^2(m)}\le C_{\rm tr}\|\phi^n\|^2_{H^1(V)}\le \frac{C_{\rm tr}}{c_{\rm low}}\,\big(F[\phi^n,\phi_m^n]+C_{\rm low}\big),
\end{equation}
and we conclude
\begin{equation}\label{eq:one_step}
 \frac{F[\phi^{n+1},\phi_m^{n+1}] - F[\phi^{n},\phi_m^{n}] }{\tau}+D[\mu^{n+\frac{1}{2}},\mu_m^{n+\frac{1}{2}}] \le C\,F[\phi^{n},\phi_m^{n}]+C_3,
\end{equation}
with $C,C_3$ independent of $\tau$ and $n$. Multiplying by $\tau$, we find that the discrete energy increments are bounded by:
\begin{align*} 
    F[\phi^{n+1},\phi_m^{n+1}]  + \tau D[\mu^{n+\frac{1}{2}},\mu_m^{n+\frac{1}{2}}] \le (1+C\tau)F[\phi^{n},\phi_m^{n}]+C_3\tau.
\end{align*}
Iterating this inequality, the dissipation of step $n$ is multiplied by $(1+C\tau)^{k-n}\ge1$. Since $$D[\mu^{n+\frac{1}{2}},\mu_m^{n+\frac{1}{2}}]\ge0$$ and $(1+C\tau)^{k+1}\le e^{C(k+1)\tau}\le e^{CT}$ for $0\le k\le N-1$, this implies 
\begin{equation}\label{eq:gronwall_F}
 F[\phi^{k+1},\phi_m^{k+1}]+\sum_{n=0}^{k}\tau D[\mu^{n+\frac{1}{2}},\mu_m^{n+\frac{1}{2}}]\le e^{CT}\big(|F[\phi^{0},\phi_m^{0}]|+C_3T\big)=:C_T,
\end{equation}
constant $C_T$ is finite and independent of $\tau$ and $k$. By Lemma~\ref{lem:F_lower}, $$F[\phi^{k+1},\phi_m^{k+1}]\ge c_{\rm low}\big(\|\phi^{k+1}\|^2_{H^1(V)}+\|\phi_m^{k+1}\|^2_{H^1(m)}\big)-C_{\rm low}.$$ Together with \eqref{eq:gronwall_F}, this yields the bounds on $\phi^{k+1}$, $\phi_m^{k+1}$ and $$\sum_{n=0}^k\tau D[\mu^{n+\frac{1}{2}},\mu_m^{n+\frac{1}{2}}]\le C_T+C_{\rm low}.$$
Since $\lambda,\lambda_m\ge b$, this gives the first estimate of the lemma with constant $(C_T+C_{\rm low})/\min\{b,k_0b^2/2\}$. For the estimate on the chemical potentials, we test \eqref{disc_weak_mu} with $\eta=1$ and \eqref{disc_weak_mum} with $\theta=1$, and use the Poincar\'e inequality
\begin{align*}
\Big|\int_V\mu^{n+\frac12}\,dx\Big| &\le \|f'(\phi^n)\|_{L^1(V)}+K\|\phi^{n+1}-\phi^n\|_{L^1(V)}+\|\Omega'(\cdot, \phi^{n+1})\|_{L^1(\partial V)}\\
&+K_{\partial V}\|\phi^{n+1}-\phi^n\|_{L^1(\partial V)}\le C,\\
\Big|\int_m\mu_m^{n+\frac12}\,d\sigma\Big| &\le \|f_m'(\phi_m^n)\|_{L^1(m)}+K_m\|\phi_m^{n+1}-\phi_m^n\|_{L^1(m)}\le C,\\
\|\mu^{n+\frac12}\|_{L^2(V)} &\le C_P^{1/2}\|\nabla\mu^{n+\frac12}\|_{L^2(V)}+|V|^{-\frac12}\Big|\int_V\mu^{n+\frac12}\,dx\Big|,\\
\|\mu_m^{n+\frac12}\|_{L^2(m)} &\le (C_P^m)^{1/2}\|\nabla_\|\mu_m^{n+\frac12}\|_{L^2(m)}+|m|^{-\frac12}\Big|\int_m\mu_m^{n+\frac12}\,d\sigma\Big|.
\end{align*}
\end{proof}

Equipped with the uniform a priori estimates derived in Lemma~\ref{lem:disc_energy}, we are now in a position to perform the continuous limit as $\tau \to 0$, proving the existence of weak solutions for the non-degenerate system.

\begin{thm}\label{thm:nondeg_existence}
Given $\phi_0$, $\phi_{m,0}$ satisfying \eqref{ass:initial} and let $T>0$ be fixed. Consider $\lambda,\lambda_m$ and $f, f_m$ under assumptions \eqref{ass_lam_nonde}, \eqref{ass:f_nonde} and \eqref{ass:mu_act} respectively. There exist phase fields and chemical potentials $(\phi, \phi_m, \mu,\mu_m)$ satisfying the continuous-in-time weak formulation \eqref{weak_phi}-\eqref{weak_mum} in the sense of Definition~\ref{def:weak_reg}.
\end{thm}

\begin{proof}
Let $\tau>0$ be arbitrary and say $N\tau = T$, for some $N\in \mathbb{N}$. We introduce the piecewise linear interpolation $\phi^\tau$ and the piecewise constant interpolations $\bar{\phi}^\tau, \underline{\phi}^\tau$ of the discrete solutions. For $t_n = n\tau$ and $t \in (t_n, t_{n+1}]$, we define:
\begin{align*}
    \phi^\tau(t) &\coloneq \frac{t-t_n}{\tau} \phi^{n+1} + \frac{t_{n+1}-t}{\tau} \phi^n, \\
    \bar{\phi}^\tau(t) &\coloneq \phi^{n+1}, \quad \underline{\phi}^\tau(t) \coloneq \phi^n.
\end{align*}
We define the analogous interpolants for the membrane phase $\phi_m^\tau, \bar{\phi}_m^\tau, \underline{\phi}_m^\tau$ and for the chemical potentials $\bar{\mu}^\tau(t) \coloneq \mu^{n+\frac{1}{2}}$, $\bar{\mu}_m^\tau(t) \coloneq \mu_m^{n+\frac{1}{2}}$. 

By construction, $\phi^\tau, \phi_m^\tau \in C([0,T]; H^1)$ and their time derivatives are piecewise constant:
\[
    \partial_t \phi^\tau(t) = \frac{\phi^{n+1}-\phi^n}{\tau}.
\]
From the uniform discrete energy estimates derived in Lemma~\ref{lem:disc_energy}, the interpolants satisfy the following uniform bounds independent of $\tau$:
\begin{align*}
    \bar{\phi}^\tau, \phi^\tau, \underline{\phi}^\tau &\mbox{ are uniformly bounded in } L^\infty(0,T;H^1(V)), \\
    \bar{\phi}_m^\tau, \phi_m^\tau, \underline{\phi}_m^\tau &\mbox{ are uniformly bounded in } L^\infty(0,T;H^1(m)), \\
    \bar{\mu}^\tau &\mbox{ is uniformly bounded in } L^2(0,T; H^1(V)), \\ 
    \bar{\mu}_m^\tau &\mbox{ is uniformly bounded in } L^2(0,T; H^1(m)).
\end{align*}

To obtain a bound on the time derivative, we use the discrete weak formulation \eqref{disc_weak_phi}. For any test function $\xi \in H^1(V)$, standard Cauchy-Schwarz inequalities and the boundedness of the mobilities yield:
\[
    \left|\langle \partial_t \phi^\tau(t), \xi \rangle_{(H^1)', H^1}\right| \le C \left( \|\nabla \bar{\mu}^\tau(t)\|_{L^2(V)} + \|s^{n+\frac{1}{2}}\|_{L^2(m)} \right) \|\xi\|_{H^1(V)}.
\]
Dividing by $\|\xi\|_{H^1(V)}$, taking the supremum over $\xi \neq 0$, and squaring both sides gives:
\[
    \|\partial_t \phi^\tau(t)\|_{(H^1(V))'}^2 \le C \left( \|\nabla \bar{\mu}^\tau(t)\|^2_{L^2(V)} + \|s^{n+\frac{1}{2}}\|^2_{L^2(m)} \right).
\]
Integrating this over time from $0$ to $T$ and exploiting the uniform $L^2$-bounds of the right-hand side quantities, we find that $\partial_t \phi^\tau$ is uniformly bounded in $L^2(0,T; (H^1(V))')$. The exact same argument applies to the membrane component $\partial_t \phi_m^\tau \in L^2(0,T; (H^1(m))')$. 

Moreover, we have that the distance between the piecewise linear and piecewise constant interpolants vanishes strongly as $\tau \to 0$:
\begin{align*}
    \|\phi^\tau - \bar{\phi}^\tau\|_{L^2(0,T; (H^1)')}^2 &\le \frac{\tau^2}{3} \|\partial_t \phi^\tau\|_{L^2(0,T; (H^1)')}^2 \le C\tau^2 \to 0\JP{,}\\
    \|\bar{\phi}^\tau - \underline{\phi}^\tau\|_{L^2(0,T; (H^1)')} &{}= \tau\|\partial_t \phi^\tau\|_{L^2(0,T; (H^1)')} \le C\tau \to 0,\\
    \|\bar{\phi}^\tau - \underline{\phi}^\tau\|^2_{L^2(0,T; H^s(V))} &{}\le C\|\bar{\phi}^\tau - \underline{\phi}^\tau\|^{1-s}_{L^2(0,T; (H^1)')}\|\bar{\phi}^\tau - \underline{\phi}^\tau\|^{1+s}_{L^2(0,T; H^1(V))} \le C\tau^{1-s} \to 0,\quad s\in(\tfrac12,1).
\end{align*}

Applying the Aubin-Lions lemma we deduce existence of limit functions $\phi, \phi_m$ such that, up to non-relabeled subsequences, as $\tau\to 0$:
\begin{align*}
    \phi^\tau, \bar{\phi}^\tau, \underline{\phi}^\tau &\to \phi \mbox{ strongly in } L^2(0,T;L^2(V)) \mbox{ and a.e. in } V_T,\\
    \phi^\tau, \bar{\phi}^\tau &\rightharpoonup \phi \mbox{ weakly in } L^2(0,T;H^1(V)) \mbox{ and weak-* in } L^\infty(0,T;H^1(V)), \\
    \partial_t \phi^\tau &\rightharpoonup \partial_t \phi \mbox{ weakly in } L^2(0,T;(H^1(V))').
\end{align*}
The corresponding convergence properties hold for the membrane phase $\phi_m^\tau \to \phi_m$. 
Furthermore, since Aubin-Lions actually provides strong convergence of $\phi^\tau$ in $L^2(0,T; H^s(V))$ for $1/2 < s < 1$, and since $|\phi^\tau-\bar\phi^\tau|\le|\bar\phi^\tau-\underline\phi^\tau|$ pointwise in time, the estimates above give the same strong convergence for $\bar\phi^\tau$ and $\underline\phi^\tau$. Standard trace continuity thus guarantees the strong convergence of the traces of $\bar\phi^\tau$ and $\underline\phi^\tau$ to the trace of $\phi$ in $L^2(0,T; L^2(\partial V))$, and in particular in $L^2(0,T;L^2(m))$. Moreover, since $\phi^\tau$ is bounded in $L^\infty(0,T;H^1(V))\cap H^1(0,T;(H^1(V))')$, the Aubin-Lions lemma yields $\phi^\tau\to\phi$ in $C([0,T];L^2(V))$ implying that the initial condition \eqref{eq:in_weak} are attained, and analogously on the membrane.
By the Banach-Alaoglu theorem, the chemical potentials, being bounded in a Hilbert space, converge weakly:
\begin{align*}
    \bar{\mu}^\tau &\rightharpoonup \mu \mbox{ weakly in } L^2(0,T; H^1(V)),\\
    \bar{\mu}_m^\tau &\rightharpoonup \mu_m \mbox{ weakly in } L^2(0,T; H^1(m)).
\end{align*}

Finally, we pass to the limit in the non-linear terms. Since the mobilities $\lambda, \lambda_m$ and so $\Omega'$ are continuous and uniformly bounded, the strong convergence of $\bar{\phi}^\tau$ and $\bar{\phi}_m^\tau$ a.e. implies, via the Lebesgue Dominated Convergence Theorem, that $\lambda(\bar{\phi}^\tau) \to \lambda(\phi)$ and $\lambda_m(\bar{\phi}_m^\tau) \to \lambda_m(\phi_m)$ strongly in $L^p(V_T)$ (and respectively $L^p(m_T)$) for any $1 \le p < \infty$. By the strong convergence of the traces, the same holds for $\lambda(\bar\phi^\tau|_m)$ in $L^p(m_T)$ and for $\Omega'(\cdot,\bar\phi^\tau)$ in $L^p(\partial V_T)$, while $\mu_{\rm act}(\underline\phi^\tau|_m)\to\mu_{\rm act}(\phi|_m)$ in $L^2(m_T)$ by continuity of $\mu_{\rm act}$, \eqref{ass:mu_act} and the generalized dominated convergence theorem.

Integrating the time-discrete weak formulation over $(0,T)$ and using the strong-weak convergence product limits, all non-linear and linear terms converge to their continuous counterparts. This demonstrates that the limit $(\phi,\phi_m,\mu,\mu_m)$ satisfies the fully continuous weak formulation \eqref{weak_phi}-\eqref{weak_mum}, concluding the proof.
\end{proof}

\section{Existence in the degenerate case}\label{sec:deg}

In this section, we show existence of weak solutions to the fully degenerate system introduced in \eqref{eq:phi}-\eqref{eq:phi_m} in the sense of Definition \ref{def:weak_sol}. The strategy relies on a standard approximation argument: we regularize the degenerate mobilities, the singular potentials, and the boundary conditions to recover a family of non-degenerate problems for which the existence results of the previous Section apply. We then pass to the limit as the regularization parameter vanishes.

Let $0<\varepsilon <\varepsilon_0$ be fixed, where $\varepsilon_0$ is the value in assumption \eqref{ass:onfeps}. Consider the original mobilities $\lambda$ and $\lambda_m$ under the assumptions in \eqref{ass:lam_de}. Also note that $\Omega^\varepsilon$ is defined by \eqref{def:Omega} with $\lambda$ replaced by $\lambda^\varepsilon$. We approximate and extend them to $\R$ by introducing the following cut-off functions, which are strictly bounded away from zero:
\begin{align*}
    \lambda^\varepsilon(u) = \begin{dcases}
        \lambda(\varepsilon) & \text{if } u \le \varepsilon, \\
        \lambda(u) & \text{if } \varepsilon \le u \le 1-\varepsilon, \\
        \lambda(1-\varepsilon) & \text{if } u \ge 1-\varepsilon,
    \end{dcases} 
    \quad \text{and} \quad
    \lambda_m^\varepsilon(u) = \begin{dcases}
        \lambda_m(\varepsilon) & \text{if } u \le \varepsilon, \\
        \lambda_m(u) & \text{if } \varepsilon \le u \le 1-\varepsilon, \\
        \lambda_m(1-\varepsilon) & \text{if } u \ge 1-\varepsilon.
    \end{dcases}
\end{align*}

Similarly, we regularize the bulk and membrane free energies $f, f_m$ near the pure phases $0$ and $1$. To ensure that the regularized potentials fall within the $C^{1,1}(\mathbb{R})$ class with linearly growing derivatives (as required by our previous section), we truncate their second derivatives as follows:
\begin{align*}
    (f^\varepsilon)''(u) = \begin{dcases}
        f''(\varepsilon) & \text{if } u \le \varepsilon, \\
        f''(u) & \text{if } \varepsilon \le u \le 1-\varepsilon, \\
        f''(1-\varepsilon) & \text{if } u \ge 1-\varepsilon,
    \end{dcases} 
    \quad \text{and} \quad
    (f_m^\varepsilon)''(u) = \begin{dcases}
        f_m''(\varepsilon) & \text{if } u \le \varepsilon, \\
        f_m''(u) & \text{if } \varepsilon \le u \le 1-\varepsilon, \\
        f_m''(1-\varepsilon) & \text{if } u \ge 1-\varepsilon.
    \end{dcases}
\end{align*}
The functions $f^\varepsilon$ and $f_m^\varepsilon$ are then uniquely determined by enforcing the continuity of the functions and of their first derivatives at the midpoint, namely $f^\varepsilon(\frac{1}{2})=f(\frac{1}{2})$, $(f^\varepsilon)'(\frac{1}{2})=f'(\frac{1}{2})$, $f_m^\varepsilon(\frac{1}{2})=f_m(\frac{1}{2})$, and $(f_m^\varepsilon)'(\frac{1}{2})=f_m'(\frac{1}{2})$. By construction, $(f^\varepsilon)'$ and $(f_m^\varepsilon)'$ are globally Lipschitz continuous and grow at most linearly outside $[0,1]$. 

For our next result, we introduce the entropy densities $\Psi^\varepsilon, \Psi_m^\varepsilon : \mathbb{R} \to \mathbb{R}$ uniquely defined by the relations:
\begin{equation}
\begin{aligned}
    (\Psi^\varepsilon)''(u) &= \frac{1}{\lambda^\varepsilon(u)}, \quad &(\Psi^\varepsilon)'\left(\tfrac{1}{2} \right) &= 0, \quad &\Psi^\varepsilon\left(\tfrac{1}{2} \right) &= 0, \\
    (\Psi_m^\varepsilon)''(u) &= \frac{1}{\lambda_m^\varepsilon(u)}, \quad &(\Psi_m^\varepsilon)'\left(\tfrac{1}{2} \right) &= 0, \quad &\Psi_m^\varepsilon\left(\tfrac{1}{2} \right) &= 0.
\end{aligned}
\end{equation}
Analogously, we define the exact entropy densities $\Psi, \Psi_m$ corresponding to the original mobilities $\lambda, \lambda_m$ with base point at $u=1/2$. By construction, $\Psi^\varepsilon(u)=\Psi(u)$ and $\Psi_m^\varepsilon(u)=\Psi_m(u)$ for $\varepsilon \le u \le 1-\varepsilon$. We also collect some pointwise inequalities for our non-linearities in the following.
\begin{lem}\label{lem:pointwise}
Let $0<\varepsilon<\varepsilon_0 \le \frac12$, and set $d_\varepsilon(u)=(u-1+\varepsilon)_++(\varepsilon-u)_+$, so that $d_\varepsilon(u)\le1+|u|$. 
Then, for all $u\in\R$,
\begin{align}
    &(f^\varepsilon)''(u)\ge-c_f, \label{eq:pw0}\\
    &|\lambda^\varepsilon(u)(f^\varepsilon)'(u)|\le C_0\big(1+d_\varepsilon(u)\big), \label{eq:pw2} 
\end{align}
and, for a.e.\ $u\in\R$,
\begin{equation}\label{eq:pw4}
    |(\lambda^\varepsilon)'(u)\,(f^\varepsilon)'(u)|^2\le L_{\lambda}^2C_f\big(1+c_f+(f^\varepsilon)''(u)\big).
\end{equation}
Moreover, with $m_f:=\min_{[0,1]}f$ and $a:=\max\{|f'(\varepsilon_0)|,|f'(1-\varepsilon_0)|\}$, for all $u\in\R$,
\begin{equation}\label{eq:pw5}
    f^\varepsilon(u)\ \ge\ m_f-a\,d_\varepsilon(u)+\frac{c_1}{2L_{\lambda}\,\varepsilon}\,d_\varepsilon(u)^2,
\end{equation}
and consequently
\begin{equation}\label{eq:pw_quad}
    f^\varepsilon(u)\ \ge\ c_F\,u^2-C_F,\qquad c_F:=\frac{c_1}{4L_{\lambda}},\quad C_F:=|m_f|+\frac{a^2L_{\lambda}}{2c_1}+\frac{c_1}{2L_{\lambda}},
\end{equation}
with constants independent of $\varepsilon$.
The same bounds hold for $\lambda_m^\varepsilon$, $f_m^\varepsilon$ and $\Psi_m^\varepsilon$, with the corresponding constants for the membrane quantities. Finally, there exists $C>0$, independent of $\varepsilon$, such that
\[
    0\le\Psi^\varepsilon,\,\Psi_m^\varepsilon\le C\quad\text{and}\quad f^\varepsilon,\,f_m^\varepsilon\le C\qquad\text{on }[0,1].
\]
In particular, since $0\le\phi_0,\phi_{m,0}\le1$,
\begin{align}
    \int_V\Psi^\varepsilon(\phi_0)\,dx+\int_m\Psi_m^\varepsilon(\phi_{m,0})\,d\sigma&\le C\big(|V|+|m|\big), \label{eq:reg_ent_bounded_orig}\\
    \int_V f^\varepsilon(\phi_0)\,dx+\int_m f_m^\varepsilon(\phi_{m,0})\,d\sigma&\le C\big(|V|+|m|\big). \label{eq:reg_f_bounded_orig}
\end{align}
\end{lem}

\begin{proof}
We first note that, since $\lambda$ is concave and Lipschitz continuous with $\lambda(0)=\lambda(1)=0$,
\begin{equation}\label{eq:pw_lambda}
    \frac{\lambda(\varepsilon_0)}{\varepsilon_0}\,\varepsilon\le\lambda(\varepsilon)\le L_{\lambda}\varepsilon,\qquad
    \frac{\lambda(1-\varepsilon_0)}{\varepsilon_0}\,\varepsilon\le\lambda(1-\varepsilon)\le L_{\lambda}\varepsilon\qquad\text{for }0<\varepsilon<\varepsilon_0 .
\end{equation}

On $[\varepsilon,1-\varepsilon]$ we have $\lambda^\varepsilon=\lambda$, $f^\varepsilon=f$ and $\Psi^\varepsilon=\Psi$, since the functions have the same second derivatives there and coincide to first order at $u=\frac12$. Hence, on this interval, \eqref{eq:pw0} follows from \eqref{ass:onf}, \eqref{eq:pw2} from \eqref{ass:struct_compat}, \eqref{eq:pw4} from \eqref{ass:lam_lip} and \eqref{ass:onf}, and \eqref{eq:pw5} from $d_\varepsilon=0$ and $f\ge m_f$.

Now let $u>1-\varepsilon$ and $w:=u-1+\varepsilon=d_\varepsilon(u)>0$. On $[1-\varepsilon,\infty)$ the functions $\lambda^\varepsilon\equiv\lambda(1-\varepsilon)$ and $(f^\varepsilon)''\equiv f''(1-\varepsilon)>0$ are constant, so $(\lambda^\varepsilon)'(u)=0$ and
\[
    f^\varepsilon(u)=f(1-\varepsilon)+f'(1-\varepsilon)\,w+\tfrac12f''(1-\varepsilon)\,w^2,\qquad
    (f^\varepsilon)'(u)=f'(1-\varepsilon)+f''(1-\varepsilon)\,w,
\]
\[
    (\Psi^\varepsilon)'(u)=\Psi'(1-\varepsilon)+\frac{w}{\lambda(1-\varepsilon)},\qquad
    \Psi^\varepsilon(u)=\Psi(1-\varepsilon)+\Psi'(1-\varepsilon)\,w+\frac{w^2}{2\lambda(1-\varepsilon)} .
\]
Thus \eqref{eq:pw0} and \eqref{eq:pw4} are trivial. By \eqref{ass:struct_compat} at $1-\varepsilon$,
\[
    |\lambda^\varepsilon(f^\varepsilon)'|(u)\le|\lambda f'|(1-\varepsilon)+(\lambda f'')(1-\varepsilon)\,w\le C_0(1+w),
\]
which is \eqref{eq:pw2}. 
For \eqref{eq:pw5}, we use $f(1-\varepsilon)\ge m_f$. Next, $f'$ is increasing on $(1-\varepsilon_0,1)$ by \eqref{ass:onfeps}, which gives $f'(1-\varepsilon)\ge f'(1-\varepsilon_0)\ge-a$. Finally, by \eqref{ass:onfeps} and \eqref{eq:pw_lambda}, $f''(1-\varepsilon)\ge c_1/\lambda(1-\varepsilon)\ge c_1/(L_{\lambda}\varepsilon)$. The case $u<\varepsilon$ is analogous, with $w:=\varepsilon-u$, $\Psi'(\varepsilon)\le0$ and $f'(\varepsilon)\le f'(\varepsilon_0)\le a$.

To deduce \eqref{eq:pw_quad} from \eqref{eq:pw5}, note that $c_1/(2L_{\lambda}\varepsilon)\ge c_1/L_{\lambda}$ since $\varepsilon<\frac12$, and $a\,d_\varepsilon\le\frac{c_1}{2L_{\lambda}}d_\varepsilon^2+\frac{a^2L_{\lambda}}{2c_1}$ by Young's inequality. Hence $f^\varepsilon\ge m_f-\frac{a^2L_{\lambda}}{2c_1}+\frac{c_1}{2L_{\lambda}}d_\varepsilon^2$. Finally, $|u|\le1+d_\varepsilon(u)$ gives $d_\varepsilon(u)^2\ge\frac12u^2-1$, which yields \eqref{eq:pw_quad}.

It remains to prove the bounds on $[0,1]$. By \eqref{ass:struct_entropy} and \eqref{eq:pw_lambda}, $|\Psi'(s)|\le\sqrt{C_0/\lambda(s)}\le Cs^{-1/2}$ near $s=0$, and analogously near $s=1$. Hence $\Psi$ is bounded on $[0,1]$, and we set $C_\Psi:=\sup_{[0,1]}\Psi$. For $u\in[0,\varepsilon)$, Taylor's theorem at $\varepsilon$, \eqref{ass:struct_entropy} and \eqref{eq:pw_lambda} give
\[
    \Psi^\varepsilon(u)=\Psi(\varepsilon)+\Psi'(\varepsilon)(u-\varepsilon)+\frac{(\varepsilon-u)^2}{2\lambda(\varepsilon)}
    \le C_\Psi+\varepsilon\sqrt{\frac{C_0}{\lambda(\varepsilon)}}+\frac{\varepsilon^2}{2\lambda(\varepsilon)}
    \le C_\Psi+\sqrt{\frac{C_0\varepsilon_0}{\lambda(\varepsilon_0)}}+\frac{\varepsilon_0}{2\lambda(\varepsilon_0)},
\]
and analogously on $(1-\varepsilon,1]$. Together with $\Psi^\varepsilon\ge0$, this gives $0\le\Psi^\varepsilon\le C$ on $[0,1]$. The bound $f^\varepsilon\le C$ on $[0,1]$ follows by the same Taylor argument, using $\max_{[0,1]}f<\infty$, the bounds on $\lambda f'$ and $\lambda f''$ in \eqref{ass:struct_compat}, and \eqref{eq:pw_lambda}. Integrating over $V$ with $0\le\phi_0\le1$ yields \eqref{eq:reg_ent_bounded_orig} and \eqref{eq:reg_f_bounded_orig}.

All arguments apply verbatim to the membrane quantities $\lambda_m^\varepsilon$, $f_m^\varepsilon$ and $\Psi_m^\varepsilon$.
\end{proof}

\subsection{Regularity estimates}
Thanks to the construction above, for any fixed $\varepsilon > 0$, we satisfy all the structural assumptions of the non-degenerate case. Consequently, there exists a weak solution $(\phi^\varepsilon, \phi_m^\varepsilon, \mu^\varepsilon, \mu_m^\varepsilon)$ in the sense of Definition~\ref{def:weak_reg} to the regularized system
\begin{align*}
\begin{dcases}
    \partial_t\phi^\varepsilon &= \nabla \cdot (\lambda^\varepsilon(\phi^\varepsilon)\nabla \mu^\varepsilon) \\
    \mu^\varepsilon &= -\kappa \Delta \phi^\varepsilon + (f^\varepsilon)'(\phi^\varepsilon)
\end{dcases}
& \quad
\begin{dcases}
    \partial_t\phi_m^\varepsilon &= \nabla_{\parallel} \cdot (\lambda_m^\varepsilon(\phi_m^\varepsilon)\nabla_{\parallel} \mu_m^\varepsilon) - s^\varepsilon\\
    \mu_m^\varepsilon &= -\kappa_m \Delta_{\parallel} \phi_m^\varepsilon + (f_m^\varepsilon)'(\phi_m^\varepsilon) 
\end{dcases}
\end{align*}
where the regularized active transport is given by 
\[
    s^\varepsilon = k_0\lambda^\varepsilon(\phi^\varepsilon) \lambda_m^\varepsilon(\phi_m^\varepsilon) \left(\mu_m^\varepsilon-\mu^\varepsilon-\mu_{\mathrm{act}}(\phi^\varepsilon)\right),
\] 
The problem is subject to the boundary conditions:
\begin{align*}
    \lambda^\varepsilon(\phi^\varepsilon)\nabla\mu^\varepsilon \cdot \bn &= s^\varepsilon \quad \text{on } m,\\
    \lambda^\varepsilon(\phi^\varepsilon)\nabla\mu^\varepsilon \cdot \bn &= 0 \quad \text{on } \partial V\setminus m,\\ 
    \lambda^\varepsilon_m(\phi_m^\varepsilon)\nabla_{\parallel}\mu_m^\varepsilon \cdot \bt &= 0 \quad \text{on } \partial m,\\
    \kappa\nabla \phi^\varepsilon \cdot \bn + (\Omega^\varepsilon)'(\cdot,\phi^\varepsilon) &= 0 \quad \text{on } \partial V, \\
    \nabla_{\parallel}\phi_m^\varepsilon \cdot \bt &= 0 \quad \text{on } \partial m.
\end{align*}

Let $\phi^{\varepsilon }$ and $\phi^{\varepsilon}_m$ denote the solutions in the bulk and the membrane, respectively, and let $\mu^{\varepsilon}$, $\mu^{\varepsilon}_m$ denote the corresponding chemical potentials in the sense of Definition~\ref{def:weak_reg}. 

Note that, by standard elliptic regularity (see, e.g., Lemma~\ref{lem:grisvard} for a result tailored to our setting), we have $\phi^\varepsilon \in L^2(0,T; H^2(V))$. Consequently, the spatial Laplacian $\Delta \phi^\varepsilon$ can be interpreted in the strong sense. Thus, from the weak formulation of $\mu^\varepsilon$, we deduce that for any test function $\eta\in L^2(0,T;H^1(V))$, and, by density, for all $\eta\in L^2(0,T;L^2(V))$
\begin{align}\label{eq:mu_strong_laplacian}
    \int_{V_T} \mu^\varepsilon \eta\,dx\,dt = -\kappa \int_{V_T} \Delta \phi^\varepsilon \, \eta\,dx\,dt + \int_{V_T} (f^\varepsilon)'(\phi^\varepsilon) \, \eta\,dx\,dt.
\end{align}

\begin{lem}[Uniform energy estimates]\label{lem:energy_eps}
    Let $(\phi^\varepsilon, \phi_m^\varepsilon, \mu^\varepsilon, \mu_m^\varepsilon)$ be the weak solution to the regularized system constructed in Theorem~\ref{thm:nondeg_existence}. There exists a constant $C > 0$, independent of the regularization parameter $\varepsilon$, such that
    \begin{equation}\label{eq:energy_est_eps}
    \begin{aligned} 
        \esssup_{0\le t\le T}&\left\{\int_V \left( \frac{\kappa}{2}|\nabla\phi^{\varepsilon}(t)|^2+ f^\varepsilon(\phi^{\varepsilon}(t))\right) dx\right. \\
        &\left.+ \int_m \left( \frac{\kappa_m}{2}|\nabla_{\parallel}\phi_m^{\varepsilon}(t)|^2+ f_m^\varepsilon(\phi_m^{\varepsilon}(t))\right) d\sigma + \int_{\partial V} \Omega^\varepsilon(\cdot, \phi^{\varepsilon }(t))d\sigma \right\} \\
        & + \int_{V_T} \lambda^\varepsilon(\phi^\varepsilon) |\nabla \mu^\varepsilon|^2\,dx\,dt + \int_{m_T} \lambda_m^\varepsilon(\phi_m^\varepsilon) |\nabla_{\parallel} \mu_m^\varepsilon|^2\,d\sigma\,dt\\
        & + \frac{k_0}{2} \int_{m_T} \lambda^\varepsilon(\phi^\varepsilon)\lambda_m^\varepsilon(\phi_m^\varepsilon)(\mu^\varepsilon-\mu_m^\varepsilon)^2\,d\sigma\,dt \le C.
    \end{aligned}
    \end{equation}
    In particular,
\begin{equation}\label{eq:H1_eps}
    \esssup_{0\le t\le T}\Big(\|\phi^\varepsilon(t)\|_{H^1(V)}+\|\phi_m^\varepsilon(t)\|_{H^1(m)}\Big)\le C .
\end{equation}
\end{lem}
\begin{proof}
For fixed $\varepsilon$, let $(\phi^\varepsilon,\phi^\varepsilon_m,\mu^\varepsilon,\mu^\varepsilon_m)$ be the limit, as $\tau\to0$, of the discrete solutions
of Theorem~\ref{thm:nondeg_existence} constructed with the regularized data. The proof of Lemma~\ref{lem:disc_energy} gives, for all $0\le k\le N-1$,
\[
F^\varepsilon[\phi^{k+1},\phi^{k+1}_m]+\sum_{n=0}^k\tau D^{n+\frac12}\le C_T:=e^{CT}\big(|F^\varepsilon[\phi_0,\phi_{m,0}]|+C_3T\big),
\]
where the stabilization constants $K,K_{\partial V},K_m$ do not enter. By \eqref{eq:pw_quad} and its membrane analogue, the hypotheses of Lemma~\ref{lem:F_lower} hold for $f^\varepsilon,f^\varepsilon_m,\lambda^\varepsilon$ with
$c_0:=\min\{c_F,c_{F,m}\}$, $c_3:=\max\{C_F,C_{F,m}\}$, so that
\begin{equation}\label{eq:energy_lower}
    E^\varepsilon[\phi,\phi_m]\ge c_{\rm low}\Big(\|\phi\|^2_{H^1(V)}+\|\phi_m\|^2_{H^1(m)}\Big)-C_{\rm low}
    \quad\text{for all }(\phi,\phi_m)\in H^1(V)\times H^1(m),
\end{equation}
with $c_{\rm low},C_{\rm low}$ independent of $\varepsilon$. Here $E^\varepsilon$ denotes $F$ with $f,f_m,\lambda$ replaced by $f^\varepsilon,f_m^\varepsilon,\lambda^\varepsilon$.

Invoking again \eqref{eq:pw_quad} and Lemma~\ref{lem:F_lower},
$c_{\rm low},C_{\rm low}$ and hence $C,C_3$ are independent of $\varepsilon$; by \eqref{eq:reg_f_bounded_orig} and $|\Omega^\varepsilon(\cdot,\phi_0)|\le|\omega|$,
$F^\varepsilon[\phi_0,\phi_{m,0}]\le C$. 
Letting $\tau\to0$, we use that, up to a further subsequence, $\bar\phi^\tau(t)\to\phi^\varepsilon(t)$ in $L^2(V)$ and $\bar\phi_m^\tau(t)\to\phi_m^\varepsilon(t)$ in $L^2(m)$ for a.e.\ $t$, together with weak lower semicontinuity of the gradient terms, continuity of the $f^\varepsilon$-, $f_m^\varepsilon$- and $\Omega^\varepsilon$-terms, and lower semicontinuity of the dissipation, since, e.g., $\sqrt{\lambda^\varepsilon(\bar\phi^\tau)}\nabla\bar\mu^\tau\rightharpoonup\sqrt{\lambda^\varepsilon(\phi^\varepsilon)}\nabla\mu^\varepsilon$ in $L^2(V_T)$ as a product of a strongly and a weakly converging sequence. This yields \eqref{eq:energy_est_eps} with $C=2C_T+C_{\rm low}$ independent of $\varepsilon$.
Finally \eqref{eq:H1_eps} follows from \eqref{eq:energy_lower}.
\end{proof}
As in \cite{ElliottGarcke1996}, we can use this bound to control the overshoot for $\varepsilon > 0$.
\begin{lem}[Overshoot estimate]\label{lem:overshoot}
Let $0<\varepsilon<\varepsilon_0$ and let $(\phi^\varepsilon,\phi_m^\varepsilon,\mu^\varepsilon,\mu_m^\varepsilon)$ be the weak solution of the regularized system. There exists a constant $C>0$, independent of $\varepsilon$, such that for a.e.\ $t\in(0,T)$
\begin{equation}\label{eq:overshoot}
\begin{aligned}
    \int_V \Big( (\phi^\varepsilon(t)-1+\varepsilon)_+^2 + (\varepsilon-\phi^\varepsilon(t))_+^2 \Big)\,dx &\le C\varepsilon, \\
    \int_m \Big( (\phi_m^\varepsilon(t)-1+\varepsilon)_+^2 + (\varepsilon-\phi_m^\varepsilon(t))_+^2 \Big)\,d\sigma &\le C\varepsilon.
\end{aligned}
\end{equation}
In particular, $\|(\phi^\varepsilon)_-\|_{L^\infty(0,T;L^2(V))}+\|(\phi^\varepsilon-1)_+\|_{L^\infty(0,T;L^2(V))}\le C\sqrt{\varepsilon}$, and analogously on $m$.
\end{lem}

\begin{proof}
We give the proof only for the bulk. We set
\[
    d_\varepsilon(u):=(u-1+\varepsilon)_+ + (\varepsilon-u)_+, \qquad u\in\R.
\]
Using $\varepsilon<\varepsilon_0\le\frac12$, at most one of the two terms is nonzero, which implies $d_\varepsilon(u)^2=(u-1+\varepsilon)_+^2+(\varepsilon-u)_+^2$.
%
Lemma \ref{lem:pointwise} implies the  lower bound
\begin{equation}\label{eq:f_eps_lower}
    f^\varepsilon(u)\ \ge\ m_f - a\,d_\varepsilon(u) + \frac{c_1}{2L_{\lambda}\,\varepsilon}\,d_\varepsilon(u)^2
    \qquad\text{for all }u\in\R,
\end{equation}
while the energy bound of Lemma~\ref{lem:energy_eps} implies 
that there exists $C_E>0$, independent of $\varepsilon$, such that
\[
    \int_V f^\varepsilon(\phi^\varepsilon(t))\,dx\le C_E\qquad\text{for a.e. } t\in(0,T),
\]
as the remaining terms in \eqref{eq:energy_est_eps} are either non-negative or bounded from below.
Integrating \eqref{eq:f_eps_lower} with $u=\phi^\varepsilon(t)$ over $V$ and using the Cauchy-Schwarz and Young inequalities,
\[
    a\int_V d_\varepsilon(\phi^\varepsilon)\,dx\le a|V|^{1/2}\|d_\varepsilon(\phi^\varepsilon)\|_{L^2(V)}
    \le\frac{c_1}{4L_{\lambda}\varepsilon}\|d_\varepsilon(\phi^\varepsilon)\|^2_{L^2(V)}+\frac{L_{\lambda} a^2|V|}{c_1}\,\varepsilon,
\]
we obtain
\[
    \frac{c_1}{4L_{\lambda}\varepsilon}\,\|d_\varepsilon(\phi^\varepsilon(t))\|^2_{L^2(V)}
    \le C_E+|m_f||V|+\frac{L_{\lambda} a^2|V|}{c_1}\,\varepsilon .
\]
Multiplying by $4L_{\lambda}\varepsilon/c_1$ and using $\varepsilon<\frac12$ gives the first estimate in \eqref{eq:overshoot}, with
$C=\frac{4L_{\lambda}}{c_1}\big(C_E+|m_f||V|\big)+\frac{2L_{\lambda}^2a^2|V|}{c_1^2}$. Finally, $(u)_-\le(\varepsilon-u)_+$ and $(u-1)_+\le(u-1+\varepsilon)_+$ for all $u\in\R$, which yields the last statement.
\end{proof}

%
We proceed by proving higher regularity by using a special test function as introduced in \cite{ElliottGarcke1996}.
\begin{lem}\label{lem:uni_laplace}
    There exists a constant $C > 0$, independent of $\varepsilon$, such that:
    \begin{equation}\label{eq:laplaciani}
    \begin{aligned}
        \int_{V_T} |\Delta \phi^\varepsilon|^2\,dx\,dt + \int_{m_T} |\Delta_{\parallel}\phi_m^\varepsilon|^2\,d\sigma\,dt \le C.
    \end{aligned}
    \end{equation}
\end{lem}

\begin{proof}

Since $(\Psi^\varepsilon)''=1/\lambda^\varepsilon\le 1/\min\{\lambda(\varepsilon),\lambda(1-\varepsilon)\}$, the function $\Psi^\varepsilon$ is convex with Lipschitz continuous derivative. Hence $(\Psi^\varepsilon)'(\phi^\varepsilon)\in L^2(0,T;H^1(V))$ with $\nabla(\Psi^\varepsilon)'(\phi^\varepsilon)=\nabla\phi^\varepsilon/\lambda^\varepsilon(\phi^\varepsilon)$, and, by adapting the standard chain rule for convex functionals (see, e.g., \cite[Lemma~3.3]{Brezis1973} or \cite[Section~5.9.2, Theorem~3]{evans}), the map $t\mapsto\int_V\Psi^\varepsilon(\phi^\varepsilon(t))\,dx$ is absolutely continuous with
\[
    \frac{\dd}{\dd t}\int_V\Psi^\varepsilon(\phi^\varepsilon)\,dx=\big\langle\partial_t\phi^\varepsilon,(\Psi^\varepsilon)'(\phi^\varepsilon)\big\rangle_{(H^1(V))',H^1(V))}\qquad\text{for a.e. } t\in(0,T).
\]
Testing the bulk equation for $\phi^\varepsilon$ with $(\Psi^\varepsilon)'(\phi^\varepsilon)$ and integrating over $(0,t)$ thus yields
\begin{align*}
    \int_V \left(\Psi^\varepsilon(\phi^\varepsilon(t)) - \Psi^\varepsilon(\phi_0)\right)dx &= \int_0^t \big\langle \partial_t\phi^\varepsilon, (\Psi^\varepsilon)'(\phi^\varepsilon) \big\rangle_{(H^1(V))', H^1(V)} \\
    &= -\int_{V_t} \lambda^\varepsilon(\phi^\varepsilon) \nabla \mu^\varepsilon \cdot \nabla (\Psi^\varepsilon)'(\phi^\varepsilon)\,dx\,dt + \int_{m_t} s^\varepsilon (\Psi^\varepsilon)'(\phi^\varepsilon)\,d\sigma\,dt \\
    &= -\int_{V_t} \nabla \mu^\varepsilon \cdot \nabla \phi^\varepsilon\,dx\,dt + \int_{m_t} s^\varepsilon (\Psi^\varepsilon)'(\phi^\varepsilon)\,d\sigma\,dt.
\end{align*}
Using integration by parts with the boundary condition $\kappa \nabla \phi^\varepsilon \cdot \bn = -(\Omega^\varepsilon)'(\cdot,\phi^\varepsilon)$ and testing \eqref{eq:mu_strong_laplacian} with $\Delta \phi^\varepsilon$ we have 
\begin{align*}
    -\int_{V_t} \nabla \mu^\varepsilon \cdot \nabla \phi^\varepsilon\,dx\,dt &= \int_{V_t} \mu^\varepsilon \Delta \phi^\varepsilon\,dx\,dt - \int_{\partial V_t} \mu^\varepsilon \nabla \phi^\varepsilon \cdot \bn\,d\sigma\,dt \\
    &= -\kappa \int_{V_t} |\Delta \phi^\varepsilon|^2\,dx\,dt + \int_{V_t} (f^\varepsilon)'(\phi^\varepsilon) \Delta \phi^\varepsilon\,dx\,dt \\
    &\,+ \frac{1}{\kappa} \int_{\partial V_t} \mu^\varepsilon (\Omega^\varepsilon)'(\cdot,\phi^\varepsilon)\,d\sigma\,dt.
\end{align*}
Integrating the free energy term by parts, i.e.
$$\int_{V_t}(f^\varepsilon)'(\phi^\varepsilon)\Delta\phi^\varepsilon\,dx\,dt
= -\int_{V_t}(f^\varepsilon)''(\phi^\varepsilon)|\nabla\phi^\varepsilon|^2\,dx\,dt
  -\frac1\kappa\int_{\partial V_t}(f^\varepsilon)'(\phi^\varepsilon)\,(\Omega^\varepsilon)'(\cdot,\phi^\varepsilon)\,d\sigma\,dt.$$
and collecting these identities, the bulk equation gives
\begin{equation}
\begin{aligned}
    &\int_V \Psi^\varepsilon(\phi^\varepsilon(t))\,dx + \int_{V_t} \left(\kappa |\Delta \phi^\varepsilon|^2 + (f^\varepsilon)''(\phi^\varepsilon) |\nabla \phi^\varepsilon|^2\right)dx\,dt \\
    &= \int_V \Psi^\varepsilon(\phi_0)\,dx + \frac{1}{\kappa} \int_{\partial V_t} \left(\mu^\varepsilon - (f^\varepsilon)'(\phi^\varepsilon)\right) (\Omega^\varepsilon)'(\cdot,\phi^\varepsilon)\,d\sigma\,dt + \int_{m_t} s^\varepsilon (\Psi^\varepsilon)'(\phi^\varepsilon)\,d\sigma\,dt.
\end{aligned}
\end{equation}

Performing the analogous testing procedure on the membrane $m$ for $\phi_m^\varepsilon$ with $(\Psi_m^\varepsilon)'(\phi_m^\varepsilon)$, and recalling the sign of the active term $-s^\varepsilon$, we obtain:
\begin{equation}
\begin{aligned}
    &\int_m \Psi_m^\varepsilon(\phi_m^\varepsilon(t))\,d\sigma + \int_{m_t} \left(\kappa_m |\Delta_{\parallel} \phi_m^\varepsilon|^2 + (f_m^\varepsilon)''(\phi_m^\varepsilon) |\nabla_{\parallel} \phi_m^\varepsilon|^2\right)d\sigma\,dt \\
    &= \int_m \Psi_m^\varepsilon(\phi_{m,0})\,d\sigma - \int_{m_t} s^\varepsilon (\Psi_m^\varepsilon)'(\phi_m^\varepsilon)\,d\sigma\,dt.
\end{aligned}
\end{equation}

Summing the bulk and membrane identities yields the total entropy balance
\begin{equation} \label{eq:entropy_sum}
\begin{aligned}
    &\int_V \Psi^\varepsilon(\phi^\varepsilon(t))\,dx + \int_m \Psi_m^\varepsilon(\phi_m^\varepsilon(t))\,d\sigma \\
    &\quad + \int_{V_t} \left(\kappa |\Delta \phi^\varepsilon|^2 + (f^\varepsilon)''(\phi^\varepsilon) |\nabla \phi^\varepsilon|^2\right)dx\,dt + \int_{m_t} \left(\kappa_m |\Delta_{\parallel} \phi_m^\varepsilon|^2 + (f_m^\varepsilon)''(\phi_m^\varepsilon) |\nabla_{\parallel} \phi_m^\varepsilon|^2\right)d\sigma\,dt \\
    &= \int_V \Psi^\varepsilon(\phi_0)\,dx + \int_m \Psi_m^\varepsilon(\phi_{m,0})\,d\sigma + \frac{1}{\kappa} \int_{\partial V_t} \left(\mu^\varepsilon - (f^\varepsilon)'(\phi^\varepsilon)\right) (\Omega^\varepsilon)'(\cdot,\phi^\varepsilon)\,d\sigma\,dt \\
    &\quad + \int_{m_t} s^\varepsilon \left( (\Psi^\varepsilon)'(\phi^\varepsilon) - (\Psi_m^\varepsilon)'(\phi_m^\varepsilon) \right)d\sigma\,dt.
\end{aligned}
\end{equation}

We now bound the right-hand side uniformly. By \eqref{eq:reg_ent_bounded_orig}, the regularized entropies of the respective initial data are bounded.
For the boundary term, we explicitly use $(\Omega^\varepsilon)'(x,u) = \omega \lambda^\varepsilon(u) \mathbb{1}_m^\ell(x)$
\begin{equation}
\begin{aligned}
    \frac{1}{\kappa} \int_{\partial V_t} (\Omega^\varepsilon)'(\cdot,\phi^\varepsilon) \left(\mu^\varepsilon - (f^\varepsilon)'(\phi^\varepsilon)\right)d\sigma\,dt 
    &= \frac{\omega}{\kappa} \int_{\partial V_t} \lambda^\varepsilon(\phi^\varepsilon) \mathbb{1}_m^\ell \left(\mu^\varepsilon - (f^\varepsilon)'(\phi^\varepsilon)\right)d\sigma\,dt \\
    &\le \frac{|\omega|}{\kappa} \int_0^t \|\lambda^\varepsilon(\phi^\varepsilon) \mu^\varepsilon\|_{L^1(\partial V)} \\
    &+ \frac{|\omega|}{\kappa} \int_{\partial V_t} |\lambda^\varepsilon(\phi^\varepsilon) (f^\varepsilon)'(\phi^\varepsilon)|\,d\sigma\,dt.
\end{aligned}
\end{equation}
We start with the second term on the right hand side. If $\phi^\varepsilon\in[\varepsilon,1-\varepsilon]$ $|\lambda^\varepsilon(\phi^\varepsilon) (f^\varepsilon)'(\phi^\varepsilon)|\leq C_0$ by \eqref{ass:struct_compat}. For $\phi^\varepsilon>1-\varepsilon$, by expanding around $1-\varepsilon$ we can bound $|\lambda^\varepsilon(\phi^\varepsilon) (f^\varepsilon)'(\phi^\varepsilon)|\leq C (1+|\phi^\varepsilon|)$ and symmetrically for $\phi^\varepsilon<\varepsilon$. 
By \eqref{eq:H1_eps} we have  $\esssup_{t}\|\phi^\varepsilon(t)\|_{H^1(V)}\le C$ and hence, by the trace theorem,
\begin{equation*}
\begin{aligned}
    \frac{|\omega|}{\kappa}\int_{\partial V_t}|\lambda^\varepsilon(\phi^\varepsilon) (f^\varepsilon)'(\phi^\varepsilon)|\,d\sigma\,dt
    &\leq \frac{|\omega|C}{\kappa}\int_0^t\Big(|\partial V|+\|\phi^\varepsilon\|_{L^1(\partial V)}\Big)\\
    &\leq \frac{|\omega|C}{\kappa}\int_0^t\Big(|\partial V|+C_{\rm tr}\|\phi^\varepsilon\|_{H^1(V)}\Big)\leq C.
\end{aligned}
\end{equation*}
For the other term we should invoke the following trace bound
\begin{equation*}
    \|w\|_{L^1(\partial V)}\leq C_{tr}\|w\|_{W^{1,1}(V)}.
\end{equation*}
By setting $w=\lambda^\varepsilon(\phi^\varepsilon) \mu^\varepsilon$, using \eqref{eq:mu_strong_laplacian} and Lemma \ref{lem:energy_eps} we can estimate 
\begin{equation*}
    \|w\|_{L^1(V)}\leq \kappa\|\lambda\|_\infty|V|^{\frac12}\|\Delta \phi^\varepsilon\|_{L^2}+C\leq \delta\kappa\|\Delta \phi^\varepsilon\|^2_{L^2}+C_\delta,
\end{equation*}
for some $\delta>0$ to be fixed. For the gradient term we first split $\nabla w=\lambda^\varepsilon(\phi^\varepsilon) \nabla \mu^\varepsilon+(\lambda^\varepsilon)'(\phi^\varepsilon)\nabla \phi^\varepsilon\mu^\varepsilon$. By using Cauchy-Schwarz we have
\begin{equation*}
\int_V\lambda^\varepsilon(\phi^\varepsilon)|\nabla\mu^\varepsilon|\,dx\le\left(\|\lambda\|_\infty|V|\right)^{1/2}\left(\int_V\lambda^\varepsilon(\phi^\varepsilon)|\nabla\mu^\varepsilon|^2\,dx\right)^{1/2}\leq C\left(1+\int_V\lambda^\varepsilon(\phi^\varepsilon)|\nabla\mu^\varepsilon|^2\,dx\right).
\end{equation*} 
We can then estimate
\begin{align*}
     \int_V|(\lambda^\varepsilon)'(\phi^\varepsilon)||\mu^\varepsilon||\nabla\phi^\varepsilon|\,dx
 &\le L_{\lambda}\kappa\|\Delta\phi^\varepsilon\|_{L^2}\|\nabla\phi^\varepsilon\|_{L^2}+ \int_V|(\lambda^\varepsilon)'(\phi^\varepsilon)(f^\varepsilon)'(\phi^\varepsilon)||\nabla\phi^\varepsilon|\,dx
 \\&\le \delta\kappa\|\Delta\phi^\varepsilon\|_{L^2}^2+C_\delta+ \int_V|(\lambda^\varepsilon)'(\phi^\varepsilon)(f^\varepsilon)'(\phi^\varepsilon)||\nabla\phi^\varepsilon|\,dx.
\end{align*}
We set
\[
    G^\varepsilon(t):=\int_V\big(1+c_f+(f^\varepsilon)''(\phi^\varepsilon(t))\big)|\nabla\phi^\varepsilon(t)|^2\,dx\ \ge0,
\]
which is nonnegative by \eqref{eq:pw0}.
Using \eqref{eq:pw4}, we can then estimate
\begin{equation*}
\begin{aligned}
&\int_V
|(\lambda^\varepsilon)'(\phi^\varepsilon)
(f^\varepsilon)'(\phi^\varepsilon)
\nabla\phi^\varepsilon|\; dx\\
&\qquad\le
L_{\lambda}\sqrt{C_f}|V|^{1/2}
\sqrt{G^\varepsilon(t)}\\
&\qquad\le
\delta G^\varepsilon(t)+C_\delta.
\end{aligned}
\end{equation*}
Finally we have
\begin{align*}
  \frac{|\omega|}{\kappa} \int_0^t\|\lambda^\varepsilon(\phi^\varepsilon) \mu^\varepsilon\|_{L^1(\partial V)} \le & \delta \frac{|\omega|C_{\rm tr}}{\kappa} \int_0^t\left(\kappa\|\Delta\phi^\varepsilon\|_{L^2(V)}^2+\int_V\big((f^\varepsilon)''(\phi^\varepsilon)+c_f+1\big)|\nabla\phi^\varepsilon|^2\,dx \right)\\
   & + C_\delta\frac{|\omega|C_{\rm tr}}{\kappa} \int_0^t\left(1+\int_V\lambda^\varepsilon(\phi^\varepsilon)|\nabla\mu^\varepsilon|^2\,dx\right).
\end{align*}
For the active transport term, recalling $s^\varepsilon = k_0 \lambda^\varepsilon(\phi^\varepsilon) \lambda_m^\varepsilon(\phi_m^\varepsilon) (\mu_m^\varepsilon - \mu^\varepsilon - \mu_{\mathrm{act}}(\phi^\varepsilon))$, we apply Young's inequality for a generic parameter $p > 0$
\begin{equation}
\begin{aligned}
    &\int_{m_t} s^\varepsilon \left( (\Psi^\varepsilon)'(\phi^\varepsilon) - (\Psi_m^\varepsilon)'(\phi_m^\varepsilon) \right)d\sigma\,dt \\
    &\le \frac{p}{2} \int_{m_t} \lambda^\varepsilon \lambda_m^\varepsilon (\mu_m^\varepsilon - \mu^\varepsilon - \mu_{\mathrm{act}}(\phi^\varepsilon))^2\,d\sigma\,dt + \frac{k_0^2}{2p} \int_{m_t} \lambda^\varepsilon \lambda_m^\varepsilon \left((\Psi^\varepsilon)' - (\Psi_m^\varepsilon)'\right)^2\,d\sigma\,dt \\
    &\le p \int_{m_t} \lambda^\varepsilon \lambda_m^\varepsilon (\mu_m^\varepsilon - \mu^\varepsilon)^2\,d\sigma\,dt + p \int_{m_t} \lambda^\varepsilon \lambda_m^\varepsilon \mu_{\mathrm{act}}(\phi^\varepsilon)^2\,d\sigma\,dt \\
    &\quad+ \frac{k_0^2}{p} \int_{m_t} \Big(\lambda_m^\varepsilon \left(\lambda^\varepsilon |(\Psi^\varepsilon)'|^2\right) + \lambda^\varepsilon \left(\lambda_m^\varepsilon |(\Psi_m^\varepsilon)'|^2\right)\Big)\,d\sigma\,dt.
\end{aligned}
\end{equation}
The last integral cannot be bounded by \eqref{ass:struct_entropy} alone, since $\lambda^\varepsilon|(\Psi^\varepsilon)'|^2$ grows outside $[\varepsilon,1-\varepsilon]$. Since $\lambda^\varepsilon,\lambda_m^\varepsilon\le1$, it is bounded by
\[
    \frac{k_0^2}{p}\int_{m_t}\Big(\lambda^\varepsilon(\phi^\varepsilon)|(\Psi^\varepsilon)'(\phi^\varepsilon)|^2+\lambda_m^\varepsilon(\phi_m^\varepsilon)|(\Psi_m^\varepsilon)'(\phi_m^\varepsilon)|^2\Big)\,d\sigma\,dt.
\]
We first derive a pointwise bound. On $[\varepsilon,1-\varepsilon]$ we have $\lambda^\varepsilon|(\Psi^\varepsilon)'|^2=\lambda|\Psi'|^2\le C_0$ by \eqref{ass:struct_entropy}. For $u>1-\varepsilon$ we have $(\Psi^\varepsilon)'(u)=\Psi'(1-\varepsilon)+d_\varepsilon(u)/\lambda(1-\varepsilon)$, and hence, again by \eqref{ass:struct_entropy},
$\lambda^\varepsilon(u)|(\Psi^\varepsilon)'(u)|^2\le 2C_0+2d_\varepsilon(u)^2/\lambda(1-\varepsilon)$; the case $u<\varepsilon$ is analogous. By concavity of $\lambda$ and $\lambda(0)=\lambda(1)=0$, we have $\lambda(\varepsilon),\lambda(1-\varepsilon)\ge c_\lambda\varepsilon$ with $c_\lambda:=\min\{\lambda(\varepsilon_0),\lambda(1-\varepsilon_0)\}/\varepsilon_0>0$. Thus
\begin{equation}\label{eq:psi_pw}
    \lambda^\varepsilon(u)|(\Psi^\varepsilon)'(u)|^2\le 2C_0+\frac{2}{c_\lambda\,\varepsilon}\,d_\varepsilon(u)^2\qquad\text{for all }u\in\R,
\end{equation}
and analogously for the membrane quantities, with a constant $c_{\lambda_m}$.
For what concerns entropy on the membrane, by \eqref{eq:psi_pw} and Lemma~\ref{lem:overshoot},
\[
    \int_m\lambda_m^\varepsilon(\phi_m^\varepsilon)|(\Psi_m^\varepsilon)'(\phi_m^\varepsilon)|^2\,d\sigma\le 2C_0|m|+\frac{2}{c_{\lambda_m}\varepsilon}\|d_\varepsilon(\phi_m^\varepsilon)\|^2_{L^2(m)}\le C .
\]
We now estimate the bulk entropy on $m$. Here the trace of $v^\varepsilon:=d_\varepsilon(\phi^\varepsilon)$ on $m$ appears, which Lemma~\ref{lem:overshoot} does not control directly.  We have $v^\varepsilon\in H^1(V)$ with $|\nabla v^\varepsilon|=|\nabla\phi^\varepsilon|\,\mathbf 1_{\{\phi^\varepsilon\notin[\varepsilon,1-\varepsilon]\}}$. On $\{\phi^\varepsilon>1-\varepsilon\}$, \eqref{ass:onfeps} and $\lambda(1-\varepsilon)\le L_{\lambda}\varepsilon$ give $(f^\varepsilon)''(\phi^\varepsilon)=f''(1-\varepsilon)\ge c_1/\lambda(1-\varepsilon)\ge c_1/(L_{\lambda}\varepsilon)$, and analogously on $\{\phi^\varepsilon<\varepsilon\}$. Hence
\[
    \|\nabla v^\varepsilon\|^2_{L^2(V)}\le\frac{L_{\lambda}\varepsilon}{c_1}\,G^\varepsilon .
\]
We now use the trace interpolation inequality $\|v\|^2_{L^2(\partial V)}\le C_I\|v\|_{L^2(V)}\|v\|_{H^1(V)}$ for $v\in H^1(V)$ (see, e.g., \cite[Theorem~1.5.1.10]{Grisvard1985}), together with $\|v^\varepsilon\|_{L^2(V)}\le(C\varepsilon)^{1/2}$ from Lemma~\ref{lem:overshoot}. This gives
\[
    \|v^\varepsilon\|^2_{L^2(\partial V)}\le C_I\,(C\varepsilon)^{1/2}\Big((C\varepsilon)^{1/2}+\Big(\frac{L_{\lambda}\varepsilon}{c_1}\,G^\varepsilon\Big)^{1/2}\Big)\le C\varepsilon\big(1+(G^\varepsilon)^{1/2}\big),
\]
and hence, by \eqref{eq:psi_pw} and Young's inequality, for every $\delta>0$,
\[
    \frac{k_0^2}{p}\int_m\lambda^\varepsilon(\phi^\varepsilon)|(\Psi^\varepsilon)'(\phi^\varepsilon)|^2\,d\sigma\le\frac{k_0^2}{p}\Big(2C_0|m|+\frac{2}{c_\lambda\varepsilon}\|v^\varepsilon\|^2_{L^2(\partial V)}\Big)\le\delta\,G^\varepsilon+C_\delta .
\]
Integrating in time, the last integral in the exchange estimate is therefore bounded by $\delta\int_0^tG^\varepsilon+C_\delta\,t$. Of the remaining terms, $p\int_{m_t}\lambda^\varepsilon\lambda_m^\varepsilon(\mu_m^\varepsilon-\mu^\varepsilon)^2\,d\sigma\,dt$ is bounded by Lemma~\ref{lem:energy_eps}, since $\frac{k_0}{2}>0$. By \eqref{ass:mu_act}, the trace theorem and the uniform $H^1$-bound, $$p\int_{m_t}\lambda^\varepsilon\lambda_m^\varepsilon\mu_{\rm act}(\phi^\varepsilon)^2\,d\sigma\,dt\le p\chi_{\rm act}^2C_{\rm tr}\int_0^t\|\phi^\varepsilon\|^2_{H^1(V)}\le C.$$
Finally, by setting 
\begin{align*}
  Y^\varepsilon(t):= & \int_{V_t}\!\big(\kappa|\Delta\phi^\varepsilon|^2+((f^\varepsilon)''+c_f+1)|\nabla\phi^\varepsilon|^2\big)\,dx\,dt\\
  &+\int_{m_t}\!\big(\kappa_m|\Delta_\|\phi_m^\varepsilon|^2+((f_m^\varepsilon)''+c_f+1)|\nabla_\|\phi_m^\varepsilon|^2\big)\,d\sigma\,dt,  
\end{align*}
with the additional terms in $Y^\varepsilon$ being controlled by \eqref{eq:H1_eps}. Choosing the Young parameters in the estimates of
the wetting and exchange contributions independently
and sufficiently small, such that their combined
contribution is bounded by $\frac12 Y^\varepsilon(t)$,
we obtain
\[
\int_{V}\Psi^\varepsilon(\phi^\varepsilon(t))\,dx+\int_{m}\Psi_m^\varepsilon(\phi_m^\varepsilon(t))\,d\sigma+\frac12 Y^\varepsilon(t)\le C
\qquad\text{ a.e.-}t .
\]
By non-negativity of the entropy densities, we directly obtain
\begin{equation*}
\esssup_t\left\{\int_{V}\Psi^\varepsilon(\phi^\varepsilon(t))\,dx+\int_{m}\Psi_m^\varepsilon(\phi_m^\varepsilon(t))\,d\sigma\right\}\le C, \,\mbox{ hence }\, Y^\varepsilon(t)\le C,
\end{equation*}
with $C$ independent from $\varepsilon$. Since $(f^\varepsilon)''+c_f+1\ge1$ by \eqref{eq:pw0}, we have $Y^\varepsilon(T)\ge\kappa\int_{V_T}|\Delta\phi^\varepsilon|^2\,dx\,dt+\kappa_m\int_{m_T}|\Delta_\|\phi_m^\varepsilon|^2\,d\sigma\,dt$, which yields \eqref{eq:laplaciani}.
\end{proof}

\subsection{Proof of Theorem \ref{thm:main_existence}} 
In the next Lemma we collect all the uniform bounds we have obtained in previous sections.
Since $\lambda^\varepsilon$ is uniformly Lipschitz continuous and $\mathbb{1}_m^\ell\in W^{1,\infty}(\partial V)$, the Neumann data are uniformly bounded in $L^\infty(0,T;H^{1/2}(\partial V))$ by the trace theorem and the energy estimate, so that standard elliptic regularity recalled in Appendix \ref{app:elliptic}, together with Lemma~\ref{lem:uni_laplace} yields uniform $L^2(0,T;H^2)$-bounds for both phase fields.

\begin{lem}\label{lem:uniform_estimates}
 For any given $T>0$ and $\varepsilon>0$, let $(\phi^\varepsilon, \phi_m^\varepsilon, \mu^\varepsilon, \mu_m^\varepsilon)$ be the weak solution to the regularized system. Then, there exists a constant $C > 0$, depending on $T$, the initial data, and the domain geometry, but independent of $\varepsilon$, such that the following uniform bounds hold:

    \begin{align}
        \|\phi^\varepsilon\|_{L^\infty(0,T; H^1(V))} + \|\phi^\varepsilon\|_{L^2(0,T; H^2(V))} &\le C, \label{est:phi_bulk} \\
        \|\phi_m^\varepsilon\|_{L^\infty(0,T; H^1(m))} + \|\phi_m^\varepsilon\|_{L^2(0,T; H^2(m))} &\le C, \label{est:phi_mem} \\
        \|\partial_t \phi^\varepsilon \|_{L^2(0,T; (H^1(V))')} + \|\partial_t \phi_m^\varepsilon \|_{L^2(0,T; (H^1(m))')} & \le C. \label{est:dt}\\
        \| \sqrt{\lambda^\varepsilon(\phi^\varepsilon)}\nabla \mu^\varepsilon \|_{L^2(V_T; \mathbb{R}^3)} &\le C, \label{est:flux_bulk} \\
        \| \sqrt{\lambda_m^\varepsilon(\phi_m^\varepsilon)}\nabla_\| \mu_m^\varepsilon \|_{L^2(m_T; \mathbb{R}^2)} &\le C, \label{est:flux_mem} \\
        \| \sqrt{\lambda^\varepsilon(\phi^\varepsilon)\lambda_m^\varepsilon(\phi_m^\varepsilon)} (\mu_m^\varepsilon-\mu^\varepsilon) \|_{L^2(m_T)} &\le C. \label{est:exchange}
    \end{align}
\end{lem}


\begin{lem}\label{lem:weighted_mu}
For $0<\varepsilon<\varepsilon_0$, let $w^\varepsilon:=\lambda^\varepsilon(\phi^\varepsilon)\mu^\varepsilon$. There exists a constant $C>0$, independent of $\varepsilon$, such that
\begin{equation}\label{eq:w_bound}
    \|w^\varepsilon\|_{L^{4/3}(0,T;W^{1,6/5}(V))}\le C .
\end{equation}
In particular, the traces satisfy $\|w^\varepsilon|_{\partial V}\|_{L^{4/3}(\partial V_T)}\le C$, and $w^\varepsilon|_{\partial V}=\lambda^\varepsilon(\phi^\varepsilon|_{\partial V})\,\mu^\varepsilon|_{\partial V}$.
\end{lem}

\begin{proof}
By \eqref{eq:mu_strong_laplacian}, we have $\mu^\varepsilon=-\kappa\Delta\phi^\varepsilon+(f^\varepsilon)'(\phi^\varepsilon)$ a.e.\ in $V_T$, hence
\[
    w^\varepsilon=-\kappa\lambda^\varepsilon(\phi^\varepsilon)\Delta\phi^\varepsilon+(\lambda^\varepsilon(f^\varepsilon)')(\phi^\varepsilon).
\]
By \eqref{eq:pw2} and $d_\varepsilon(u)\le1+|u|$,
\[
    \|w^\varepsilon\|_{L^2(V)}\le\kappa\|\Delta\phi^\varepsilon\|_{L^2(V)}+C_0\big(2|V|^{1/2}+\|\phi^\varepsilon\|_{L^2(V)}\big),
\]
which is bounded in $L^2(0,T)$ by \eqref{est:phi_bulk}.
Since $\lambda^\varepsilon$ is bounded and Lipschitz and $\phi^\varepsilon\in H^2(V)$, $\mu^\varepsilon\in H^1(V)$ for a.e.\ $t$, we have
\[
    \nabla w^\varepsilon=\lambda^\varepsilon(\phi^\varepsilon)\nabla\mu^\varepsilon-\kappa(\lambda^\varepsilon)'(\phi^\varepsilon)\Delta\phi^\varepsilon\nabla\phi^\varepsilon+(\lambda^\varepsilon)'(\phi^\varepsilon)(f^\varepsilon)'(\phi^\varepsilon)\nabla\phi^\varepsilon .
\]
The first term $\|\lambda^\varepsilon(\phi^\varepsilon)\nabla\mu^\varepsilon\|_{L^2(V)}\le\|\sqrt{\lambda^\varepsilon(\phi^\varepsilon)}\nabla\mu^\varepsilon\|_{L^2(V)}$, which is bounded in $L^2(0,T)$ by Lemma~\ref{lem:energy_eps}.

For the second term, we apply the Gagliardo-Nirenberg inequality in three dimensions,
$$\|\nabla\phi^\varepsilon\|_{L^3(V)}\le C\|\phi^\varepsilon\|_{H^1(V)}^{1/2}\|\phi^\varepsilon\|_{H^2(V)}^{1/2},$$ which yields
\[
    \|\Delta\phi^\varepsilon\nabla\phi^\varepsilon\|_{L^{6/5}(V)}\le\|\Delta\phi^\varepsilon\|_{L^2(V)}\|\nabla\phi^\varepsilon\|_{L^3(V)}
    \le C\,\|\phi^\varepsilon\|_{L^\infty(0,T;H^1(V))}^{1/2}\,\|\Delta\phi^\varepsilon\|_{L^2(V)}\,\|\phi^\varepsilon\|_{H^2(V)}^{1/2},
\]
and, using \eqref{est:phi_bulk}, Hölder's inequality in time with exponents $\frac32$ and $3$ gives
\[
    \int_0^T\|\Delta\phi^\varepsilon\nabla\phi^\varepsilon\|_{L^{6/5}(V)}^{4/3}
    \le C\Big(\int_0^T\|\Delta\phi^\varepsilon\|_{L^2(V)}^2\Big)^{2/3}\Big(\int_0^T\|\phi^\varepsilon\|_{H^2(V)}^2\Big)^{1/3}\le C
\]
For the last term we observe that by \eqref{eq:pw4},
\[
    \|(\lambda^\varepsilon)'(\phi^\varepsilon)(f^\varepsilon)'(\phi^\varepsilon)\nabla\phi^\varepsilon\|^2_{L^2(V)}\le L_{\lambda}^2C_f\int_V\big(1+c_f+(f^\varepsilon)''(\phi^\varepsilon)\big)|\nabla\phi^\varepsilon|^2\,dx,
\]
whose integral over $(0,T)$ is bounded by the proof of Lemma~\ref{lem:uni_laplace}.

Collecting these bounds and using $L^2(0,T)\subset L^{4/3}(0,T)$ yields \eqref{eq:w_bound}. Since $V\subset\R^3$ is a bounded Lipschitz domain, the trace operator maps $W^{1,6/5}(V)$ continuously into $L^{4/3}(\partial V)$, because $\frac{6}{5}\cdot\frac{3-1}{3-6/5}=\frac43$. Finally, $w^\varepsilon|_{\partial V}=\lambda^\varepsilon(\phi^\varepsilon|_{\partial V})\,\mu^\varepsilon|_{\partial V}$, since $\phi^\varepsilon\in H^2(V)$ and $\mu^\varepsilon\in H^1(V)$ for a.e.\ $t$.
\end{proof}

The previous bounds allow to derive the following compactness results.
\begin{lem}\label{lem:convergence}
    Suppose the assumptions of Lemma \ref{lem:uniform_estimates} hold. Then, there exist limit functions $\phi \in L^\infty(0,T; H^1(V)) \cap L^2(0,T; H^2(V))$, $\phi_m \in L^\infty(0,T; H^1(m)) \cap L^2(0,T; H^2(m))$, limit fluxes $\bj \in L^2(V_T; \mathbb{R}^3)$, $\bj_m \in L^2(m_T; \mathbb{R}^2)$, and an exchange source $s \in L^2(m_T)$ such that, up to a non-relabeled subsequence, the following convergences hold as $\varepsilon \downarrow 0$:
    \begin{align*}
        \phi^\varepsilon &\rightharpoonup \phi \quad \mbox{weakly-* in } L^\infty(0,T; H^1(V)) \mbox{ and weakly in } L^2(0,T; H^2(V)),\\
        \phi^\varepsilon &\to \phi \quad \mbox{strongly in } L^2(0,T; H^1(V)) \cap C([0,T]; L^2(V)) \mbox{ and a.e. in } V_T,\\
        \partial_t \phi^\varepsilon &\rightharpoonup \partial_t \phi \quad \mbox{weakly in } L^2(0,T; (H^1(V))'),
    \end{align*}
    with analogous convergences for $\phi_m^\varepsilon$ in the corresponding membrane spaces. For any $1 \le p < \infty$,
    \begin{align*}
        \lambda^\varepsilon(\phi^\varepsilon) &\to \lambda(\phi), \quad \sqrt{\lambda^\varepsilon(\phi^\varepsilon)} \to \sqrt{\lambda(\phi)} \quad \mbox{strongly in } C([0,T]; L^p(V)),
    \end{align*}
    with analogous strong convergences for the membrane mobilities in $C([0,T]; L^p(m))$. Moreover, we have
    \begin{align*}
        \bj^\varepsilon &:= -\lambda^\varepsilon(\phi^\varepsilon) \nabla \mu^\varepsilon \rightharpoonup \bj \quad \mbox{weakly in } L^2(V_T; \mathbb{R}^3), \\
        \bj_m^\varepsilon &:= -\lambda_m^\varepsilon(\phi_m^\varepsilon) \nabla_\| \mu_m^\varepsilon \rightharpoonup \bj_m \quad \mbox{weakly in } L^2(m_T; \mathbb{R}^2), \\
        s^\varepsilon &:= k_0 \lambda^\varepsilon(\phi^\varepsilon)\lambda_m^\varepsilon(\phi_m^\varepsilon) (\mu_m^\varepsilon-\mu^\varepsilon-\mu_{\mathrm{act}}(\phi^\varepsilon)) \rightharpoonup s \quad \mbox{weakly in } L^2(m_T).
    \end{align*}
    Moreover, with $w:=-\kappa\lambda(\phi)\Delta\phi+(\lambda f')(\phi)$ and $w_m:=-\kappa_m\lambda_m(\phi_m)\Delta_\|\phi_m+(\lambda_mf_m')(\phi_m)$,
\begin{align*}
    &\lambda^\varepsilon(\phi^\varepsilon)\mu^\varepsilon\rightharpoonup w \quad\mbox{weakly in } L^{4/3}(0,T;W^{1,6/5}(V)),\\
    &\lambda^\varepsilon(\phi^\varepsilon)\mu^\varepsilon|_{\partial V}\rightharpoonup w|_{\partial V}\quad\mbox{weakly in } L^{4/3}(\partial V_T),\\
    &\lambda_m^\varepsilon(\phi_m^\varepsilon)\mu_m^\varepsilon\rightharpoonup w_m\quad\mbox{weakly in } L^2(m_T).
\end{align*}
Finally, the limit exchange source is given by
\[
    s=k_0\Big[\lambda(\phi|_m)\,w_m-\lambda_m(\phi_m)\,w|_m-\lambda(\phi|_m)\lambda_m(\phi_m)\,\mu_{\rm act}(\phi|_m)\Big]\quad\text{a.e. in } m_T .
\]
\end{lem}

\begin{proof}
The weak and weak-* convergences of $\phi^\varepsilon, \phi_m^\varepsilon$ and their time derivatives follow directly from the uniform bounds \eqref{est:phi_bulk}-\eqref{est:dt} and the Banach-Alaoglu theorem. A direct application of the Aubin-Lions lemma yields the strong convergence of the phase fields in $L^2(0,T; H^1) \cap C([0,T]; L^2)$ as well as pointwise almost everywhere.
    
Since $0 \le \lambda^\varepsilon \le 1$ is Lipschitz, for any $1\leq p<+\infty$ we can estimate
\begin{equation}\label{better}
    \sup_{t}\|\lambda^\varepsilon(\phi^\varepsilon)-\lambda(\phi)\|_{L^p(V)}\leq \left(L_{\lambda} \sup_{t}\|\phi^\varepsilon-\phi\|_{L^1(V)}+L_{\lambda}\varepsilon |V| \right)^{\frac{1}{p}}
\end{equation}
thus $\lambda^\varepsilon(\phi^\varepsilon)\to\lambda(\phi)$ in $C([0,T];L^2(V))$. A similar argument can be adapted on the membrane and for the square roots (by using $|\sqrt{a}-\sqrt{b}|\leq\sqrt{|a-b|}$ for all $a,b>0$).


Next, we identify the limit of $w^\varepsilon:=\lambda^\varepsilon(\phi^\varepsilon)\mu^\varepsilon$. By Lemma~\ref{lem:weighted_mu} and reflexivity, $w^\varepsilon\rightharpoonup\bar w$ weakly in $L^{4/3}(0,T;W^{1,6/5}(V))$ for a subsequence. By \eqref{eq:mu_strong_laplacian}, $w^\varepsilon=-\kappa\lambda^\varepsilon(\phi^\varepsilon)\Delta\phi^\varepsilon+(\lambda^\varepsilon(f^\varepsilon)')(\phi^\varepsilon)$. Since $\Delta\phi^\varepsilon\rightharpoonup\Delta\phi$ weakly in $L^2(V_T)$, the first term converges weakly in $L^2(V_T)$ to $-\kappa\lambda(\phi)\Delta\phi$, by the same argument as for the fluxes below. For the second term, fix $(x,t)$ with $\phi^\varepsilon(x,t)\to\phi(x,t)\in[0,1]$, which holds a.e.\ by Lemma~\ref{lem:overshoot}. If $\phi(x,t)\in(0,1)$, then $\phi^\varepsilon(x,t)\in[\varepsilon,1-\varepsilon]$ for $\varepsilon$ small, where $\lambda^\varepsilon(f^\varepsilon)'=\lambda f'$, and convergence follows by continuity. If $\phi(x,t)=1$, then either $\phi^\varepsilon(x,t)\in[\varepsilon,1-\varepsilon]$, and $(\lambda f')(\phi^\varepsilon)\to(\lambda f')(1)$ by continuity of $\lambda f'$ on $[0,1]$, or $\phi^\varepsilon(x,t)>1-\varepsilon$, and
\[
    (\lambda^\varepsilon(f^\varepsilon)')(\phi^\varepsilon)=(\lambda f')(1-\varepsilon)+\lambda(1-\varepsilon)f''(1-\varepsilon)\,d_\varepsilon(\phi^\varepsilon)\to(\lambda f')(1),
\]
by \eqref{ass:struct_compat} and since $d_\varepsilon(\phi^\varepsilon)\le|\phi^\varepsilon-1|+\varepsilon\to0$. The case $\phi(x,t)=0$ is analogous. By \eqref{eq:pw2}, $|(\lambda^\varepsilon(f^\varepsilon)')(\phi^\varepsilon)|\le C_0(2+|\phi^\varepsilon|)$, so the generalized dominated convergence theorem yields strong convergence in $L^2(V_T)$. Hence $w^\varepsilon\rightharpoonup w$ in $L^2(V_T)$, so $\bar w=w$. Since the trace operator that maps $L^{4/3}(0,T;W^{1,6/5}(V))\to L^{4/3}(\partial V_T)$ is linear and continuous, it is weakly continuous, which gives the convergence of the traces. The membrane statement follows in the same way, without the trace step.

Regarding the fluxes, the uniform $L^2$-bounds \eqref{est:flux_bulk}-\eqref{est:exchange}, together with the boundedness of the mobilities and of $\mu_{\mathrm{act}}(\phi^\varepsilon)$ in $L^2(m_T)$, guarantee the existence of weak limits $\nu \in L^2(V_T; \mathbb{R}^3)$, $\nu_m \in L^2(m_T; \mathbb{R}^2)$, and $g \in L^2(m_T)$ such that
\begin{align*}
       \sqrt{\lambda^\varepsilon(\phi^\varepsilon)} \nabla \mu^\varepsilon &\rightharpoonup \nu \quad \mbox{weakly in } L^2(V_T; \mathbb{R}^3),\\
        \sqrt{\lambda_m^\varepsilon(\phi_m^\varepsilon)} \nabla_\| \mu_m^\varepsilon &\rightharpoonup \nu_m \quad \mbox{weakly in } L^2(m_T; \mathbb{R}^2),\\
        \sqrt{\lambda^\varepsilon(\phi^\varepsilon)\lambda_m^\varepsilon(\phi_m^\varepsilon)} (\mu_m^\varepsilon-\mu^\varepsilon-\mu_{\mathrm{act}}(\phi^\varepsilon)) &\rightharpoonup g \quad \mbox{weakly in } L^2(m_T).
\end{align*}
We can rewrite the approximate bulk flux as the product $\bj^\varepsilon = -\sqrt{\lambda^\varepsilon(\phi^\varepsilon)} \big( \sqrt{\lambda^\varepsilon(\phi^\varepsilon)} \nabla \mu^\varepsilon \big)$. The first factor is uniformly bounded in $L^\infty(V_T)$ and converges strongly in $L^q(V_T)$ for any $q<\infty$, while the second factor converges weakly in $L^2(V_T; \mathbb{R}^3)$. Therefore, their product converges weakly in $L^2(V_T; \mathbb{R}^3)$ to $\bj := -\sqrt{\lambda(\phi)} \nu$. An identical argument applies to the membrane flux, yielding $\bj_m^\varepsilon \rightharpoonup \bj_m := -\sqrt{\lambda_m(\phi_m)} \nu_m$ weakly in $L^2(m_T; \mathbb{R}^2)$.
    
Finally, by factoring the exchange source as 
$$s^\varepsilon = k_0 \sqrt{\lambda^\varepsilon(\phi^\varepsilon)\lambda_m^\varepsilon(\phi_m^\varepsilon)} \Big[ \sqrt{\lambda^\varepsilon(\phi^\varepsilon)\lambda_m^\varepsilon(\phi_m^\varepsilon)} (\mu_m^\varepsilon-\mu^\varepsilon-\mu_{\mathrm{act}}(\phi^\varepsilon)) \Big],$$
the strong convergence of the square roots of the mobilities coupled with the weak $L^2$-convergence of the term in brackets implies that $s^\varepsilon \rightharpoonup s := k_0 \sqrt{\lambda(\phi)\lambda_m(\phi_m)} \, g$ weakly in $L^2(m_T)$. It remains to identify $s$. By Lemma~\ref{lem:weighted_mu}, $s^\varepsilon$ can be written as
\[
    s^\varepsilon=k_0\Big[\lambda^\varepsilon(\phi^\varepsilon|_m)\,\lambda_m^\varepsilon(\phi_m^\varepsilon)\mu_m^\varepsilon-\lambda_m^\varepsilon(\phi_m^\varepsilon)\,\big(\lambda^\varepsilon(\phi^\varepsilon)\mu^\varepsilon\big)|_m-\lambda^\varepsilon(\phi^\varepsilon|_m)\lambda_m^\varepsilon(\phi_m^\varepsilon)\,\mu_{\rm act}(\phi^\varepsilon|_m)\Big].
\]
Since $\phi^\varepsilon\to\phi$ strongly in $L^2(0,T;H^1(V))$, the traces converge strongly in $L^2(m_T)$ and, for a subsequence, a.e.\ in $m_T$. Hence $\lambda^\varepsilon(\phi^\varepsilon|_m)\to\lambda(\phi|_m)$ and $\lambda_m^\varepsilon(\phi_m^\varepsilon)\to\lambda_m(\phi_m)$ a.e.\ in $m_T$, and both are bounded by $1$. For any $\psi\in L^4(m_T)$, dominated convergence therefore gives $\lambda^\varepsilon(\phi^\varepsilon|_m)\psi\to\lambda(\phi|_m)\psi$ and $\lambda_m^\varepsilon(\phi_m^\varepsilon)\psi\to\lambda_m(\phi_m)\psi$ strongly in $L^4(m_T)$. Together with $\lambda_m^\varepsilon(\phi_m^\varepsilon)\mu_m^\varepsilon\rightharpoonup w_m$ weakly in $L^2(m_T)$ and $(\lambda^\varepsilon(\phi^\varepsilon)\mu^\varepsilon)|_m\rightharpoonup w|_m$ weakly in $L^{4/3}(m_T)$, the first two terms converge weakly in $L^{4/3}(m_T)$ to $\lambda(\phi|_m)w_m$ and $\lambda_m(\phi_m)w|_m$, respectively. By continuity of $\mu_{\rm act}$, the bound $|\lambda^\varepsilon\lambda_m^\varepsilon\mu_{\rm act}(\phi^\varepsilon|_m)|\le|\chi_{\rm act}||\phi^\varepsilon|_m|$ and the generalized dominated convergence theorem, the last term converges strongly in $L^2(m_T)$. Hence $s^\varepsilon$ converges weakly in $L^{4/3}(m_T)$ to the right-hand side of the claimed formula. Since also $s^\varepsilon\rightharpoonup s$ weakly in $L^2(m_T)$, uniqueness of weak limits yields the formula for $s$. This completes the proof.
\end{proof}

We are now in a position to prove Theorem~\ref{thm:main_existence}.

\begin{proof}
    We prove that the limit tuple $(\phi, \phi_m, \bj, \bj_m, s)$ satisfies items \textbf{(i)}-\textbf{(v)} of Definition \ref{def:weak_sol}. The regularity properties $\phi \in L^\infty(0,T; H^1(V)) \cap L^2(0,T; H^2(V))$ and $\partial_t \phi \in L^2(0,T; (H^1(V))')$, as well as their membrane analogues, are direct consequences of the weak and weak-* lower semicontinuity of the norms applied to the convergences in Lemma \ref{lem:convergence}. Moreover, Lemma~\ref{lem:overshoot} ensures that $0 \le \phi, \phi_m \le 1$ a.e. in $V_T$ and $m_T$, respectively. Finally, $\bj \in L^2(V_T; \mathbb{R}^3)$, $\bj_m \in L^2(m_T; \mathbb{R}^2)$, and $s \in L^2(m_T)$ follow from the weak $L^2$-convergences established in Lemma \ref{lem:convergence}.

    We turn to item \textbf{(ii)}. Since $\phi \in L^\infty(0,T;H^1(V))$ with $\partial_t\phi \in L^2(0,T;(H^1(V))')$, we have $\phi \in C([0,T];L^2(V))$, and Lemma~\ref{lem:convergence} provides $\phi^\varepsilon \to \phi$ in $C([0,T];L^2(V))$. As $\phi^\varepsilon(0,\cdot) = \phi_0$ for every $\varepsilon>0$, the initial condition \eqref{eq:weak_ic} follows, and analogously on the membrane. Concerning the boundary conditions, every regularized solution satisfies
    \[
        \kappa\nabla\phi^\varepsilon\cdot\bn = -(\Omega^\varepsilon)'(\cdot,\phi^\varepsilon) = -\omega\lambda^\varepsilon(\phi^\varepsilon)\mathbb{1}_m^\ell \qquad \text{a.e. on } \partial V \times (0,T).
    \]
    By \eqref{est:phi_bulk} and the continuity of the trace operator from $H^2(V)$ to $H^{1/2}(\partial V)$, the normal traces $\nabla\phi^\varepsilon\cdot\bn$ converge weakly in $L^2(\partial V\times(0,T))$ to $\nabla\phi\cdot\bn$. On the other hand, the strong convergence $\phi^\varepsilon \to \phi$ in $L^2(0,T;H^1(V))$ yields the strong convergence of the traces in $L^2(\partial V\times(0,T))$, whence, by
    a similar estimate in \eqref{better} we can prove $\lambda^\varepsilon(\phi^\varepsilon)\to\lambda(\phi)$ strongly in $L^2(\partial V \times (0,T))$, thus
    \[
        \omega\lambda^\varepsilon(\phi^\varepsilon)\mathbb{1}_m^\ell \to \omega\lambda(\phi)\mathbb{1}_m^\ell \qquad \text{strongly in } L^2(\partial V \times (0,T)).
    \]
    Passing to the limit therefore gives the first two identities in \eqref{eq:weak_bc}; the condition on $\partial m$ is obtained in the same way from the membrane equation.

    For the regularized system, \eqref{weak_phi} and \eqref{weak_phim} imply that for all test functions $\xi \in L^2(0,T; H^1(V))$ and $\zeta \in L^2(0,T; H^1(m))$:
    \begin{align}
        \int_0^T \langle \partial_t\phi^\varepsilon, \xi \rangle_{(H^1(V)', H^1(V))} &= \int_{V_T} \bj^\varepsilon \cdot \nabla \xi\,dx\,dt + \int_{m_T} s^\varepsilon \xi\,d\sigma\,dt, \label{eq:approx_mass_bulk}\\
        \int_0^T \langle \partial_t\phi_m^\varepsilon, \zeta \rangle_{(H^1(m)', H^1(m))} &= \int_{m_T} \bj_m^\varepsilon \cdot \nabla_\| \zeta\,d\sigma\,dt - \int_{m_T} s^\varepsilon \zeta\,d\sigma\,dt. \label{eq:approx_mass_mem}
    \end{align}
    Passing to the limit $\varepsilon \downarrow 0$ in \eqref{eq:approx_mass_bulk} and \eqref{eq:approx_mass_mem} is then straightforward given the results in Lemma \ref{lem:convergence}. Hence, \eqref{eq:weak_mass_bulk} and \eqref{eq:weak_mass_mem} hold.

Let $\boldsymbol{\varrho} \in L^2(0,T; H^1(V;\mathbb{R}^3)) \cap L^\infty(V_T; \mathbb{R}^3)$ with $\boldsymbol{\varrho}\cdot \bn = 0$ on $\partial V \times (0,T)$. Integrating by parts the spatial gradient in the flux definition $\bj^\varepsilon = -\lambda^\varepsilon(\phi^\varepsilon)\nabla \mu^\varepsilon$, we obtain:
\begin{equation}\label{eq:rigorous_flux_step1}
    \int_{V_T} \bj^\varepsilon \cdot \boldsymbol{\varrho}\,dx\,dt = \int_{V_T} \mu^\varepsilon \, \nabla \cdot \big( \lambda^\varepsilon(\phi^\varepsilon) \boldsymbol{\varrho} \big)\,dx\,dt,
\end{equation}
where the boundary term on $\partial V$ vanishes due to $\boldsymbol{\varrho} \cdot \bn = 0$. 

Setting $\eta^\varepsilon := \nabla \cdot \big( \lambda^\varepsilon(\phi^\varepsilon) \boldsymbol{\varrho} \big) \in L^2(V_T)$ as a test function in the weak formulation of the chemical potential $\mu^\varepsilon$, and exploiting the $H^2(V)$-regularity of $\phi^\varepsilon$ together with the boundary condition $\kappa \partial_{\bn} \phi^\varepsilon = -(\Omega^\varepsilon)'(\cdot,\phi^\varepsilon)$ on $\partial V$, the boundary terms cancel out, yielding:
\begin{equation}\label{eq:rigorous_flux_step2}
    \int_{V_T} \mu^\varepsilon \eta^\varepsilon\,dx\,dt = -\kappa \int_{V_T} \Delta \phi^\varepsilon \eta^\varepsilon\,dx\,dt + \int_{V_T} (f^\varepsilon)'(\phi^\varepsilon) \eta^\varepsilon\,dx\,dt.
\end{equation}
By expanding $\eta^\varepsilon = \lambda^\varepsilon(\phi^\varepsilon) \nabla \cdot \boldsymbol{\varrho} + (\lambda^\varepsilon)'(\phi^\varepsilon) \nabla \phi^\varepsilon \cdot \boldsymbol{\varrho}$ in the first term on the right-hand side of \eqref{eq:rigorous_flux_step2}, and integrating by parts the second term $\int_{V_T} (f^\varepsilon)'(\phi^\varepsilon) \nabla \cdot (\lambda^\varepsilon(\phi^\varepsilon) \boldsymbol{\varrho})\,dx\,dt = -\int_{V_T} \lambda^\varepsilon(\phi^\varepsilon)(f^\varepsilon)''(\phi^\varepsilon) \nabla \phi^\varepsilon \cdot \boldsymbol{\varrho}\,dx\,dt$, we arrive at:
\begin{align*}
    \int_{V_T} \bj^\varepsilon \cdot \boldsymbol{\varrho}\,dx\,dt &= -\int_{V_T} \kappa \lambda^\varepsilon(\phi^\varepsilon) \Delta \phi^\varepsilon \nabla \cdot \boldsymbol{\varrho}\,dx\,dt - \int_{V_T} \kappa (\lambda^\varepsilon)'(\phi^\varepsilon) \Delta \phi^\varepsilon \nabla \phi^\varepsilon \cdot \boldsymbol{\varrho}\,dx\,dt \\
    &\quad - \int_{V_T} \lambda^\varepsilon(\phi^\varepsilon) (f^\varepsilon)''(\phi^\varepsilon) \nabla \phi^\varepsilon \cdot \boldsymbol{\varrho}\,dx\,dt.
\end{align*}
To justify the passage to the limit in the second and third
terms, note that $(\lambda^\varepsilon)'(\phi^\varepsilon)$
and $(\lambda^\varepsilon(f^\varepsilon)'')(\phi^\varepsilon)$
are uniformly bounded and converge pointwise a.e. to
$\lambda'(\phi)$ and $(\lambda f'')(\phi)$, respectively,
on $\{0<\phi<1\}$. Since $\nabla\phi=0$ a.e. on
$\{\phi=0\}\cup\{\phi=1\}$, the strong convergence of
$\nabla\phi^\varepsilon$ in $L^2(V_T)$ and the dominated
convergence theorem yield
\[
    (\lambda^\varepsilon)'(\phi^\varepsilon)
    \nabla\phi^\varepsilon
    \to \lambda'(\phi)\nabla\phi,
    \qquad
    (\lambda^\varepsilon(f^\varepsilon)'')(\phi^\varepsilon)
    \nabla\phi^\varepsilon
    \to (\lambda f'')(\phi)\nabla\phi
    \quad\text{strongly in }L^2(V_T).
\]
Here, the endpoint values of $\lambda'$ and $\lambda f''$
may be chosen arbitrarily.
Invoking again Lemma \ref{lem:convergence} we establish \eqref{eq:weak_flux_bulk}. An identical argument on $m_T$ yields \eqref{eq:weak_flux_mem}. Finally, the regularity of $w$ and $w_m$ and the representation \eqref{eq:weak_exchange} of $s$ were established in Lemma~\ref{lem:convergence}, which proves item \textbf{(v)} and completes the proof.
\end{proof}

\section{Numerical examples}

%

\begin{figure}[t]
    \centering
    \includegraphics[width=\textwidth]{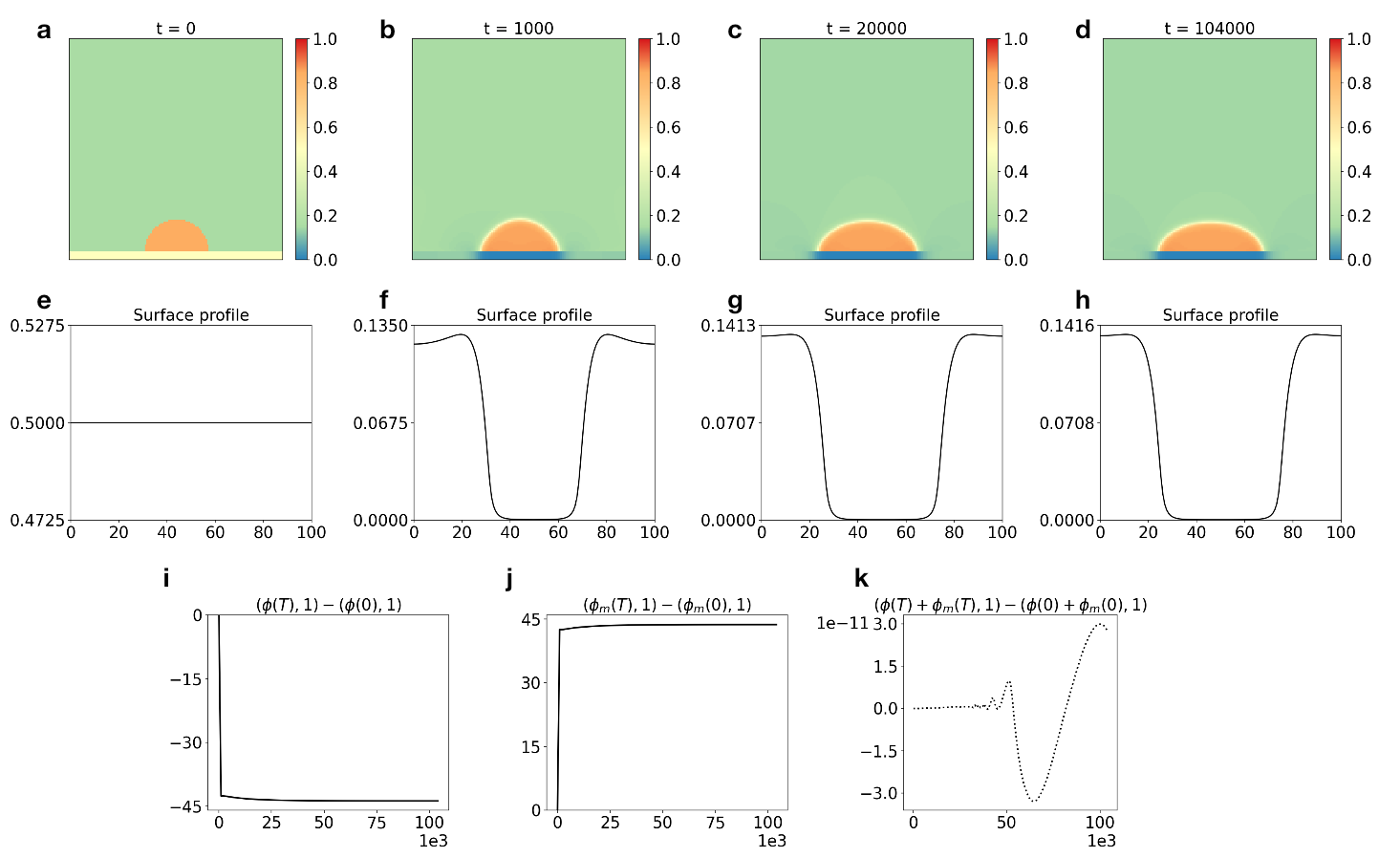}
    \caption{
    Time evolution of droplet wetting on a membrane with active surface binding ($\chi_{\mathrm{act}} = -8$).
    (a-d) Concentration fields at representative times, showing the relaxation from the initial droplet profile to a non-spherical stationary wetting state.
    (e-h) Corresponding membrane-bound surface concentration profiles, which become strongly depleted underneath the droplet while remaining enriched near the adjacent dilute bulk phase.
    (i-k) Integrated bulk mass change, surface mass change, and total mass change compared to the initial state, respectively, showing exchange between the membrane and bulk while conserving the total mass of the coupled bulk-membrane system.
    }
    \label{fig:active-wetting-evolution}
\end{figure}

To investigate the stationary non-equilibrium droplet profiles with active surface binding flux, we solve the governing system \eqref{eq:phi}-\eqref{eq:chem_pot} with the boundary conditions \eqref{eq:bcs} numerically. The computational domain is the set $V=(0,L)\times(0,L)$ with $L=100$ for the bulk and the set $m=(0,L)\times \{0\}$ for the membrane, which is the lower edge of $V$. We make use of the invariant energy quadratization (IEQ) approach was first employed to reformulate the governing system by introducing auxiliary variables that express the nonlinear energy contributions in quadratic form~\cite{Jia_XF_YZ_XP_XG_Jun_Q2018,ZYLW_SISC_2016,Zhao_W2018_2}. The reformulated system is then discretised in time using the Crank–Nicolson scheme, which provides second-order temporal accuracy. Finally, spatial derivatives were approximated using a second-order central finite difference method.

Although the mathematical analysis was carried out in three dimensions, is also applied, by trivial adjustments, to the two dimensional situation used in the simulations. We use the volume filling mobilities
\[
\lambda(\phi)=\Lambda\phi(1-\phi), \quad\lambda_m (\phi_m)= \Lambda_m\phi_m(1-\phi_m)
\]
with $\Lambda=\Lambda_m=1$, and the Flory Huggins free energies defined in \eqref{def:f} and \eqref{def:fm}, respectively, with bulk interaction strength $\chi=2.5$, and membrane interaction strength $\chi_m =1$. 

One main aim is to compare the original, exponential active exchange term of the form
\begin{align}\label{eq:s_old}
s_{\mathrm{old}}=k_0(1-\phi)(1-\phi_m)\left(e^{\mu_m}-e^{\mu+\mu_{\mathrm{act}}(\phi)}\right)
\end{align}
to the linearized version used in the mathematical analysis which reads as
\begin{align}
s_{\mathrm{new}}=k_0\lambda(\phi)\lambda_m(\phi_m)\left(\mu_m-(\mu+\mu_{\mathrm{act}}(\phi))\right).
\end{align}
For the surface binding strength we chose $k_0=1$, and $\mu_{act}(\phi)=\chi_{\mathrm{act}}\phi$ in both cases, with varying values of the parameter $\chi_{\mathrm{act}}$. In the binding energy $\Omega$ we take the surface affinity factor $\omega=-0.06$.

We first examined the time evolution of a bulk droplet coupled to a membrane through active surface binding in the new model with $\chi_{\mathrm{act}}=-8$. The system was initialized with a localized droplet adjacent to the membrane (see Fig.~\ref{fig:active-wetting-evolution}.a) and evolved at fixed total mass under the prescribed active-binding parameters. The initially symmetric droplet relaxes into a stationary state with a pronounced non-spherical shape at the membrane (see Fig.~\ref{fig:active-wetting-evolution}.a-d). During this process, the membrane-bound concentration becomes strongly inhomogeneous: the surface concentration underneath the droplet is depleted, whereas the membrane region adjacent to the dilute bulk phase remains relatively enriched (see Fig.~\ref{fig:active-wetting-evolution}.e-h). The surface and bulk reservoirs exchange material throughout the relaxation (see Fig.~\ref{fig:active-wetting-evolution}.i,j), but the total mass of the combined bulk-membrane system remains conserved up to numerical accuracy (see Fig.~\ref{fig:active-wetting-evolution}.k). These results show that active surface binding drives the system away from an equilibrium-like spherical-cap morphology and supports a non-equilibrium stationary wetting state.

\begin{figure}[t]
    \centering
    \includegraphics[width=\textwidth]{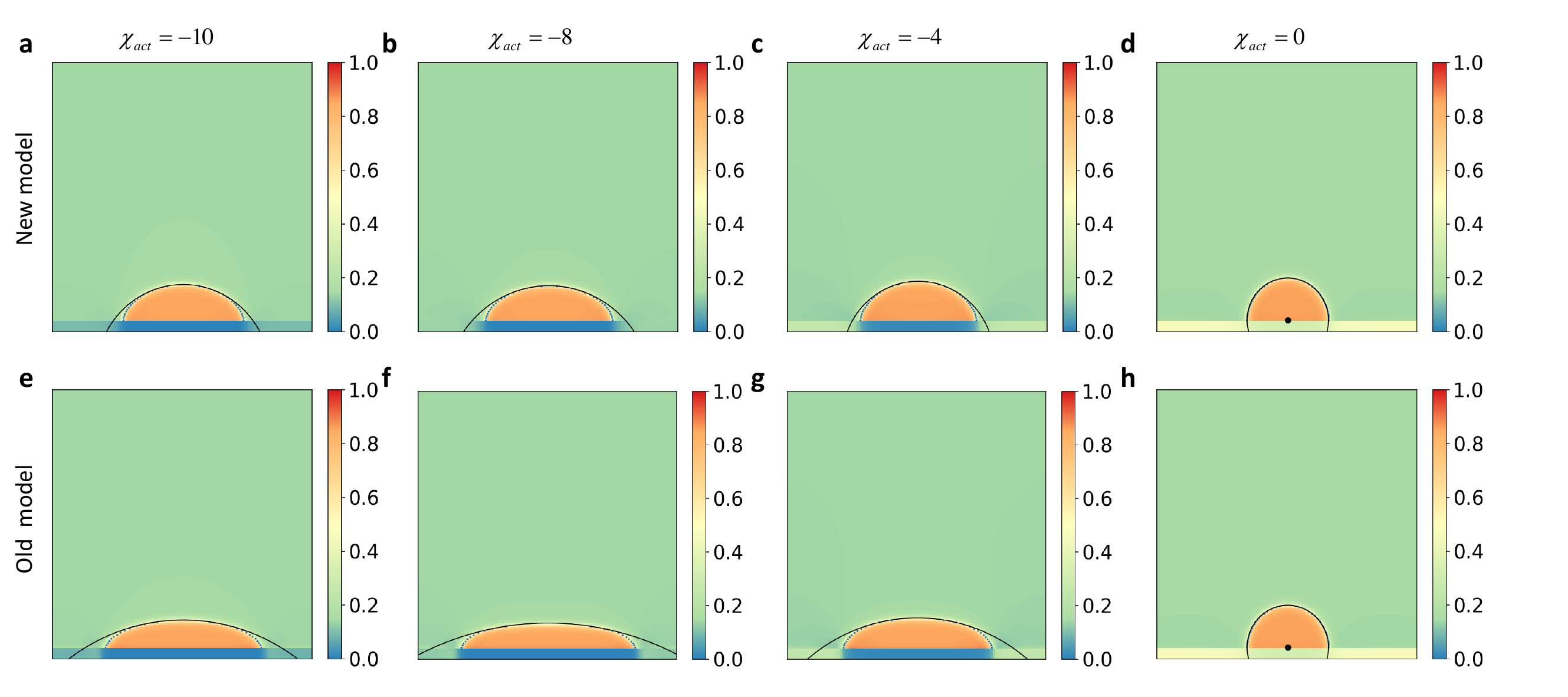}
    \caption{
    Stationary wetting profiles obtained from the same initial condition while varying the active surface-binding parameter $\chi_{\mathrm{act}}$. The upper row (a-d) shows the new model with exchange term $s_{\mathrm{new}}$, and the lower row (e-h) shows the original model with exchange term $s_{\mathrm{old}}$. Figures (a-c) show active cases with nonzero $\chi_{\mathrm{act}}$, whereas figure (d) shows the passive reference case with $\chi_{\mathrm{act}}=0$. The black solid lines represent spherical profiles and are shown for reference.
    Active surface binding produces flattened, non-spherical droplet profiles in both models with more pronounced lateral spreading in the old model shown in figures (e-h), in contrast to the more circular passive reference shape in figure d and figure h. } 
    \label{fig:active-binding-comparison}
\end{figure}

To isolate the role of active surface binding, we next compared simulations starting from the same initial profile while varying the active-binding parameter $\chi_{\mathrm{act}}$, with $\chi_{\mathrm{act}}=0$ used as the passive reference case. The final profiles show that active binding produces droplets that deviate from the passive circular-cap geometry (see Fig.~\ref{fig:active-binding-comparison}.a-d). For nonzero active binding, the droplet spreads anisotropically along the membrane and develops a flattened, non-spherical profile (see Fig.~\ref{fig:active-binding-comparison}.a-c), whereas the passive case remains spherical shape (see Fig.~\ref{fig:active-binding-comparison}.d). This comparison demonstrates that the active surface-binding term does not merely change the relaxation pathway; it changes the final stationary morphology itself, indicating that bulk-membrane exchange can generate and maintain non-equilibrium wetting states whose shape is controlled by the strength of active binding.

Furthermore, we computed the stationary profile of the old model with surface binding~\eqref{eq:s_old}, for the same values of $\chi_{\mathrm{act}}$ (see Fig.~\ref{fig:active-binding-comparison}.e-h). Since both exchange terms
$s_{\mathrm{old}}$ and $s_{\mathrm{new}}$ vanish exactly when $\mu_m=\mu+\mu_{\mathrm{act}}(\phi)$, the two models have the same stationary states in the passive case
$\chi_{\mathrm{act}}=0$, and indeed Fig.~\ref{fig:active-binding-comparison}.d and Fig.~\ref{fig:active-binding-comparison}.h coincide. The differences in the evolution of the old and the new model for $\chi_\mathrm{act} $ are therefore due to the exchanges alone. In the active cases, the old model produces droplets that spread laterally along the membrane and are flatter than those of the new model (compare Fig~\ref{fig:active-binding-comparison}.(a-c) and Fig~\ref{fig:active-binding-comparison}.(e-g)). However, the new model preserves the qualitative ability of active bulk-membrane exchange to sustain non-equilibrium wetting morphologies, while modifying the extent of droplet spreading.

\section*{Acknowledgements}
JFP thanks the Deutsche Forschungsgemeinschaft
(DFG) for funding this work (Research Unit FOR 5387
POPULAR, project no. 461909888). MKK expresses sincere gratitude to JFP and the University of Augsburg for hosting a three-month research visit and gratefully acknowledges the kind hospitality and support during this collaboration. 
SF and MKK are partially supported by the InterMaths Network, \url{www.intermaths.eu}, by the INdAM-GNAMPA project 2026 code CUP E53C25002010001 \lq\lq Modelli di reazione-diffusione-trasporto: dall'analisi alle applicazioni\rq\rq. X. Zhao is supported by Natural Science Foundation of China (No. 12501556) and Zhejiang Provincial Natural Science Foundation of China (No. LQN26A010001).

\section{Use of AI}
AI was used for language checking and consistency of notation. After completing the first draft of this paper that already contained all estimates, we used AI (Opus~5.5, ChatGPT~Astra, accessed Dec.~2026) to review the mathematical arguments. This raised several technical issues, which we resolved. The final results were checked by all authors and we take full responsibility for the content of this work. 

\bibliographystyle{plain}
\bibliography{sample_rev_02}

\appendix
\section{Proof of Lemma \ref{lem:disc_exist}}\label{app:BLM}
We recall the definition of the product space
\[
\mathcal{X} \coloneq H^1(V) \times H^1(m) \times H^1(V) \times H^1(m).
\]
For $X = (\phi, \phi_m, \mu, \mu_m) \in \mathcal{X}$, we endow $\mathcal{X}$ with the norm 
\[
\|X\|_{\mathcal{X}}^2 \coloneq \|\phi\|_{H^1(V)}^2 + \|\phi_m\|_{H^1(m)}^2 + \| \mu\|_{H^1(V)}^2 + \|\mu_m\|_{H^1(m)}^2 + \|\mu -\mu_m\|_{L^2(m)}^2.
\]
For given $\tilde \phi\in H^1(V)$, $\tilde \phi_m\in H^1(m)$, $\phi^n \in H^1(V)$, and $\phi_m^n \in H^1(m)$, we define the bilinear form $A: \mathcal{X} \times \mathcal{X} \to \mathbb{R}$ as follows: for $X \coloneq (\phi, \phi_m, \mu, \mu_m) \in \mathcal{X}$ and $Y \coloneq (\xi, \zeta, \eta, \theta) \in \mathcal{X}$, we set
\begin{align*}
A(X,Y) \coloneq & \frac{1}{\tau} \int_V \phi \, \xi \,dx + \int_V \lambda(\tilde \phi) \nabla \mu \cdot \nabla \xi \,dx + \int_V \mu \, \eta \,dx - \kappa \int_V \nabla \phi \cdot \nabla \eta \,dx \\
& + \frac{1}{\tau} \int_m \phi_m \, \zeta \,d\sigma + \int_m \lambda_m(\tilde \phi_m) \nabla_\| \mu_m \cdot \nabla_\| \zeta \,d\sigma + \int_m \mu_m \, \theta \,d\sigma - \kappa_m \int_m \nabla_\| \phi_m \cdot \nabla_\| \theta \,d\sigma \\
& + k_0 \int_m \lambda(\tilde \phi) \lambda_m(\tilde \phi_m) (\mu-\mu_m)(\xi-\zeta) \,d\sigma\\
& {}- K\int_V \phi\,\eta\,dx - K_{\partial V}\int_{\partial V}\phi\,\eta\,d\sigma - K_m\int_m \phi_m\,\theta\,d\sigma.
\end{align*}
We also define the continuous linear functional $L: \mathcal{X} \to \mathbb{R}$ by 
\begin{align*}
L(Y) \coloneq & \frac{1}{\tau} \int_V \phi^n \, \xi \,dx + \int_V f'(\phi^n) \, \eta \,dx + \int_{\partial V} \Omega'(\cdot, \tilde \phi) \, \eta \,d\sigma \\
& + \frac{1}{\tau} \int_m \phi^n_m \, \zeta \,d\sigma + \int_m f_m'(\phi^n_m) \, \theta \,d\sigma - k_0 \int_m \lambda(\tilde \phi) \lambda_m(\tilde \phi_m) \mu_{\mathrm{act}}(\phi^n)(\xi-\zeta) \,d\sigma\\
& {}- K\int_V \phi^n\,\eta\,dx - K_{\partial V}\int_{\partial V}\phi^n\,\eta\,d\sigma - K_m\int_m \phi^n_m\,\theta\,d\sigma.
\end{align*}
With this setting, the linearized system \eqref{weak_phi_lin}-\eqref{weak_mum_lin} reduces to finding $X \in \mathcal{X}$ such that
\begin{equation} \label{var_bulkmem}
    A(X,Y) = L(Y) \quad \text{for all } Y \in \mathcal{X}. 
\end{equation}
We now prove the existence and uniqueness of a solution to this problem. Since the mobilities $\lambda$ and $\lambda_m$ are uniformly bounded, the Cauchy–Schwarz inequality yields the continuity of the bilinear form:
\[
|A(X,Y)| \le C \|X\|_{\mathcal{X}} \|Y\|_{\mathcal{X}}.
\]
Using the assumptions on $f'$ and $f_m'$, it is straightforward to show that the functional $L$ is also continuous on $\mathcal{X}$.


For any $X = (\phi, \phi_m, \mu, \mu_m) \in \mathcal{X}$ with $\|X\|_\mathcal{X} \neq 0$, we choose the test function
\[
Y = (\phi, \phi_m, \mu, \mu_m) + \alpha \left(\mu, \mu_m, -\tfrac{1}{\tau}\phi, -\tfrac{1}{\tau}\phi_m\right) \in \mathcal{X},
\]
where $\alpha > 0$ is a parameter to be determined.Note that, by introducing $J(\phi,\phi_m,\mu,\mu_m):=(\mu,\mu_m,-\tfrac1\tau\phi,-\tfrac1\tau\phi_m)$ and $T:=I+\alpha J$, we can write $Y=TX$. Next, we prove the coercivity of $A$ along $Y=TX$. Substituting $Y$ into $A(X,Y)$ yields:
\begin{align*}
    A(X,Y) = & \frac{1}{\tau} \int_V \phi^2 \,dx + \frac{1}{\tau} \int_m \phi_m^2 \,d\sigma + \int_V \mu^2 \,dx + \int_m \mu_m^2 \,d\sigma \\
    & + \alpha \int_V \lambda(\tilde\phi)|\nabla\mu|^2 \,dx + \alpha \int_m \lambda_m (\tilde\phi_m) |\nabla_\|\mu_m|^2 \,d\sigma  \\
    & + \frac{\alpha \kappa}{\tau} \int_V |\nabla \phi|^2 \,dx + \frac{\alpha \kappa_m}{\tau} \int_m |\nabla_\| \phi_m|^2 \,d\sigma + \int_V \left(\lambda(\tilde \phi) - \kappa\right) \nabla \mu \cdot \nabla \phi \,dx \\
    & + \int_m \left(\lambda_m(\tilde \phi_m) - \kappa_m\right) \nabla_\| \mu_m \cdot \nabla_\| \phi_m \,d\sigma \\
    & + k_0 \int_m \lambda(\tilde \phi) \lambda_m(\tilde \phi_m)(\mu-\mu_m)(\phi-\phi_m) \,d\sigma \\
    & + \alpha k_0 \int_m \lambda(\tilde \phi) \lambda_m (\tilde \phi_m) (\mu-\mu_m)^2 \,d\sigma\\
    & {}+\frac{\alpha K}{\tau}\|\phi\|^2_{L^2(V)}+\frac{\alpha K_{\partial V}}{\tau}\|\phi\|^2_{L^2(\partial V)}+\frac{\alpha K_m}{\tau}\|\phi_m\|^2_{L^2(m)}\\
    & {}-K\int_V \phi\,\mu\,dx-K_{\partial V}\int_{\partial V}\phi\,\mu\,d\sigma-K_m\int_m \phi_m\,\mu_m\,d\sigma.
\end{align*}
We estimate the mixed terms using Young's inequality. Denoting $L_V \coloneq \max\{1,\kappa\}$ and $L_m \coloneq \max\{1,\kappa_m\}$, we obtain:
\begin{align*}
     \int_V \left(\lambda(\tilde \phi)-\kappa\right) \nabla \mu \cdot \nabla \phi \,dx &\ge -\frac{L_V \epsilon_1}{2}\int_V|\nabla\mu|^2 \,dx -\frac{L_V}{2\epsilon_1} \int_V |\nabla\phi|^2 \,dx,\\
     \int_m \left(\lambda_m(\tilde \phi_m)-\kappa_m\right) \nabla_\| \mu_m \cdot \nabla_\| \phi_m \,d\sigma &\ge -\frac{L_m \epsilon_2}{2}\int_m|\nabla_\|\mu_m|^2 \,d\sigma -\frac{L_m}{2\epsilon_2} \int_m |\nabla_\|\phi_m|^2 \,d\sigma,\\
     k_0 \int_m \lambda(\tilde \phi) \lambda_m(\tilde \phi_m)(\mu-\mu_m)(\phi-\phi_m) \,d\sigma 
     &\ge -\frac{k_0 C_{tr}}{\sigma} \int_V \left(|\phi|^2 + |\nabla\phi|^2\right) dx -\frac{k_0}{\sigma} \int_m |\phi_m|^2 \,d\sigma \\
    &\quad- \frac{k_0\sigma}{2} \int_m |\mu-\mu_m|^2 \,d\sigma,\\
    -K\int_V \phi\,\mu\,dx &{}\ge -\frac14\|\mu\|^2_{L^2(V)}-K^2\|\phi\|^2_{L^2(V)},\\
    -K_m\int_m \phi_m\,\mu_m\,d\sigma &{}\ge -\frac14\|\mu_m\|^2_{L^2(m)}-K_m^2\|\phi_m\|^2_{L^2(m)},\\
    -K_{\partial V}\int_{\partial V}\phi\,\mu\,d\sigma &{}\ge -\frac{\alpha K_{\partial V}}{\tau}\|\phi\|^2_{L^2(\partial V)}-\frac{\tau K_{\partial V} C_{tr}}{4\alpha}\big(\|\mu\|^2_{L^2(V)}+\|\nabla\mu\|^2_{L^2(V)}\big),
\end{align*}
where $\sigma, \epsilon_1, \epsilon_2$ are positive constants to be chosen, and $C_{tr} > 0$ is the trace constant. Using these estimates and the lower bound $b \le \lambda, \lambda_m$, we have:
\begin{align*}
    A(X,Y) \ge & \left(\frac{1}{\tau} - \frac{k_0 C_{tr}}{\sigma}{}+\frac{\alpha K}{\tau}-K^2\right) \|\phi\|^2_{L^2(V)} + \left(\frac{1}{\tau} - \frac{k_0}{\sigma}{}+\frac{\alpha K_m}{\tau}-K_m^2\right)\|\phi_m\|_{L^2(m)}^2 \\
    & + \left(\frac34-\frac{\tau K_{\partial V} C_{tr}}{4\alpha}\right)\|\mu\|_{L^2(V)}^2 + \frac34\|\mu_m\|_{L^2(m)}^2 \\
    & + \left(\frac{\alpha \kappa}{\tau} - \frac{L_V}{2\epsilon_1} - \frac{k_0 C_{tr}}{\sigma}\right)\|\nabla\phi\|_{L^2(V)}^2 + \left(\frac{\alpha\kappa_m}{\tau} - \frac{L_m}{2\epsilon_2}\right)\|\nabla_\| \phi_m\|_{L^2(m)}^2 \\
    & + \left(\alpha b - \frac{L_V\epsilon_1}{2}{}-\frac{\tau K_{\partial V} C_{tr}}{4\alpha}\right) \|\nabla\mu\|_{L^2(V)}^2 + \left(\alpha b - \frac{L_m\epsilon_2}{2}\right) \|\nabla_\|\mu_m\|_{L^2(m)}^2 \\
    & + k_0 \left(\alpha b^2 - \frac{\sigma}{2}\right)\|\mu-\mu_m\|_{L^2(m)}^2.
\end{align*}
We now choose the positive parameters $\alpha, \sigma, \epsilon_1, \epsilon_2$ such that all coefficients are strictly positive. 
First, we fix $\tau > 0$ and choose $\alpha$ large enough such that
\[
\begin{aligned}
\alpha > \max \Big\{&\frac{L_m}{2}\sqrt{\frac{\tau}{\kappa_m b}}, \, L_V\sqrt{\frac{\tau}{\kappa b}}, \, \sqrt{\frac{k_0 C_{tr}\tau}{\kappa b^2}}, \, \frac{k_0 C_{tr}\tau}{2b^2}, \, \frac{k_0 \tau}{2b^2},\\
&\tau K,\ \tau K_m,\ \tau C_{tr}K_{\partial V},\ \sqrt{\frac{\tau C_{tr}K_{\partial V}}{2b}}\Big\}.
\end{aligned}
\]
Next, we choose $\sigma$ to satisfy
\[
\max\left\{k_0\tau, \, k_0 C_{tr}\tau, \, \frac{2k_0 C_{tr}\tau}{\kappa \alpha}\right\} < \sigma < 2\alpha b^2.
\]  
Finally, we select $\epsilon_1$ and $\epsilon_2$ such that
\[ 
\frac{L_V\sigma\tau}{2(\alpha \kappa \sigma - k_0 C_{tr}\tau)} < \epsilon_1 < \frac{2}{L_V}\Big(\alpha b-\frac{\tau K_{\partial V} C_{tr}}{4\alpha}\Big) \quad \text{and} \quad \frac{L_m\tau}{2\alpha \kappa_m} < \epsilon_2 < \frac{2\alpha b}{L_m}.
\]
With these choices, there exists a constant $C_\tau > 0$ (independent of $X$) such that
\begin{equation}\label{coerc}
A(X,Y) \ge C_\tau \|X\|_\mathcal{X}^2.
\end{equation}
Recalling that $J(\phi,\phi_m,\mu,\mu_m):=(\mu,\mu_m,-\tfrac1\tau\phi,-\tfrac1\tau\phi_m)$ and $T:=I+\alpha J$.
Since $J^2=-\tau^{-1}I$, we have $(I+\alpha J)(I-\alpha J)=(1+\alpha^2/\tau)I$, so $T$ is an isomorphism of $\mathcal X$ with $\|T\|\le\gamma$  where $\gamma$ is defined as 
\begin{equation*}
    \gamma \coloneq \sqrt{2\max \big\{1+\alpha^2,\ 1+\big(1+2\max\{1,C_{tr}\}\big)\tfrac{\alpha^2}{\tau^2}\big\}}.
\end{equation*}
By the coercivity in \eqref{coerc}, the bilinear form $\tilde A(X,Z):=A(X,TZ)$ is continuous and coercive,
and the Lax-Milgram theorem gives a unique $X\in\mathcal X$ with $\tilde A(X,Z)=L(TZ)$ for all $Z\in\mathcal X$.
Since $T$ is onto, this is equivalent to $A(X,Y)=L(Y)$ for all $Y\in\mathcal X$, and
\begin{equation*}
C_\tau\|X\|^2_{\mathcal X}\le A(X,TX)=L(TX)\le\|L\|_{\mathcal X'}\gamma\|X\|_{\mathcal X},
\end{equation*}
thus we have the estimate
\begin{align} \label{uni_H1}
\| X\|_{\mathcal{X}} \le \frac{\gamma}{C_\tau} \|L\|_{\mathcal{X}'}.
\end{align}
By using $|f'(u)|,|f_m'(u)|\le C_1|u|+C_2$, we can bound 
\begin{equation*}
\begin{aligned}
\|L\|_{\mathcal X'}\le & C\left(\big(\tfrac1\tau+C_1{}+K+K_{\partial V}+k_0|\chi_{\rm act}|\big)\|\phi^n\|_{H^1(V)}\right.\\
&\left.+\big(\tfrac1\tau+C_1+K_m\big)\|\phi_m^n\|_{L^2(m)}
+C_2\big(|V|^{1/2}+|m|^{1/2}\big)+C_\Omega|\partial V|^{1/2}\right),
\end{aligned}
\end{equation*}
thus the norm is bounded by a constant depending on $\tau$, given parameters and the previous step. This completes the proof.

\section{Proof of Lemma~\ref{lem:fixed_point}}\label{app:Schauder}
We define the map $S:H^1(V)\times H^1(m)\to L^2(V)\times L^2(m)$
as follows: for any $(\tilde \phi, \tilde \phi_m)
\in H^1(V) \times H^1(m)$, we set $S(\tilde\phi, \tilde \phi_m) \coloneq (\phi^{n+1},\phi_m^{n+1})$, where $(\phi^{n+1},\phi_m^{n+1})$ is the unique phase component of the solution $X \in \mathcal{X}$ to the linearized system \eqref{var_bulkmem}.

Thanks to the a priori estimate \eqref{uni_H1}, the output of the map satisfies:
\[
\|S(\tilde\phi, \tilde\phi_m)\|_{H^1(V) \times H^1(m)}^2 = \|\phi^{n+1}\|_{H^1(V)}^2 + \|\phi_m^{n+1}\|_{H^1(m)}^2 \le \|X\|_\mathcal{X}^2 \le \left(\frac{\gamma}{C_\tau} \|L\|_{\mathcal{X}'}\right)^2.
\]
Since $(\phi^n, \phi_m^n)$ are fixed data from the previous time step, the dual norm $\|L\|_{\mathcal{X}'}$ is bounded by a constant depending exclusively on $\tau$, the previous step, and the physical parameters of the system. Therefore, there exists a radius $R_n > 0$, independent of the inputs $(\tilde \phi, \tilde \phi_m)$, such that $\|S(\tilde\phi, \tilde \phi_m)\|_{H^1(V) \times H^1(m)} \le R_n$.

We introduce the set
\[
M \coloneq \left\{(\phi,\phi_m) \in L^2(V) \times L^2(m): \|\phi\|_{H^1(V)}^2 + \|\phi_m\|_{H^1(m)}^2 \le R_n^2\right\}.
\]
The set $M$ is non-empty, bounded, and convex. Furthermore, $M$ is closed in the strong topology of $L^2(V) \times L^2(m)$ due to the weak lower semi-continuity of the $H^1$-norm and the reflexivity of $H^1(V) \times H^1(m)$. By the Rellich-Kondrachov theorem, the embedding $H^1 \hookrightarrow L^2$ is compact, which implies that $S(M)$ is a relatively compact subset of $L^2(V) \times L^2(m)$. By construction, the map satisfies the invariance condition $S(M) \subset M$.

To establish the continuity of $S$ with respect to the strong $L^2(V) \times L^2(m)$ topology, let $(\tilde{\phi}_k, \tilde{\phi}_{m,k}) \to (\tilde{\phi}, \tilde{\phi}_m)$ strongly in M 
as $k \to \infty$. Let $X_k = (\phi_k, \phi_{m,k}, \mu_k, \mu_{m,k}) \in \mathcal{X}$ be the sequence of solutions to the linearized system corresponding to $(\tilde{\phi}_k, \tilde{\phi}_{m,k})$. Since the sequence $\{X_k\}_{k\in\mathbb{N}}$ is uniformly bounded in $\mathcal{X}$, we can extract a subsequence (still denoted by $X_k$) converging weakly to some $X \in \mathcal{X}$. By the compact embedding of $H^1$ into $L^2$, we obtain the strong convergence of the phase components $(\phi_k, \phi_{m,k}) \to (\phi, \phi_m)$ in $L^2(V) \times L^2(m)$. 
Since the sequence of inputs is uniformly bounded in
$H^1(V)\times H^1(m)$ by construction of $M$,
interpolation and the trace theorem yield
$\tilde{\phi}_k|_{\partial V}\to
\tilde{\phi}|_{\partial V}$ strongly in $L^2(\partial V)$.
Since the mobilities $\lambda$ and $\lambda_m$ are continuous and uniformly bounded, Lebesgue's dominated convergence theorem allows us to pass to the limit in the weak formulation. By uniqueness of the limit, the entire sequence converges, yielding the strong convergence $S(\tilde{\phi}_k, \tilde{\phi}_{m,k}) \to S(\tilde{\phi}, \tilde{\phi}_m)$ in $L^2(V) \times L^2(m)$.

Consequently, all hypotheses of Schauder's fixed point theorem are fulfilled. We deduce the existence of a fixed point $(\phi^{n+1}, \phi_m^{n+1}) \in M$ such that 
\[ 
S(\phi^{n+1}, \phi_m^{n+1}) = (\phi^{n+1}, \phi_m^{n+1}).
\]
The corresponding chemical potentials $\mu^{n+\frac{1}{2}}$ and $\mu_m^{n+\frac{1}{2}}$ are uniquely determined as the remaining components of the solution $X \in \mathcal{X}$ to the linearized problem associated with this fixed point. 

\section{Elliptic regularity for the non-degenerate system}\label{app:elliptic}
The following lemma provides the elliptic regularity used in Section~\ref{sec:deg}.
\begin{lem}\label{lem:grisvard}
    Assume $\partial V$ is of class $C^{1,1}$. 
    If $\phi \in H^1(V)$ solves the elliptic boundary value problem
    \[
    \begin{cases}
        -\kappa\Delta \phi = \mu - f'(\phi) & \text{in } V, \\
        \kappa\nabla \phi \cdot \bn = -\Omega'(\cdot,\phi)
        & \text{on } \partial V,
    \end{cases}
    \]
    where $\mu-f'(\phi)\in L^2(V)$ and
    $\Omega'(\cdot,\phi)\in H^{1/2}(\partial V)$,
    then $\phi\in H^2(V)$ and
    \[
        \|\phi\|_{H^2(V)}
        \le C\left(
            \|\mu-f'(\phi)\|_{L^2(V)}
            +\|\Omega'(\cdot,\phi)\|_{H^{1/2}(\partial V)}
            +\|\phi\|_{L^2(V)}
        \right).
    \]
\end{lem}
\begin{proof}
    This follows directly from standard elliptic regularity
    for the Neumann problem on $C^{1,1}$ domains.
\end{proof}
A similar result holds on the membrane, since in local $C^{1,1}$-charts of $\partial V$ the operator $\Delta_\|$ becomes a uniformly elliptic divergence-form operator with Lipschitz coefficients and $\partial m$ a $C^{1,1}$-boundary, so that \cite[Theorem~2.4.2.7]{Grisvard1985} applies after localization.
\begin{lem}\label{lem:ell_mem}
Let $m\subset\partial V$ be connected with $\partial m\in C^{1,1}$ and $\partial V\in C^{1,1}$.
If $\phi_m\in H^1(m)$ satisfies $\Delta_\|\phi_m\in L^2(m)$ and $\nabla_\|\phi_m\cdot\bt=0$ on $\partial m$
in the weak sense, then $\phi_m\in H^2(m)$ and
\[
\|\phi_m\|_{H^2(m)}\le C\big(\|\Delta_\|\phi_m\|_{L^2(m)}+\|\phi_m\|_{L^2(m)}\big).
\]
\end{lem}



\end{document}